\documentclass[12pt,a4paper,reqno]{amsart}

\usepackage{microtype}
\usepackage[hmargin=35mm,vmargin=30mm]{geometry}
\usepackage{amsmath,amssymb,amsthm,mathtools}
\usepackage{enumitem}
\usepackage{xcolor}
\usepackage{booktabs}
\usepackage{array}
\usepackage{longtable}
\usepackage{mathrsfs,needspace}
\usepackage{tikz-cd}
\usepackage{hyperref}
\usepackage[nameinlink,capitalise]{cleveref}

\hypersetup{
  hidelinks,
  pdftitle={Categorical Nielsen-Thurston classification on K3 surfaces of Picard rank one},
  pdfauthor={Zi Wang}
}

\allowdisplaybreaks

\makeatletter
\renewcommand{\paragraph}{\@startsection{paragraph}{4}%
  {\z@}{\z@}{-\fontdimen2\font}{\normalfont\bfseries}}
\newcommand{\declarationheading}{\@startsection{subsection}{2}{\z@}%
  {\baselineskip}{.25\baselineskip}{\normalfont\bfseries\raggedright}*}
\makeatother

\newtheorem{theorem}{Theorem}[section]
\newtheorem{maintheorem}{Theorem}
\crefname{maintheorem}{Theorem}{Theorems}
\Crefname{maintheorem}{Theorem}{Theorems}
\newtheorem{proposition}[theorem]{Proposition}
\newtheorem{lemma}[theorem]{Lemma}
\newtheorem{corollary}[theorem]{Corollary}

\newtheorem*{huybrechtsdeformation}{Huybrechts' deformation theorem}
\theoremstyle{definition}
\newtheorem{definition}[theorem]{Definition}
\newtheorem{remark}[theorem]{Remark}
\newtheorem{example}[theorem]{Example}
\newtheorem{question}[theorem]{Question}

\newcommand{\Db}{\mathrm D^{\mathrm b}}
\newcommand{\Coh}{\mathrm{Coh}}
\newcommand{\OO}{\mathcal O}
\newcommand{\Aut}{\operatorname{Aut}}
\newcommand{\Hom}{\operatorname{Hom}}
\newcommand{\Ext}{\operatorname{Ext}}
\newcommand{\RHom}{\mathbf R\!\operatorname{Hom}}
\newcommand{\Spf}{\operatorname{Spf}}
\newcommand{\Spec}{\operatorname{Spec}}
\newcommand{\Cone}{\operatorname{Cone}}
\newcommand{\id}{\mathrm{id}}
\newcommand{\hcat}{h_{\mathrm{cat}}}
\newcommand{\hpol}{h_{\mathrm{pol}}}
\newcommand{\eps}{\varepsilon}
\newcommand{\cX}{\mathcal X}
\newcommand{\cB}{\mathcal B}

\newcommand{\cA}{\mathcal A}
\newcommand{\cP}{\mathcal P}
\newcommand{\cQ}{\mathcal Q}
\newcommand{\cT}{\mathcal T}

\newcommand{\Torr}{\mathcal I}
\newcommand{\Mukai}{\widetilde H}

\newcommand{\HH}{\mathcal H}
\newcommand{\rk}{\operatorname{rk}}

\title[Categorical Nielsen--Thurston classification on K3 surfaces]{Categorical Nielsen--Thurston classification on K3 surfaces of Picard rank one}
\author[Z. Wang]{Zi Wang}
\address{Department of Mathematics, The Hong Kong University of Science and Technology}
\email{zwanghk@connect.ust.hk}
\date{}
\begin{document}

\begin{abstract}
We give an affirmative answer to Fan--Lai's question about polynomial
categorical entropy. Let $X$ be a smooth projective complex K3 surface
of Picard rank one, let $S\in\Db(X)$ be spherical, and let
$\Psi\in\Aut(\Db(X))$ act trivially on the integral Mukai lattice.
We prove that
\[
  \hcat(T_S\circ\Psi)=0
  \quad\Longrightarrow\quad
  \hpol(T_S\circ\Psi)\ge1.
\]
The same bound holds after composing $\Psi$ with shifts and, in degree
two, with pullback by the covering involution. Together with Fan--Lai's
trichotomy criterion, these results characterize the finite-order, reducible and
pseudo-Anosov types of autoequivalences in terms of the categorical and
polynomial categorical entropies of representatives of each nontrivial coset.
They also distinguish the two reducible types. For K3 surfaces of Picard
rank one, this gives a categorical analogue of the Nielsen--Thurston
classification of mapping classes of Riemann surfaces. For a K3 surface of
arbitrary Picard rank, we prove the same bound for $T_S\circ\Psi$ whenever
an autoequivalence of $\Db(X)$ sends $S$ to a shift of $\OO_X$.
\end{abstract}
\maketitle
{\small\setlength{\baselineskip}{12pt}\tableofcontents}

\section{Introduction}
\label{sec:introduction}
\addtocontents{toc}{\protect\setcounter{tocdepth}{1}}

\subsection*{Background}

Let $(Y,d)$ be a compact metric space and $f:Y\to Y$ a continuous map.
The topological entropy of $f$ measures the exponential growth of the
maximal cardinality of an $(n,\varepsilon)$-separated set
\cite[Definition~2]{BowenEntropy}.

The Nielsen--Thurston classification divides the mapping classes of a
closed oriented surface of genus at least two into periodic,
infinite-order reducible, and pseudo-Anosov types \cite{Thurston}.
A pseudo-Anosov representative $f$ with stretch factor $\lambda>1$
minimizes topological entropy within its isotopy class and satisfies
$h_{\mathrm{top}}(f)=\log\lambda>0$ \cite[\S2.7]{DHKK}.
Periodic mapping classes admit representatives of zero entropy.
Reducible mapping classes can also have positive minimal entropy when
their decomposition contains pseudo-Anosov components.

When the topological entropy vanishes, one can also consider polynomial
entropy. It distinguishes dynamical systems of zero topological entropy
for which the maximal cardinalities of separated sets grow with different
polynomial exponents \cite{MarcoPolynomialEntropy,HauseuxLeRoux}.

The categorical counterpart of topological entropy was first introduced by Dimitrov--Haiden--Katzarkov--Kontsevich \cite[\S2.2]{DHKK}.
The categorical analogue of polynomial entropy was introduced by
Yu-Wei Fan, Lie Fu and Genki Ouchi in \cite[Definition~2.4]{FFO}.
For an elliptic curve, categorical entropy and polynomial categorical entropy
distinguish finite-order, nontrivial parabolic and hyperbolic numerical
actions (\cref{thm:elliptic-entropy}). In the first two cases categorical
entropy vanishes, while polynomial categorical entropy is zero and one,
respectively.

The elliptic-curve result naturally leads us to ask the same question
in higher dimensions. K3 surfaces are the next natural case: they have
trivial canonical bundle, and the cohomological actions of their
derived autoequivalences admit a lattice-theoretic description.
Fan and Lai gave a categorical analogue of the Nielsen--Thurston classification by
describing the dynamical types of autoequivalences of a K3 surface of Picard
rank one in terms of their action on the period domain
\cite[\S6.1, Proposition~6.2]{FanLai}.

Let $X$ be a smooth projective complex K3 surface. Write
$\Torr(\Db(X))$ for the derived Torelli group of autoequivalences acting
trivially on the full integral Mukai lattice.
\phantomsection\label{intro:extended-torelli}
For $\operatorname{Pic}(X)=\mathbb ZH$ and $H^2=2d$, put
\[
 \widetilde{\mathcal I}(\Db(X))=
 \begin{cases}
  \langle\mathcal I(\Db(X)),[1]\rangle,&d\ge2,\\
  \langle\mathcal I(\Db(X)),[1],\iota^*\rangle,&d=1,
 \end{cases}
\]
where $\iota$ is the covering involution of a degree-two K3 surface. Fan--Lai classify autoequivalences modulo
this subgroup by finite-order, reducible and pseudo-Anosov types
\cite[\S6.1]{FanLai}. Reducibility includes both the spherical
\((-2)\)-case and the isotropic \(0\)-case.

Fan--Lai ask whether these types can be characterized by categorical
entropy and polynomial categorical entropy as in the elliptic-curve case.
By Fan--Lai's criterion (\cref{p3:2.72}), establishing this
characterization reduces to answering their Question~6.7 and treating
the exceptional $(-2)$-reducible cosets in degree six.
Question~6.7 asks whether, for every spherical object $S\in\Db(X)$ and
every $\widetilde\Psi\in\widetilde{\mathcal I}(\Db(X))$, one has
\[
 \hcat(T_S\widetilde\Psi)=0
 \quad\Longrightarrow\quad
 \hpol(T_S\widetilde\Psi)>0.
\]
The main aim of this paper is to answer this question affirmatively.
We prove the stronger lower bound $\hpol(T_S\widetilde\Psi)\ge1$
whenever $\hcat(T_S\widetilde\Psi)=0$. The resulting trichotomy is stated
\hyperref[intro:entropy-trichotomy]{below}.

For a smooth projective complex K3 surface $X$, Bridgeland constructed a
covering of the positive period domain with the hyperplanes orthogonal to
Mukai roots removed \cite[Theorem~1.1]{BridgelandK3}. The deck transformations
are the cohomologically trivial autoequivalences preserving the distinguished
component $\operatorname{Stab}^{\dagger}(X)$. In Picard rank one, the derived
Torelli group is the direct product of the even shifts and a free group generated by spherical twist squares
\cite[Theorem~1.4]{BayerBridgeland}. A spherical twist $T_S$ acts on the
Mukai lattice as a reflection, so $(T_S\Psi)^H=T_S^H$ for every
$\Psi\in\Torr(\Db(X))$. Since the reflection has order two, the Euler
characteristic is periodic under iteration of $T_S\circ\Psi$. This
periodicity alone gives no effective bound on the growth of the total
Ext dimension.

For an autoequivalence $\Upsilon$ of $\Db(X)$ and a split generator $G$,
categorical entropy can be computed using the following formula
\cite[\S2.3]{DHKK}.
\[
  \hcat(\Upsilon)=\lim_{n\to\infty}\frac{\log c_n(\Upsilon)}{n},
  \qquad
  c_n(\Upsilon):=\sum_{i\in\mathbb Z}
       \dim_{\mathbb C}\Hom(G,\Upsilon^nG[i]).
\]
When $\hcat(\Upsilon)=0$, \cite[Lemma~2.7]{FFO} gives
\[
 \hpol(\Upsilon)=\limsup_{n\to\infty}\frac{\log c_n(\Upsilon)}{\log n}.
\]
Thus a linear lower bound for $c_n(\Upsilon)$ gives $\hpol(\Upsilon)\ge1$.
Section~\ref{sec:polynomial-entropy} recalls the definitions for general $t$.

\subsection*{Main theorems}

We first state the result under a conjugacy hypothesis, without any
Picard-rank restriction.

\begin{maintheorem}[Theorem~\ref{thm:conjugacy-body}]\label{thm:main}
Let $X$ be a smooth projective complex K3 surface, let $S\in\Db(X)$ be
spherical, and let $\Psi\in\Torr(\Db(X))$.  Assume that there exist
$G\in\Aut(\Db(X))$ and $r\in\mathbb Z$ such that
\[
  G(S)\simeq\OO_X[r].
\]
Put
\[
  \Upsilon:=T_S\circ\Psi.
\]
If $\hcat(\Upsilon)=0$, then
\[
  \hpol(\Upsilon)\ge 1.
\]
In particular $\hpol(\Upsilon)>0$.
\end{maintheorem}

In particular, taking $S=\OO_X$ gives the polynomial entropy bound on every
smooth projective complex K3 surface, regardless of its Picard rank.
For Picard rank one and $H^2\in\{2,4,8\}$, every spherical object
satisfies the conjugacy hypothesis of \cref{thm:main}.
\Cref{sec:small-degree-examples} proves this reduction and explains
how \cref{thm:main} answers Fan--Lai's question in these degrees.

In Picard rank one, we answer Fan--Lai's Question~6.7 affirmatively.

\begin{maintheorem}[Theorem~\ref{cor:fan-lai-full}]
\label{thm:picard-main}
Let $X$ be a smooth projective complex K3 surface of Picard rank one,
let $S\in\Db(X)$ be spherical, and let
$\widetilde\Psi\in\widetilde{\mathcal I}(\Db(X))$. If
$\hcat(T_S\widetilde\Psi)=0$, then
\[
  \hpol(T_S\widetilde\Psi)\ge1.
\]
\end{maintheorem}

\phantomsection\label{intro:entropy-trichotomy}
By Fan--Lai's criterion (\cref{p3:2.72}), \cref{thm:picard-main} and
\cref{prop:degree-six-root-entropy}, which treats the exceptional case
in degree six, give the following trichotomy.
For $\Phi\notin\widetilde{\mathcal I}(\Db(X))$, write
\[
 \mathcal C_{\Phi}:=\Phi\widetilde{\mathcal I}(\Db(X)),\qquad
 \mathcal Z_{\Phi}:=
 \{\Upsilon\in\mathcal C_{\Phi}:\hcat(\Upsilon)=0\}.
\]
Then the type of the coset is characterized by
\[
\begin{array}{rcl}
\text{finite-order type}
 &\Longleftrightarrow&
 \exists \Upsilon\in\mathcal Z_{\Phi}:\ \hpol(\Upsilon)=0,\\[2pt]
\text{reducible type}
 &\Longleftrightarrow&
 \mathcal Z_{\Phi}\ne\varnothing\ \text{and}\
 \forall \Upsilon\in\mathcal Z_{\Phi},\ \hpol(\Upsilon)>0,\\[2pt]
\text{pseudo-Anosov type}
 &\Longleftrightarrow&
 \forall \Upsilon\in\mathcal C_{\Phi},\ \hcat(\Upsilon)>0.
\end{array}
\]
For a reducible coset, $\mathcal Z_{\Phi}$ is nonempty, and the two
subtypes are distinguished by
\[
\begin{array}{rcl}
(-2)\text{-reducible}
 &\Longleftrightarrow&
 \exists\,\Upsilon\in\mathcal Z_{\Phi}:\ \hpol(\Upsilon)=1,\\[2pt]
0\text{-reducible}
 &\Longleftrightarrow&
 \forall\,\Upsilon\in\mathcal Z_{\Phi},\ \hpol(\Upsilon)\ge2.
\end{array}
\]
In the $(-2)$-reducible case, \cref{cor:geometric-entropy-classification}
shows that the minimum polynomial categorical entropy on $\mathcal Z_\Phi$ is one.

\subsection*{Organization of the paper}

Section~\ref{sec:preliminaries} reviews categorical entropy, polynomial
categorical entropy, spherical twists and the derived Torelli group.
It recalls Fan--Lai's classification criterion and the results on formal
families, Fourier--Mukai kernels and gerbes used in the sequel.

Section~\ref{sec:proof-conjugacy} proves Theorem~\ref{thm:main} under its
conjugacy hypothesis. It includes the Ext calculations for a point object
on the generic fibre and concludes with the Picard-rank-one cases of
degrees two, four and eight.

Section~\ref{sec:zero-branch-solved} treats K3 surfaces of Picard rank one
in arbitrary degree. It develops Fourier--Mukai kernels on gerbes,
constructs a twisted formal family for a spherical vector bundle and proves
Theorem~\ref{thm:picard-main}, answering Fan--Lai's Question~6.7.
It then treats the exceptional $(-2)$-reducible cosets in degree six
(\cref{prop:degree-six-root-entropy}) and concludes with the entropy classification.

\subsection*{Notation and conventions}
We work over an algebraically closed field $k$, and over $\mathbb C$
when discussing K3 surfaces. For a smooth
projective variety $X$, write $\Db(X)=\Db(\Coh(X))$ for the bounded derived
category of coherent sheaves on $X$.
The symbol $(-)^\vee$ denotes the derived dual over the structure
sheaf or ground ring, depending on the argument. The real parameter $t$
in the entropy functions below is independent of the formal deformation
parameter used in \cref{sec:formal-families}.

We use cochain complexes, with $V[s]^i=V^{i+s}$.
A dg enhancement of a triangulated category $\mathcal D$ is a pretriangulated
dg category $\mathcal C$ together with an exact equivalence
$H^0(\mathcal C)\simeq\mathcal D$. For objects $M,N$ of the enhancement,
the morphism complex computes
$H^i\Hom^\bullet_{\mathcal C}(M,N)\simeq\Hom_{\mathcal D}(M,N[i])$.
We call $\mathcal D$ saturated if it admits a smooth and proper dg enhancement.

\declarationheading{Acknowledgements}
The author thanks his advisor, Professor Wei-Ping Li, for his constant
encouragement and many helpful discussions.
He also thanks Professor Yu-Wei Fan for providing further information
about Question~6.7 in~\cite{FanLai}.

\declarationheading{AI Declaration}
The author proved Theorem~\ref{thm:main} independently. He then used
ChatGPT (\mbox{GPT-5.6}) and told it to focus on $\mathbb P^1$-twists.
With the help of GPT, he proved Theorem~\ref{thm:picard-main}, resolving the
general case of Fan and Lai's question for K3 surfaces of Picard rank one.
He wrote the entire manuscript and used GPT-6 to polish the exposition.
The author takes full responsibility for the mathematical arguments and the final text.

\addtocontents{toc}{\protect\setcounter{tocdepth}{2}}
\section{Preliminaries}
\label{sec:preliminaries}

\subsection{Polynomial categorical entropy}
\label{sec:polynomial-entropy}
\label{sec:entropy-prelim}

Let $\mathcal D$ be a triangulated category over an algebraically closed field $k$.

\begin{definition}\label{p3:2.1}
An object $G\in\mathcal D$ is called a \emph{split generator} if the
smallest full triangulated subcategory of $\mathcal D$ that contains $G$
and is closed under taking direct summands is $\mathcal D$ itself.
Here closure under direct summands means that if $M\oplus N$ lies in
the subcategory, then both $M$ and $N$ lie in it. This subcategory is
denoted by $\operatorname{thick}(G)$.
\end{definition}

If $X$ is a smooth projective variety, then $\Db(X)$ has a split generator
\cite[Theorem~3.1.4]{BVdB}. From now on, assume that $\mathcal D$ has a
split generator $G$.

\begin{definition}[{\cite[Definition~2.1]{DHKK}}]\label{p3:2.4}
Let $E,F\in\mathcal D$. For $t\in\mathbb R$, the \emph{categorical
complexity} of $F$ with respect to $E$ is
\[
 \delta_t^{\mathcal D}(E,F)
 =\inf\left\{\sum_{i=1}^m e^{k_it}\ \middle|\
 \begin{array}{l}
  F_0=0,\quad F_m\simeq F\oplus F',\quad F'\in\mathcal D,\\
  F_{i-1}\longrightarrow F_i\longrightarrow E[k_i]
       \longrightarrow F_{i-1}[1]\\
  \text{is a distinguished triangle}\quad(1\le i\le m)
 \end{array}\right\}
\]
if $F\ne0$, and $\delta_t^{\mathcal D}(E,0)=0$.
If $F\notin\operatorname{thick}(E)$, the infimum is taken over the
empty set and is $+\infty$.
\end{definition}

We write $\delta_t(E,F)$ when $\mathcal D$ is clear from the context.
We consider exact endofunctors $\Upsilon$ such that $\Upsilon^n\not\simeq0$
for every $n>0$.

\begin{definition}[{\cite[Definition~2.4]{DHKK}}]\label{p3:2.6}
Let $\Upsilon:\mathcal D\to\mathcal D$ be an exact endofunctor and $G$ a split
generator. For $t\in\mathbb R$, the \emph{categorical entropy function} of $\Upsilon$ is defined by
\begin{equation}\label{eq:hcatdef}
 h_t(\Upsilon):=\lim_{n\to\infty}\frac{\log\delta_t(G,\Upsilon^n(G))}{n}.
\end{equation}
\end{definition}

The limit in \eqref{eq:hcatdef} exists and is independent of the choice
of split generator \cite[Lemma~2.5]{DHKK}. We write
\[
 \hcat(\Upsilon):=h_0(\Upsilon)\in[0,+\infty).
\]

When $\hcat(\Upsilon)=0$, the complexity $\delta_0(G,\Upsilon^nG)$
can still grow polynomially in $n$. Fan--Fu--Ouchi introduced
polynomial categorical entropy to measure this growth. For general $t$,
its definition first subtracts the exponential contribution $nh_t(\Upsilon)$
from the logarithm of the complexity.

\begin{definition}[{\cite[Definition~2.4]{FFO}}]\label{p3:2.9}
In the setting of \cref{p3:2.6}, the polynomial categorical entropy of
$\Upsilon$ is
\begin{equation}\label{eq:hpoldef}
 h_t^{\mathrm{pol}}(\Upsilon):=\limsup_{n\to\infty}
 \frac{\log\delta_t(G,\Upsilon^n(G))-nh_t(\Upsilon)}{\log n}.
\end{equation}
It is defined whenever $h_t(\Upsilon)\ne-\infty$, and may take extended real
values. In particular, $h_0(\Upsilon)$ is finite and nonnegative, so we may set
\[
 \hpol(\Upsilon):=h_0^{\mathrm{pol}}(\Upsilon).
\]
\end{definition}

Polynomial categorical entropy is also independent of the choice of split
generator \cite[Lemma~2.6]{FFO}.

\paragraph{Computation by total Ext-dimension.}
The proofs of our two main theorems estimate dimensions of Ext groups.
To pass from these estimates to entropy, we use the following comparison
with categorical complexity.
For a proper dg-enhanced category, properness means
$\sum_p\dim_k\Hom(M,N[p])<\infty$ for all $M,N$. Define
\begin{equation}\label{eq:epsilon}
 \eps_t(M,N):=\sum_{p\in\mathbb Z}
 \dim_k\Hom(M,N[p])e^{-pt}.
\end{equation}
At $t=0$ write
\[
 \iota(M,N):=\eps_0(M,N)
   =\sum_{p\in\mathbb Z}\dim_k\Ext^p(M,N).
\]
On a K3 surface, Serre duality gives $\iota(M,N)=\iota(N,M)$.
Shifting either argument only reindexes the sum.

Let $X$ be a smooth projective variety. For a fixed split generator $G$
of $\Db(X)$ there are constants $c_1,c_2>0$ such that
\begin{equation}\label{eq:delta-epsilon}
 c_1\eps_0(G,N)\le\delta_0(G,N)\le c_2\eps_0(G,N)
 \qquad(N\in\Db(X)).
\end{equation}
Thus $\delta_0$ may be replaced by $\eps_0$ in both entropy formulas
\cite[Theorem~2.7]{DHKK}, \cite[Lemma~2.7]{FFO}.
Indeed, \eqref{eq:delta-epsilon} bounds the difference of their logarithms
by constants independent of $N=\Upsilon^nG$. Dividing by $n$, or by $\log n$
after subtracting $n\hcat(\Upsilon)$, makes these constants tend to zero.
Conjugation invariance can also be seen directly: $\Phi G$ is a split
generator and
\[
 \eps_0(\Phi G,(\Phi \Upsilon\Phi^{-1})^n\Phi G)=\eps_0(G,\Upsilon^nG).
\]

One can obtain a lower bound using any object $B\in\Db(X)$. Indeed,
$G'=G\oplus B$ is again a split generator, and additivity gives
\[
 \iota(G',\Upsilon^nG')\ge \iota(B,\Upsilon^nB).
\]
Thus, when $\hcat(\Upsilon)=0$, a lower bound
$\iota(B,\Upsilon^nB)\ge cn$ for some $c>0$ and all sufficiently
large $n$ implies $\hpol(\Upsilon)\ge1$. This is how the point object
in \cref{prop:entropy-transfer} gives an entropy estimate.

\subsection{Spherical twists and the derived Torelli group}
\label{sec:autoequivalence-background}

Let $X$ be a smooth projective complex variety. Write $\Aut(\Db(X))$
for the group of $\mathbb C$-linear exact autoequivalences of $\Db(X)$.

\begin{definition}[{\cite[Definition~1.1]{ST}}]\label{p3:2.24}
Let $X$ be a smooth projective complex variety of dimension $d>0$.
An object $E\in\Db(X)$ is \emph{spherical} (or \emph{$d$-spherical}) if
\[
 E\otimes\omega_X\simeq E,
 \qquad
 \Ext^i_X(E,E)\simeq
 \begin{cases}\mathbb C&i=0,d,\\0&\text{otherwise}.\end{cases}
\]
\end{definition}

A \emph{projective complex K3 surface} is a connected smooth projective
surface $X$ with $\omega_X\simeq\OO_X$ and $H^1(X,\OO_X)=0$.
For a K3 surface, $E\otimes\omega_X\simeq E$ is automatic, so the
self-Ext condition with $d=2$ suffices.

In particular, $\OO_X$ is spherical on a K3 surface, since
$\Ext_X^i(\OO_X,\OO_X)\simeq H^i(X,\OO_X)$.

For a spherical object $E$, the spherical twist is defined by the
evaluation triangle
\begin{equation}\label{eq:twist-triangle}
 \RHom(E,F)\otimes E\longrightarrow F\longrightarrow T_E(F)
 \longrightarrow \RHom(E,F)\otimes E[1].
\end{equation}
The construction is made functorially in a dg enhancement of $\Db(X)$.

\begin{theorem}[{Seidel--Thomas, \cite[Theorem~1.2]{ST}}]\label{p3:2.26}
The spherical twist $T_E$ along a spherical object is an exact
autoequivalence of $\Db(X)$.
\end{theorem}

Now let $X$ be a K3 surface and let $A\in\Db(X)$ be spherical. The spherical twist
$T_A$ is the Fourier--Mukai autoequivalence with evaluation-cone kernel
\[
 \mathcal T_A:=\Cone(A^\vee\boxtimes A\longrightarrow\OO_{\Delta_X})
\]
formed in the enhancement; see \cite[(1.1) and Lemma~3.2]{ST}.
The construction of its evaluation map and the calculation of its
Fourier--Mukai action are given in \cref{ex:fm-spherical-kernel}.

The twist identities used below are
\begin{equation}\label{eq:twist-basic}
  T_A(A)\simeq A[-1],
  \qquad
  \Phi T_A\Phi^{-1}\simeq T_{\Phi(A)},
  \qquad
  T_{A[m]}\simeq T_A
\end{equation}
for every autoequivalence $\Phi$ and $m\in\mathbb Z$;
see \cite[\S2b]{ST} and \cite[Lemma~8.21]{HuyFM}.

On numerical $K$-theory,
\begin{equation}\label{eq:reflection}
  [T_A(E)]=[E]-\chi(A,E)[A].
\end{equation}
In particular the numerical action of $T_A$ is the reflection in the
$(-2)$-class $v(A)$ and has order two.

\begin{definition}[{\cite{HT}}]\label{def:projective-space-object}
Let $X$ be a smooth projective complex variety of dimension $2d$.
An object $E\in\Db(X)$ is called a \emph{$\mathbb P^d$-object} if
$E\otimes\omega_X\simeq E$ and
\[
 \Ext^*(E,E)\simeq\mathbb C[h]/(h^{d+1}),\qquad |h|=2,
\]
as graded algebras.
\end{definition}

A $\mathbb P^d$-object $E$ has an associated $\mathbb P^d$-twist $P_E$.
For $d=1$ on a K3 surface, this is the same class of objects
as the spherical objects and $P_E\simeq T_E^2$. The kernel construction
needed in the proof is given in \cref{sec:gerbe-HT-kernels}.

\paragraph{The Mukai lattice and the cohomological representation.}

Now let $X$ be a complex K3 surface. For
$(r_1,D_1,s_1),(r_2,D_2,s_2)\in
H^0(X,\mathbb Z)\oplus H^2(X,\mathbb Z)\oplus H^4(X,\mathbb Z)$,
the Mukai symmetric bilinear form is
\[
 ((r_1,D_1,s_1),(r_2,D_2,s_2))=D_1\cdot D_2-r_1s_2-r_2s_1.
\]
It makes $H^{\mathrm{even}}(X,\mathbb Z)$ an even, nondegenerate lattice
of signature $(4,20)$. The Mukai vector of $E\in\Db(X)$ is
\[
 v(E)=(r(E),c_1(E),s(E))
 :=\operatorname{ch}(E)\sqrt{\operatorname{td}(X)}
 \in N(X):=\mathbb Z\oplus\operatorname{NS}(X)\oplus\mathbb Z,
\]
where $\operatorname{NS}(X)$ is the N\'eron--Severi group,
$\operatorname{ch}(E)$ is the Chern character, and
$s(E)=\operatorname{ch}_2(E)+r(E)$. The algebraic Mukai lattice $N(X)$
has signature $(2,\rho(X))$, where $\rho(X)$ is the Picard number.
It identifies with the numerical Grothendieck group $N(\Db(X))$, the quotient of $K_0(\Db(X))$ by the radical of the Euler pairing. Riemann--Roch gives
\begin{equation}\label{eq:rr}
 \chi(E,F)=\sum_i(-1)^i\dim_{\mathbb C}\Ext^i(E,F)
 =-(v(E),v(F)).
\end{equation}

\begin{definition}\label{p3:2.28}
The \emph{Mukai lattice} is
\[
 \Mukai(X,\mathbb Z)
 :=\bigl(H^0(X,\mathbb Z)\oplus H^2(X,\mathbb Z)
              \oplus H^4(X,\mathbb Z),(\ ,\ )\bigr).
\]
Its weight-two Hodge structure has
$\Mukai^{2,0}(X)=H^{2,0}(X)$ and
$\Mukai^{1,1}(X)=H^0(X,\mathbb C)\oplus H^{1,1}(X)
\oplus H^4(X,\mathbb C)$.
\end{definition}

Mukai's theorem associates to every exact autoequivalence $\Phi$ a
Hodge isometry $\Phi^H$ of the integral Mukai lattice. Thus there is a
representation
\[
 \varpi:\Aut(\Db(X))\longrightarrow
 O_{\mathrm{Hodge}}(\Mukai(X,\mathbb Z)),\qquad
 \Phi\longmapsto\Phi^H.
\]
Write
\[
 \Aut^0(\Db(X)):=\ker\varpi=\Torr(\Db(X)).
\]

The squares of spherical twists lie in this kernel, since their
cohomological actions are reflections of order two.

For a K3 surface with $\operatorname{Pic}(X)=\mathbb ZH$, where $H$ is ample,
write $H^2=2d$. A positive Mukai root is a vector
\[
  \rho=(r,\ell H,s),\qquad r>0,\qquad rs-d\ell^2=1.
\]
Write $\Delta^+(X)$ for the set of positive Mukai roots.
Let $E_\rho$ be the unique $\mu_H$-stable spherical vector bundle of
Mukai vector $\rho$; existence and local freeness are recalled in
\cite[\S3.4]{NVdB}. Here $\mu_H$ denotes the slope
$\mu_H(V)=c_1(V)\cdot H/\operatorname{rk}(V)$.
For clarity, uniqueness also follows directly from stability and
Riemann--Roch. If $E$ and $E'$ are two such bundles and are not
isomorphic, stability at the same slope implies
\[
 \Hom(E,E')=\Hom(E',E)=0.
\]
Serre duality and \eqref{eq:rr} would then give
\[
 2=-(\rho,\rho)=\chi(E,E')=-\dim\Ext^1(E,E')\le0,
\]
a contradiction. Thus $E\simeq E'$.

If $S$ is spherical, then $v(S)^2=-2$ by \eqref{eq:rr}.
A rank-zero vector $(0,\ell H,s)$ has square $2d\ell^2\ge0$,
so $v(S)$ has nonzero rank. After a shift if necessary, its rank is
positive and $v(S)$ is a positive root $\rho$.
The following orbit theorem then allows us to replace $S$ by $E_\rho$
by conjugating the corresponding twist.

\begin{theorem}[{\cite[Remark~6.10]{BayerBridgeland},
\cite[Theorem~3.25]{NVdB}}]\label{p3:2.34}
For a K3 surface of Picard rank one, $\Torr(\Db(X))$ acts transitively
on spherical objects with any fixed Mukai vector. Thus if $S,S'\in\Db(X)$
are spherical and $v(S)=v(S')$, then
\[
 g(S)\simeq S'\qquad\text{for some }g\in\Torr(\Db(X)).
\]
\end{theorem}

We also need to express the Torelli factor $\Psi$ in $T_S\Psi$ in terms
of spherical twists. The generators are given by the following theorem.

\begin{theorem}[{\cite[Theorem~1.4]{BayerBridgeland}}]\label{p3:2.36}
For a K3 surface of Picard rank one, $\Torr(\Db(X))$ is the product
of $\mathbb Z$, acting by even shifts, with the free group generated
by $T_E^2$ for spherical vector bundles $E$.
\end{theorem}

When $\operatorname{Pic}(X)=\mathbb ZH$, the generators are the
$\mathbb P^1$-twists
\[
  P_{E_\rho}\simeq T_{E_\rho}^2.
\]
With the indexing by positive Mukai roots introduced above,
\cref{p3:2.36} takes the form
\cite[Theorems~3.25--3.26]{NVdB}
\begin{equation}\label{eq:torelli-free-product}
  \Torr(\Db(X))
  =\langle[2]\rangle\times
   \mathbb F_X,
  \qquad
  \mathbb F_X
  =\mathop{\ast}_{\rho\in\Delta^+(X)}\langle P_{E_\rho}\rangle,
\end{equation}
where $\mathbb F_X$ is the free group on the displayed basis.  For a fixed
root
$\delta$, let
\[
  \nu_\delta:\mathbb F_X\longrightarrow\mathbb Z
\]
be the $P_{E_\delta}$-coordinate in the abelianization of $\mathbb F_X$,
equivalently the total exponent sum of $P_{E_\delta}$ in a reduced word.

\paragraph{Elliptic curves.}
Let $E$ be a smooth complex elliptic curve. Rank and degree identify
$N(E)$ with $\mathbb Z^2$, and an autoequivalence $\Phi$ acts by
a matrix $M=N(\Phi)\in\operatorname{SL}(2,\mathbb Z)$
\cite[\S5.3]{KKO}. For $M\ne\pm I$, the numerical action is elliptic,
parabolic or hyperbolic according as $|\operatorname{tr}M|$ is less
than, equal to or greater than two. These cases correspond respectively
to periodic, reducible and pseudo-Anosov autoequivalences in the
classification of Kikuta--Koseki--Ouchi
\cite[Propositions~5.16, 5.17, 5.19 and Theorem~5.20]{KKO}.
Under the identification of $\operatorname{SL}(2,\mathbb Z)$ with the
mapping class group of the oriented torus, the three cases correspond
respectively to periodic, infinite-order reducible, and Anosov mapping
classes \cite[\S13.1]{FarbMargalit}.

Categorical entropy and polynomial categorical entropy describe this
classification numerically.

\begin{theorem}[Fan--Fu--Ouchi, {\cite[Theorem~6.21]{FFO}}]\label{thm:elliptic-entropy}
Let $E$ be an elliptic curve over an algebraically closed field,
let $\Phi\in\Aut(\Db(E))$, and write $M=N(\Phi)\in\operatorname{SL}(2,\mathbb Z)$
for its action on the numerical Grothendieck group. Then
\begin{enumerate}[label=\textup{(\roman*)}]
\item $\hcat(\Phi)=\hpol(\Phi)=0$ if and only if
$|\operatorname{tr}M|<2$ or $M=\pm I$.
\item $\hcat(\Phi)=0$ and $\hpol(\Phi)>0$ if and only if
$|\operatorname{tr}M|=2$ and $M\ne\pm I$. In this case, $\hpol(\Phi)=1$.
\item $\hcat(\Phi)>0$ if and only if $|\operatorname{tr}M|>2$.
In this case, $\hpol(\Phi)=0$.
\end{enumerate}
Moreover, $\hpol(\Phi)=s(M)$, where $s(M)$ is one less than the largest
size of a Jordan block of $M$ whose eigenvalue has modulus equal to the
spectral radius of $M$.
\end{theorem}

It is therefore natural to seek an analogous classification in higher
dimensions, starting with K3 surfaces.

\paragraph{Mukai roots and the Fan--Lai classification.}
Let $X$ have $\operatorname{Pic}(X)=\mathbb ZH$ with $H^2=2d$.
The upper half-plane parametrizes the positive isotropic lines in the
distinguished component of the period domain via $z\mapsto\mathbb C e^{zH}$.
Indeed, for $e^{zH}=(1,zH,dz^2)$ the Mukai pairing gives
\[
 (e^{zH},e^{zH})=0,\qquad
 (e^{zH},\overline{e^{zH}})=4d(\operatorname{Im}z)^2.
\]
Conversely, normalizing the first coordinate of a positive isotropic
line to $1$ forces the last coordinate to be $dz^2$ when the middle
coordinate is $zH$. The distinguished component has $\operatorname{Im}z>0$.
For each Mukai root $\delta$, the equation $(e^{zH},\delta)=0$ singles
out a point $z_\delta$ of the upper half-plane. The assignment
$\delta\mapsto z_\delta$ is equivariant for the action of
$\Aut(\Db(X))$ and identifies roots up to sign with these $(-2)$-points
\cite[\S4.1]{FanLai}. When $d=1,2,4$, these points form a single orbit
\cite[Lemma~4.5]{FanLai}; the shift $[1]$ changes the sign of a Mukai vector.

\begin{corollary}[Spherical Mukai vectors,
{\cite[\S4.1 and Lemma~4.5]{FanLai}}]
\label{cor:fan-lai-root-orbit}
Let $\operatorname{Pic}(X)=\mathbb ZH$, with $H$ ample and
$H^2\in\{2,4,8\}$. For every $\delta\in N(X)$ with
$(\delta,\delta)=-2$, there exists $G\in\Aut(\Db(X))$ such that
\[
 G^H(\delta)=v(\OO_X)=(1,0,1).
\]
\end{corollary}

This orbit calculation is used in \cref{sec:small-degree-examples} for
the three degrees just listed. Fan--Lai's classification below applies
in every degree when $X$ has Picard rank one. It assigns a type to each
nontrivial coset $\Phi\widetilde{\mathcal I}(\Db(X))$, where
$\widetilde{\mathcal I}(\Db(X))$ is the subgroup defined in
\hyperref[intro:extended-torelli]{the introduction}. Write $N(\Phi)$ for
the action of $\Phi$ on $N(X)$ and $\rho(N(\Phi))$ for its spectral radius.

\begin{proposition}[{cf.\ \cite[Proposition--Definition~6.2]{FanLai}}]\label{p3:2.68}
Let $\Phi\notin\widetilde{\mathcal I}(\Db(X))$. Exactly one of the following holds.
\begin{enumerate}[label=\textup{(\arabic*)}]
\item There is $\Psi\in\widetilde{\mathcal I}(\Db(X))$ such that
$(\Phi\Psi)^m\simeq[k]$ for some $m>0$ and $k\in\mathbb Z$.
\item There is a class $\delta\in N(X)$ with $\delta^2=-2$ and
$N(\Phi)\delta=\pm\delta$.
\item There is $0\ne w\in N(X)$ with $w^2=0$ and $N(\Phi)w=\pm w$.
Equivalently, a representative of the coset obtained by composing
with a shift fixes $w$.
\item $\rho(N(\Phi))>1$.
\end{enumerate}
These are called the \emph{finite-order}, \emph{$(-2)$-reducible},
\emph{$0$-reducible}, and \emph{pseudo-Anosov} types, respectively.
\end{proposition}

Condition~(2) holds if and only if either $\Phi\Psi\simeq T_S$
for some $\Psi\in\widetilde{\mathcal I}(\Db(X))$ and some spherical
object $S$, as in \cite[Proposition--Definition~6.2(b)]{FanLai}, or
$H^2=6$ and the projective action of $\Phi$ is a rotation of order
three or six about a $(-2)$-point with stabilizer of order six
\cite[Lemma~4.5]{FanLai}.

As Fan and Lai observe \cite[Remark~6.3]{FanLai}, this classification
is analogous to the classical Nielsen--Thurston classification \cite{Thurston}.
A periodic mapping class has a positive power isotopic to the identity.
In (1), the coset has a representative whose positive power is a shift.

An infinite-order reducible mapping class preserves a collection of
pairwise disjoint essential simple closed curves. In (2) and (3),
$N(\Phi)$ fixes an integral Mukai class up to sign. The square of the
class distinguishes the two cases. In (2), $N(\Phi)\delta=\pm\delta$
for some Mukai root $\delta$, or equivalently the projective action fixes
the root point $z_\delta$. A spherical twist $T_S$ illustrates this case. Just as a Dehn
twist preserves its defining curve, $T_S$ preserves $S$ up to shift.
Indeed, $T_S(S)\simeq S[-1]$, so $N(T_S)v(S)=-v(S)$ and the projective
action of $T_S$ fixes $z_{v(S)}$. In (3), the projective
action fixes the rational cusp determined by the isotropic class $w$.

Finally, a pseudo-Anosov mapping class scales its two invariant
measured foliations by $\lambda$ and $\lambda^{-1}$ for some $\lambda>1$.
In (4), $N(\Phi)$ likewise has two real eigenlines on which the
eigenvalues have absolute values $\rho(N(\Phi))$ and $\rho(N(\Phi))^{-1}$.

\paragraph{Entropy and the Fan--Lai question.}
As in the elliptic-curve case, one can ask whether categorical entropy
and polynomial categorical entropy distinguish these types. For a
$0$-reducible coset, Fan--Lai construct a representative of zero
categorical entropy \cite[Proposition~6.5]{FanLai}. A spherical twist
$T_S$ gives a $(-2)$-reducible coset and satisfies $\hcat(T_S)=0$ and $\hpol(T_S)=1$
\cite[discussion following Question~6.7]{FanLai}. Fan--Lai ask whether
polynomial categorical entropy is positive for every representative
of this coset whose categorical entropy vanishes.

\begin{question}[{\cite[Question~6.7]{FanLai}}]\label{p3:2.71}
Let $X$ be a K3 surface of Picard rank one and let $S\in\Db(X)$ be
spherical. Is it true that
\[
 \hpol(T_S\Psi)>0
\]
for every $\Psi\in\widetilde{\mathcal I}(\Db(X))$ satisfying
$\hcat(T_S\Psi)=0$?
\end{question}

Fan--Lai relate an affirmative answer to this question to the entropy
classification as follows.

\begin{proposition}[{\cite[Proposition~6.8]{FanLai}}]\label{p3:2.72}
Assume that \cref{p3:2.71} has an affirmative answer.
Then for every $\Phi\notin\widetilde{\mathcal I}(\Db(X))$ the following hold.
\begin{enumerate}[label=\textup{(\arabic*)}]
\item $\Phi$ is of finite-order type if and only if there is
$\Psi\in\widetilde{\mathcal I}(\Db(X))$ with
\[
 \hcat(\Phi\Psi)=\hpol(\Phi\Psi)=0.
\]
\item $\Phi$ is reducible, of either $(-2)$- or $0$-type, if and only if
there is $\Psi\in\widetilde{\mathcal I}(\Db(X))$ with
$\hcat(\Phi\Psi)=0$, and every
$\Psi'\in\widetilde{\mathcal I}(\Db(X))$ satisfying
$\hcat(\Phi\Psi')=0$ also satisfies $\hpol(\Phi\Psi')>0$.
\item $\Phi$ is of pseudo-Anosov type if and only if
$\hcat(\Phi\Psi)>0$ for every
$\Psi\in\widetilde{\mathcal I}(\Db(X))$.
\end{enumerate}
Moreover, polynomial entropy distinguishes the two reducible types:
\begin{enumerate}[label=\textup{(\roman*)}]
\item If $\Phi$ is $(-2)$-reducible, there exists
$\Psi\in\widetilde{\mathcal I}(\Db(X))$ such that
\[
 \hcat(\Phi\Psi)=0,\qquad 0<\hpol(\Phi\Psi)\le1.
\]
\item If $\Phi$ is $0$-reducible, every
$\Psi\in\widetilde{\mathcal I}(\Db(X))$ with
$\hcat(\Phi\Psi)=0$ satisfies $\hpol(\Phi\Psi)\ge2$.
\end{enumerate}
\end{proposition}

\begin{proof}
We use the proof of \cite[Proposition~6.8]{FanLai}. In the exceptional
degree-six case of \cref{p3:2.68}(2), \cref{prop:degree-six-root-entropy}
shows that each such coset contains a representative with
$(\hcat,\hpol)=(0,1)$ and that every representative $\Upsilon$ in that coset
with $\hcat(\Upsilon)=0$ satisfies $\hpol(\Upsilon)\ge1$.
\end{proof}

\subsection{Formal families and their categorical generic fibres}
\label{sec:formal-families}

To answer \cref{p3:2.71}, we will prove the stronger lower bound
$\hpol(T_S\Psi)\ge1$ whenever $\hcat(T_S\Psi)=0$. We first treat
$\Psi\in\Torr(\Db(X))$. On a suitable formal K3 deformation, the
generic functor becomes a power of a single spherical twist up to shift.
We compute the growth of total Ext-dimensions there and use base change
in \cref{prop:entropy-transfer} to transfer the lower bound to the special fibre.

Let
\[
  R:=\mathbb C[[t]],
  \qquad
  k:=R/(t)=\mathbb C,
  \qquad
  K:=\mathbb C((t)).
\]
A smooth proper formal deformation
$\pi\colon\cX\to\Spf R$ is the compatible system of its infinitesimal
thickenings
\[
  X_n\longrightarrow\Spec R_n,
  \qquad R_n:=\mathbb C[t]/(t^{n+1}),
\]
with special fibre $X_0=X$.  When $X$ is a K3 surface we call this a
\emph{formal K3 deformation}.  The $X_n$ are infinitesimal thickenings
over Artinian rings.  The underlying topological space of $\Spf R$ consists of the single
closed point $(t)$, and the fibre over this point is $X$.

\begin{lemma}\label{lem:minimal-complex}
If \(C\in\operatorname{Perf}(R)\) and
\(C\otimes_R^{\mathbf L}k\simeq k\oplus k[-2]\), then
\(C\simeq R\oplus R[-2]\).
\end{lemma}
\begin{proof}
Choose a bounded finite free representative \((P^\bullet,d_P)\) of \(C\),
where \(d_P^i:P^i\to P^{i+1}\) denotes its differential.
If some entry of the matrix of \(d_P^i\) is a unit, changes of bases give
\[
 P^i=R\oplus U,\qquad P^{i+1}=R\oplus V,\qquad
 d_P^i=\begin{pmatrix}1&0\\0&D\end{pmatrix}.
\]
Here \(D:U\to V\). Replace $P^{i},P^{i+1},d^{i}_{P}$ in $P^{\bullet}$
with $U,V,D$, respectively. The new complex is quasi-isomorphic to $P^{\bullet}$.

Repeat this process. Since each cancellation decreases the total rank, the process terminates.
The remaining complex, still denoted \(P^\bullet\), has no unit entries
in its differentials. Since the nonunits of \(R\) are exactly the elements of \((t)\), we have
\[
 d_P^i(P^i)\subseteq tP^{i+1}\quad\text{for every }i,
 \text{so}\quad  d_P\otimes_R k=0.
\]
Consequently
\[
 \operatorname{rank}_R P^i
 =\dim_k(P^i\otimes_R k)
 =\dim_k H^i(C\otimes_R^{\mathbf L}k)
 =\begin{cases}1&i=0,2,\\0&\text{otherwise}.\end{cases}
\]
Thus only \(P^0\simeq R\) and \(P^2\simeq R\) are nonzero.
There are no adjacent nonzero terms, so \(d_P=0\) and
\(C\simeq R\oplus R[-2]\).
\end{proof}

We will also use the following local form of derived Nakayama:

\begin{lemma} If $V$ is
perfect on a formal scheme, or on one of the finite-band gerbes below, then
\begin{equation}\label{eq:perfect-nakayama}
 V\otimes_R^{\mathbf L}k=0\quad\Longrightarrow\quad V=0.
\end{equation}
\end{lemma}

\begin{proof}
To verify it, work at a local ring $A$ of an étale chart, with maximal
ideal $\mathfrak m$ containing $t$. Tensoring further with
$A/\mathfrak m$ gives zero. Cancel unit entries in a bounded free
representative of $V$ as in \cref{lem:minimal-complex}. The remaining
differentials lie in $\mathfrak m$, so its reduction modulo $\mathfrak m$ has zero
differential. Its vanishing forces every free rank to be zero.
So the stalks vanish, and étale descent gives \eqref{eq:perfect-nakayama}.
\end{proof}

\paragraph{Derived restrictions and the operations used below.}
We spell out the identifications before applying them to the formal
family. All tensor products in the following calculations are derived
unless one factor is explicitly locally free. For a morphism $g$, write
$Lg^*$ for derived pullback; we omit $L$ when $g$ is flat or when
the displayed argument is a locally free sheaf.
All statements about cones are made in a fixed enhancement.

Let $p:\cX\to\Spf R$ be the structure morphism.
An $\OO_{\Spf R}$-module is an $R$-module, and
$(p_*M)(\Spf R)=\Gamma(\cX,M)$. Applying both functors to the same
injective resolution identifies
\[
 Rp_*M\simeq R\Gamma(\cX,M)
 \quad\text{as a complex of }R\text{-modules}.
\]
For a bounded coherent complex $M$ on a smooth proper formal scheme,
proper formal cohomology gives bounded finitely generated
$R$-cohomology \cite[Proposition~2.10]{HMSformal}.
Every finite $R$-module has a free resolution of length at most one,
since $R$ is a discrete valuation ring. The finitely many truncation
triangles then imply $R\Gamma(\cX,M)\in\operatorname{Perf}(R)$.

For perfect $P$, the internal Hom is
$R\mathcal Hom(P,M)\simeq P^\vee\otimes^{\mathbf L}M$.
Locally represent $P$ by a bounded finite free complex. Termwise
tensor--Hom and the total-complex differential give
\begin{equation}\label{eq:perfect-operation-pullback}
\begin{aligned}
 Lg^*(P\otimes^{\mathbf L}M)&\simeq Lg^*P\otimes^{\mathbf L}Lg^*M,\\
 Lg^*(P^\vee)&\simeq(Lg^*P)^\vee,\\
 Lg^*R\mathcal Hom(P,M)&\simeq
 R\mathcal Hom(Lg^*P,Lg^*M).
\end{aligned}
\end{equation}
Derived pullback also preserves cones: applying a
flat resolution to the matrix differential of a cone gives the cone
of the pulled-back map. Finally, associativity of derived tensor
gives $Lg^*Lf^*\simeq L(f\circ g)^*$.

The projection formula used here has a perfect factor on the target.
For a proper morphism $f:Z\to W$, a perfect complex $P$ on $W$, and a
bounded coherent sheaf complex $M$ on $Z$, the natural map is an isomorphism.
\begin{equation}\label{eq:projection-formula-explicit}
 Rf_*M\otimes^{\mathbf L}P
 \longrightarrow Rf_*(M\otimes^{\mathbf L}Lf^*P).
\end{equation}

For base change, consider a cartesian square
\[
\begin{array}{ccc}
 Z'&\xrightarrow{g'}&Z\\
 {\scriptstyle f'}\downarrow&&\downarrow{\scriptstyle f}\\
 W'&\xrightarrow{g}&W .
\end{array}
\]
The canonical map is obtained by applying the unit for
$Lg'^*\dashv Rg'_*$, commuting the two pushforwards, and using
$Lg^*\dashv Rg_*$:
\begin{equation}\label{eq:derived-base-change-map}
 Lg^*Rf_*M\longrightarrow Rf'_*Lg'^*M.
\end{equation}
For schemes this is an isomorphism when $f$ is quasi-compact and
quasi-separated and the square is Tor-independent
\cite[\href{https://stacks.math.columbia.edu/tag/08IB}{Tag 08IB}]{StacksProject}. In the projection squares below,
$f$ is smooth and proper, hence flat; locally
$\operatorname{Tor}^{\OO_W}_i(\OO_Z,\OO_{W'})=0$ for $i>0$.
The perfect inputs and properness keep the direct images bounded
and coherent.

Here is also a direct verification for the formal restrictions needed
in this paper. Suppose $Z,W$ are flat over $R$, $f:Z\to W$ is proper,
$W'=W_n$, and $Z'=Z_n$, where $R_n=R/(t^{n+1})$.
The two-term free resolution $[R\xrightarrow{t^{n+1}}R]$ of $R_n$
gives, on the underlying formal spaces,
\[
\begin{aligned}
 g_*Lg^*N&\simeq\Cone(t^{n+1}:N\to N),\\
 g'_*Lg'^*M&\simeq\Cone(t^{n+1}:M\to M).
\end{aligned}
\]
The closed-immersion pushforwards here are exact; the identifications
use flatness over $R$ of $\OO_W$ and $\OO_Z$, respectively.
After applying $g_*$ to \eqref{eq:derived-base-change-map}, its two
sides are identified by
\[
\begin{aligned}
 g_*Lg^*Rf_*M
 &\simeq\Cone(t^{n+1}:Rf_*M\to Rf_*M)\\
 &\simeq Rf_*\Cone(t^{n+1}:M\to M)\\
 &\simeq Rf_*g'_*Lg'^*M
 =g_*Rf'_*Lg'^*M.
\end{aligned}
\]
These are the natural cone maps induced by the displayed resolution.
Since the closed-immersion pushforward $g_*$ is exact and faithful,
the base-change map \eqref{eq:derived-base-change-map} is an isomorphism.
In particular, for $i_n:Z_n\hookrightarrow Z$ and $M$ perfect,
\begin{equation}\label{eq:formal-global-sections-base-change}
 R\Gamma(Z,M)\otimes_R^{\mathbf L}R_n
 \simeq R\Gamma(Z_n,Li_n^*M).
\end{equation}
For flat projection base changes between smooth formal products, the
same natural map \eqref{eq:derived-base-change-map} is an isomorphism.
To verify this, let $M\in\operatorname{Perf}(Z)$ and write
\[
 \beta_M:Lg^*Rf_*M\longrightarrow Rf'_*Lg'^*M,
 \qquad C_\beta:=\Cone(\beta_M).
\]
The calculation above identifies the reduction $\beta_{M,0}$ of
$\beta_M$ modulo $t$ with the scheme base-change map on the special
fibres. By flat base change, $\beta_{M,0}$ is an isomorphism, so
\[
 C_\beta\otimes_R^{\mathbf L}k
 \simeq\Cone(\beta_{M,0})=0.
\]
Properness gives bounded coherent direct images, and regularity of
the smooth formal targets makes them perfect. Since derived pullback
preserves perfect complexes, $C_\beta\in\operatorname{Perf}(W')$.
Consequently, derived Nakayama \eqref{eq:perfect-nakayama} gives
\[
 C_\beta\otimes_R^{\mathbf L}k=0
 \quad\Longrightarrow\quad C_\beta=0
 \quad\Longrightarrow\quad\beta_M\text{ is an isomorphism}.
\]

\begin{lemma}\label{lem:formal-canonical}
For a smooth proper formal K3 deformation \(p:\cX\to\Spf R\),
\[
 \omega_{\cX/R}\simeq\OO_{\cX},\qquad
 \mathbf R p_*\OO_{\cX}\simeq R\oplus R[-2].
\]
\end{lemma}
\begin{proof}
The triviality of $\omega_{\cX/R}$ is stated in
\cite[end of \S3.2, after Proposition~3.5]{HMSformal}.

Set $C:=\mathbf R p_*\OO_{\cX}\in\operatorname{Perf}(R)$.
Derived base change \cite[Lemma~3.1(i)]{HMSformal} gives
\[
 C\otimes_R^{\mathbf L}k\simeq\mathbf R\Gamma(X,\OO_X)
 \simeq k\oplus k[-2].
\]
By \cref{lem:minimal-complex}, $C\simeq R\oplus R[-2]$.
\end{proof}

Fix a trivialization $\omega_{\cX/R}\simeq\OO_{\cX}$ as above.
Write $\Db(\cX):=D^b_{\mathrm{coh}}(\OO_{\cX}\text{-Mod})$.
The categorical generic fibre is the Verdier quotient
\[
 \Db(\cX_K):=\Db(\cX)/\Db_{t\text{-tors}}(\cX),
\]
where the denominator consists of complexes with $t$-power-torsion
cohomology.
The category is proper over $K$ and has Serre functor $[2]$
\cite[Proposition~3.5]{HMSformal}.
For two objects on the formal family, the following proposition computes
their derived Hom on both fibres from a single perfect $R$-complex
by tensoring with $k$ on the special fibre and with $K$ on the
categorical generic fibre.
\begin{proposition}[{\cite[Proposition~2.9, \S2.3, and Lemma~3.1(i)]{HMSformal}}]
\label{prop:formal-hom-base-change}
Let $p:\cX\to\Spf R$ be a smooth proper formal K3 deformation
with special fibre $i:X\hookrightarrow\cX$. For $M,N\in\Db(\cX)$,
put $M_0:=Li^*M$ and $N_0:=Li^*N$, and let $M_K,N_K$ denote
the images of $M,N$ in $\Db(\cX_K)$. Then
$\RHom_{\cX}(M,N)\in\operatorname{Perf}(R)$, and there are natural
isomorphisms
\begin{equation}\label{eq:formal-hom-base-change}
\begin{aligned}
 \RHom_{\cX}(M,N)\otimes_R^L k
   &\simeq\RHom_X(M_0,N_0),\\
 \RHom_{\cX}(M,N)\otimes_R K
   &\simeq\RHom_{\Db(\cX_K)}(M_K,N_K).
\end{aligned}
\end{equation}
\end{proposition}

Every $R$-linear derived functor used below preserves this torsion
subcategory: if $t^a\id_M=0$, then
$t^a\id_{F(M)}=F(t^a\id_M)=0$. For tensor products the same argument
applies in each variable. Thus pullback, proper pushforward, tensor
products and their natural maps descend to the categorical quotient.
In particular, a composite descends to the composite of the descended
functors, as in \cite[\S2.3]{HMSformal}. 

We will also use the following form of relative duality:

\begin{proposition}[Relative duality, {\cite[Lemma~3.4 and its proof]{HMSformal}}]
\label{prop:formal-relative-duality}
Let $q:Z\to\Spf R$ be a smooth proper formal scheme of relative
dimension $d$. For every $P\in\operatorname{Perf}(Z)$, there are
functorial isomorphisms
\begin{equation}\label{eq:formal-duality-explicit}
\begin{aligned}
 R\Gamma(Z,P)^{\vee_R}
 &=\RHom_R(Rq_*P,R)\\
 &\simeq\RHom_Z(P,\omega_{Z/R}[d])
 =R\Gamma(Z,P^\vee\otimes\omega_{Z/R})[d].
\end{aligned}
\end{equation}
These duality isomorphisms and the relative trace
$R\Gamma(Z,\omega_{Z/R}[d])\to R$ are compatible with reduction to
$Z_n:=Z\times_R R_n$, under
$\omega_{Z/R}|_{Z_n}\simeq\omega_{Z_n/R_n}$, and with scalar
extension to $K$.
\end{proposition}

\subsection{Fourier--Mukai transforms and kernels}
\label{sec:fourier-mukai-prelim}

We first work with smooth projective varieties over $k$. All kernels are perfect.
In the formulas in this subsection, tensor products are derived;
pullbacks along product projections are flat and are written without
$L$. We then give the relative versions for the formal families of
\cref{sec:formal-families}. Our convention is that a kernel on
$X\times Y$ acts from $X$ to $Y$.

\begin{definition}\label{def:fm-transform}
Let $p_1:X\times Y\to X$ and $p_2:X\times Y\to Y$ be the projections.
For $\mathcal Q\in\Db(X\times Y)$, its \emph{Fourier--Mukai transform}
is the exact functor
\[
 \Phi_{\mathcal Q}:\Db(X)\longrightarrow\Db(Y),\qquad
 M\longmapsto Rp_{2*}(p_1^*M\otimes\mathcal Q).
\]
The object $\mathcal Q$ is called its \emph{kernel}. If
$\Phi_{\mathcal Q}$ is an equivalence, it is a Fourier--Mukai equivalence.
\end{definition}

Pullback and tensor product preserve perfect complexes. Properness
gives bounded coherent direct images, and smoothness of $Y$ makes
these perfect. Hence $\Phi_{\mathcal Q}(M)\in\Db(Y)$ for every $M\in\Db(X)$.
See also \cite[\href{https://stacks.math.columbia.edu/tag/0FYP}{Section~57.8}]{StacksProject}.
A kernel morphism $u:\mathcal Q\to\mathcal Q'$ induces the natural
transformation with components
\[
 \Phi_u(M)=Rp_{2*}(\id_{p_1^*M}\otimes u).
\]
In particular, a distinguished triangle of kernels gives, for every
$M$, a distinguished triangle of their values.

\begin{proposition}
\label{prop:fm-elementary-kernels}
Write $\Delta_X:X\hookrightarrow X\times X$ for the diagonal and
$\OO_{\Delta_X}:=\Delta_{X*}\OO_X$. Then
\begin{equation}\label{eq:fm-identity-kernel}
 \Phi_{\OO_{\Delta_X}}\simeq\id_{\Db(X)}.
\end{equation}
For $E\in\Db(X)$ and $B\in\Db(Y)$, put
$E^\vee\boxtimes B=p_1^*E^\vee\otimes p_2^*B$. Its action is
\begin{equation}\label{eq:fm-external-product}
 \Phi_{E^\vee\boxtimes B}(M)
 \simeq\RHom_X(E,M)\otimes_k B.
\end{equation}
\end{proposition}
\noindent
The first formula is \cite[Example~5.4(i)]{HuyFM}, and the second follows
from \cite[Exercise~5.13(i)]{HuyFM} applied to the kernels $E^\vee$ on
$X\times\Spec k$ and $B$ on $\Spec k\times Y$.

For example, if $L$ is a line bundle on $X$, the projection formula gives
\[
 \Phi_{\Delta_{X*}L}(M)
 \simeq Rp_{2*}\Delta_{X*}(L\Delta_X^*p_1^*M\otimes L)
 \simeq M\otimes L.
\]
Shifting a kernel shifts every value of its transform. In particular,
$\OO_{\Delta_X}[m]$ represents the shift $[m]$.
The two kernels in \cref{prop:fm-elementary-kernels} also give the
two terms in the evaluation triangle defining a spherical twist.

\begin{example}[Evaluation cones and spherical twists]
\label{ex:fm-spherical-kernel}
Let $E\in\Db(X)$. Adjunction along the diagonal gives
\[
 \Hom_{X\times X}(E^\vee\boxtimes E,\Delta_{X*}\OO_X)
 \simeq\Hom_X(E^\vee\otimes E,\OO_X).
\]
Let $e:E^\vee\boxtimes E\to\OO_{\Delta_X}$ correspond to
$\operatorname{ev}_E$. By \cref{prop:fm-elementary-kernels}, its
transform is the evaluation map
\[
 \Phi_e(M):\RHom_X(E,M)\otimes_k E\longrightarrow M,
 \qquad f\otimes v\longmapsto f(v)
\]
in a complex model, with the usual graded signs.
Consequently the kernel
\[
 \mathcal T_E:=\Cone(E^\vee\boxtimes E\xrightarrow{e}\OO_{\Delta_X})
\]
acts by the triangle
\[
 \RHom_X(E,M)\otimes_k E\longrightarrow M
 \longrightarrow\Phi_{\mathcal T_E}(M)\longrightarrow.
\]
For spherical $E$, this is $T_E$ by \cref{p3:2.26}.
In particular, on a K3 surface
\[
\begin{aligned}
 \mathcal T_{\OO_X}
 &=\Cone(\OO_{X\times X}\longrightarrow\OO_{\Delta_X}),\\
 \Phi_{\mathcal T_{\OO_X}}(M)
 &=\Cone(R\Gamma(X,M)\otimes_k\OO_X\longrightarrow M).
\end{aligned}
\]
\end{example}

Orlov's representability theorem ensures that every $k$-linear exact
equivalence $\Db(X)\to\Db(Y)$ between smooth projective varieties is a
Fourier--Mukai transform, with kernel unique up to isomorphism
\cite[Theorem~2.18]{OrlovFM}.
To show that a Fourier--Mukai kernel is zero, it suffices to check that
its transform sends every skyscraper sheaf $\OO_x$ at a closed point of $X$ to zero.

\begin{lemma}\label{lem:fm-zero-kernel}
If $\mathcal V\in\Db(X\times Y)$ satisfies
$\Phi_{\mathcal V}(\OO_x)=0$ for every closed point $x\in X$,
then $\mathcal V=0$.
\end{lemma}
\begin{proof}
Let $\iota_x:Y\to X\times Y$ be given by $y\mapsto(x,y)$, and let
$\mathcal I_x$ be the ideal sheaf of $x$ in $X$. Since $p_1$ is flat,
\[
 Lp_1^*\OO_x\simeq p_1^*\OO_x
 \simeq\OO_{X\times Y}/\mathcal I_x\OO_{X\times Y}
 \simeq\iota_{x*}\OO_Y.
\]
Then projection formula gives
\[
 \Phi_{\mathcal V}(\OO_x)
 \simeq Rp_{2*}\iota_{x*}L\iota_x^*\mathcal V
 =L\iota_x^*\mathcal V.
\]
Tensoring further with $k(y)$ gives
$\mathcal V\otimes^{\mathbf L}k(x,y)=0$ at every closed point of
$X\times Y$. By local derived Nakayama, $\mathcal V$ is zero at all
closed points of $X\times Y$, so $\mathcal V=0$.
\end{proof}

For $\mathcal P\in\Db(X\times Y)$ and
$\mathcal Q\in\Db(Y\times W)$, use the projections from
$X\times Y\times W$ to define
\begin{equation}\label{eq:fm-convolution-definition}
 \mathcal Q*\mathcal P
 :=Rp_{13*}(p_{12}^*\mathcal P\otimes p_{23}^*\mathcal Q)
 \in\Db(X\times W).
\end{equation}
Here the right-hand kernel acts first.
The kernel $\mathcal Q*\mathcal P$ is called the convolution of $\mathcal Q$ and $\mathcal P$.

\begin{proposition}[Composition of kernels]\label{prop:fm-composition}
There is a natural isomorphism
\[
 \Phi_{\mathcal Q*\mathcal P}\simeq
 \Phi_{\mathcal Q}\circ\Phi_{\mathcal P}.
\]
Convolution is associative up to its natural isomorphisms, with
\[
 \mathcal P*\OO_{\Delta_X}\simeq\mathcal P,
 \qquad \OO_{\Delta_Y}*\mathcal P\simeq\mathcal P.
\]
\end{proposition}

For composition, see \cite[Proposition~5.10]{HuyFM} or
\cite[\href{https://stacks.math.columbia.edu/tag/0FYS}{Lemma~57.8.3}]{StacksProject}.
For the associativity and unit isomorphisms, see \cite[\S1.2]{CaldararuWillerton}.

For three composable kernels $\mathcal C$, $\mathcal B$, and
$\mathcal A$ on $X_1\times X_2$, $X_2\times X_3$, and
$X_3\times X_4$, respectively, let $p_{ij}$ denote the projections
from $X_1\times X_2\times X_3\times X_4$. Put
\[
 \mathcal K=p_{12}^*\mathcal C\otimes^{\mathbf L}
 p_{23}^*\mathcal B\otimes^{\mathbf L}p_{34}^*\mathcal A.
\]
Write $p_{ij}^{abc}$ for the projection from $X_a\times X_b\times X_c$
onto $X_i\times X_j$, and $p_{abc}$ for the projection from the
fourfold product onto $X_a\times X_b\times X_c$. Flat base change gives
\[
\begin{aligned}
 (p_{24}^{124})^*(\mathcal A*\mathcal B)
 &\simeq Rp_{124*}\bigl(p_{23}^*\mathcal B\otimes^{\mathbf L}
 p_{34}^*\mathcal A\bigr),\\
 (p_{13}^{134})^*(\mathcal B*\mathcal C)
 &\simeq Rp_{134*}\bigl(p_{12}^*\mathcal C\otimes^{\mathbf L}
 p_{23}^*\mathcal B\bigr).
\end{aligned}
\]
Substituting these isomorphisms and applying the projection formula gives
\[
\begin{aligned}
 (\mathcal A*\mathcal B)*\mathcal C
 &=R(p_{14}^{124})_*\bigl((p_{12}^{124})^*\mathcal C
   \otimes^{\mathbf L}(p_{24}^{124})^*(\mathcal A*\mathcal B)\bigr)\\
 &\simeq R(p_{14}^{124})_*Rp_{124*}\mathcal K
 \simeq Rp_{14*}\mathcal K,\\[2pt]
 \mathcal A*(\mathcal B*\mathcal C)
 &=R(p_{14}^{134})_*\bigl((p_{13}^{134})^*(\mathcal B*\mathcal C)
   \otimes^{\mathbf L}(p_{34}^{134})^*\mathcal A\bigr)\\
 &\simeq R(p_{14}^{134})_*Rp_{134*}\mathcal K
 \simeq Rp_{14*}\mathcal K.
\end{aligned}
\]
Composing the first
identification with the inverse of the second gives the associativity
isomorphism
\[
 a_{\mathcal A,\mathcal B,\mathcal C}:
 (\mathcal A*\mathcal B)*\mathcal C
 \xrightarrow{\sim}Rp_{14*}\mathcal K
 \xrightarrow{\sim}\mathcal A*(\mathcal B*\mathcal C).
\]

For a perfect complex $P$ on a scheme $T$, its dual is
$P^\vee=R\mathcal Hom_T(P,\OO_T)$. The evaluation and coevaluation are
\begin{equation}\label{eq:fm-evaluation-coevaluation}
 \operatorname{ev}_P:P^\vee\otimes P\longrightarrow\OO_T,
 \qquad
 \operatorname{coev}_P:\OO_T\longrightarrow P\otimes P^\vee.
\end{equation}
The second map corresponds to $\id_P$ under
$\Hom_T(\OO_T,P\otimes P^\vee)\simeq\Hom_T(P,P)$.
For a bounded finite free representative $P^\bullet$ on
$\Spec A\subset T$, choose a basis $b_{i,a}$ of $P^i$ and the dual
basis $b_{i,a}^\vee$ in $(P^\vee)^{-i}$. With the usual tensor and
dual differentials, the maps are
\[
 \lambda\otimes v\longmapsto\lambda(v),\qquad
 1\longmapsto\sum_{i,a}b_{i,a}\otimes b_{i,a}^\vee.
\]
These formulas are independent of the bases. If $\bar P=P\otimes_A^{\mathbf L}A'$ for an
$A$-algebra $A'$, the finite free representative gives
\begin{equation}\label{eq:fm-dual-maps-base-change}
 P^\vee\otimes_A^{\mathbf L}A'\simeq\bar P^\vee,
 \qquad (\operatorname{ev}_P)_{A'}=\operatorname{ev}_{\bar P},
 \qquad (\operatorname{coev}_P)_{A'}=\operatorname{coev}_{\bar P}.
\end{equation}

We also use relative duality for a smooth proper projection
$f:U\to V$ of relative dimension $d$. The right adjoint of $Rf_{*}$ is
\begin{equation}\label{eq:fm-projection-duality}
 f^!N=Lf^*N\otimes\omega_{U/V}[d],\qquad
 \RHom_V(Rf_*M,N)\simeq\RHom_U(M,f^!N).
\end{equation}
The \emph{relative trace} is the counit at $\OO_V$:
\[
 \operatorname{tr}_f:Rf_*\omega_{U/V}[d]\longrightarrow\OO_V.
\]
For general perfect $N$, the counit is
\begin{equation}\label{eq:fm-trace-with-coefficients}
 Rf_*f^!N\simeq N\otimes Rf_*\omega_{U/V}[d]
 \xrightarrow{\ \id_N\otimes\operatorname{tr}_f\ }N.
\end{equation}

For a structure morphism $a:X\to\Spec k$, this trace is dual to the unit
$u:k\to R\Gamma(X,\OO_X)$, which sends a scalar to its constant section:
\[
 R\Gamma(X,\omega_X[d])
 \simeq \RHom_k(R\Gamma(X,\OO_X),k)
 \xrightarrow{\ u^\vee\ } k .
\]
The corresponding formula over $R$ follows from
\cref{prop:formal-relative-duality}.

Applying projection duality to the projections from $X\times Y$ gives the
kernels of the two adjoints of $\Phi_{\mathcal Q}$ \cite[Proposition~5.9]{HuyFM}.

\begin{proposition}[Left and right adjoint kernels]
\label{prop:fm-adjoint-kernels}
Let $d_X=\dim X$, $d_Y=\dim Y$, and let
$\tau$ denote the factor swap in either direction. Define
\begin{equation}\label{eq:fm-adjoint-kernels}
 \mathcal Q^R=\tau^*(\mathcal Q^\vee\otimes p_1^*\omega_X[d_X]),
 \qquad
 \mathcal Q^L=\tau^*(\mathcal Q^\vee\otimes p_2^*\omega_Y[d_Y]).
\end{equation}
Then $\Phi_{\mathcal Q^L}\dashv\Phi_{\mathcal Q}\dashv
\Phi_{\mathcal Q^R}$. In particular, when $X=Y$ is a K3 surface, after choosing
a trivialization of $\omega_X$,
$\mathcal Q^L\simeq\mathcal Q^R\simeq\tau^*\mathcal Q^\vee[2]$.
\end{proposition}

\begin{lemma}[{\cite[Theorem~4.2.7(i)--(ii)]{RiehlContext}}]
\label{lem:adjunction-triangle-identities}
Let $F:\mathcal C\to\mathcal D$ and $G:\mathcal D\to\mathcal C$
be functors. Natural transformations
\[
 \eta:\id_{\mathcal C}\longrightarrow GF,\qquad
 \varepsilon:FG\longrightarrow\id_{\mathcal D}
\]
are the unit and counit of an adjunction $F\dashv G$ if and only if,
for every $M\in\mathcal C$ and $N\in\mathcal D$,
\[
 \varepsilon_{FM}\circ F(\eta_M)=\id_{FM},\qquad
 G(\varepsilon_N)\circ\eta_{GN}=\id_{GN}.
\]
\end{lemma}

The next proposition gives the morphisms of kernels that induce the unit
and counit of the adjunction $\Phi_{\mathcal Q}\dashv\Phi_{\mathcal Q^R}$.

\begin{proposition}[Convolution adjunction]\label{prop:fm-kernel-adjunction}
Let $W$ be smooth projective,
$\mathcal A\in\Db(W\times X)$ and
$\mathcal B\in\Db(W\times Y)$. There is a natural isomorphism
\begin{equation}\label{eq:fm-convolution-adjunction}
 \alpha_{\mathcal A,\mathcal B}:
 \Hom_{W\times Y}(\mathcal Q*\mathcal A,\mathcal B)
 \xrightarrow{\sim}
 \Hom_{W\times X}(\mathcal A,\mathcal Q^R*\mathcal B).
\end{equation}
Consequently, there are canonical kernel maps
\begin{equation}\label{eq:fm-kernel-unit-counit}
 \eta:\OO_{\Delta_X}\longrightarrow\mathcal Q^R*\mathcal Q,
 \qquad
 \varepsilon:\mathcal Q*\mathcal Q^R\longrightarrow\OO_{\Delta_Y}.
\end{equation}
Under the identifications with the diagonal kernels, these maps are
given by
\begin{equation}\label{eq:fm-identities-to-adjunction-maps}
 \eta=\alpha_{\OO_{\Delta_X},\mathcal Q}(\id_{\mathcal Q}),
 \qquad
 \varepsilon=\alpha_{\mathcal Q^R,\OO_{\Delta_Y}}^{-1}
                 (\id_{\mathcal Q^R}).
\end{equation}
They satisfy the triangle identities
\[
 \begin{aligned}
 (\varepsilon*\id_{\mathcal Q})\circ(\id_{\mathcal Q}*\eta)
 &=\id_{\mathcal Q},\\
 (\id_{\mathcal Q^R}*\varepsilon)\circ(\eta*\id_{\mathcal Q^R})
 &=\id_{\mathcal Q^R}.
 \end{aligned}
\]
The kernel maps $\eta$ and $\varepsilon$ induce the unit and counit of
$\Phi_{\mathcal Q}\dashv\Phi_{\mathcal Q^R}$, respectively.
\end{proposition}

For the convolution adjunction, see
\cite[\S\S3.1--3.2 and Proposition~20]{CaldararuWillerton}.
For explicit constructions of the counit maps, see
\cite{AnnoLogvinenkoAdjunctions}.

\begin{corollary}[Inverse kernels]\label{cor:fm-inverse-kernels}
If $\Phi_{\mathcal Q}$ is an equivalence, the maps
\eqref{eq:fm-kernel-unit-counit} are isomorphisms. In particular,
$\mathcal Q^R$ is an inverse kernel and
$\Phi_{\mathcal Q}^{-1}\simeq\Phi_{\mathcal Q^R}
\simeq\Phi_{\mathcal Q^L}$.
\end{corollary}
\begin{proof}
The unit and counit of an equivalence are isomorphisms. For any
$M\in\Db(X)$,
\[
 \Phi_{\Cone(\eta)}(M)
 \simeq\Cone\bigl(M\xrightarrow{\eta_M}
                   \Phi_{\mathcal Q^R}\Phi_{\mathcal Q}(M)\bigr)=0.
\]
In particular, $\Phi_{\Cone(\eta)}(\OO_x)=0$ for every closed point
$x\in X$. By \cref{lem:fm-zero-kernel}, $\Cone(\eta)=0$, so $\eta$
is an isomorphism of kernels. The same argument applied to
$\varepsilon$ on $Y$ shows that $\varepsilon$ is an isomorphism.
\end{proof}

For an autoequivalence kernel on $X\times X$, define its integral
convolution powers by
\begin{equation}\label{eq:fm-integral-kernel-powers}
 \mathcal Q^{*m}:=
 \begin{cases}
 \mathcal Q*\cdots*\mathcal Q\quad(m\text{ factors}),&m>0,\\
 \OO_{\Delta_X},&m=0,\\
 (\mathcal Q^R)^{*(-m)},&m<0.
 \end{cases}
 \qquad \Phi_{\mathcal Q^{*m}}\simeq\Phi_{\mathcal Q}^{m}.
\end{equation}

Let $\cX\to\Spf R$ be a smooth proper formal K3 family as in
\cref{sec:formal-families}, with $X_n=\cX\times_R R_n$.
The convolution and adjunction formulas above apply to relative
kernels by \cite[Section~2.3 and Remark~2.11]{HMSformal}.
In particular, for a perfect kernel $\cQ$ on $\cX\times_R\cX$,
the fixed trivialization $\omega_{\cX/R}\simeq\OO_{\cX}$ gives
\begin{equation}\label{eq:relative-adjoint-kernel}
 \cQ^R=\tau^*(\cQ^\vee\otimes p_1^*\omega_{\cX/R}[2])
 \simeq\tau^*\cQ^\vee[2].
\end{equation}
Compatibility of the unit and counit with restriction is used in
\cite[proof of Proposition~2.12]{HMSformal}.

We need the following restriction and equivalence proposition:
\begin{proposition}[{\cite[Proposition~2.12 and Corollary~2.13]{HMSformal}}]
\label{prop:fm-formal-restriction}
For perfect relative kernels $\cA,\cB,\cQ$ and a perfect object $M$,
restriction to any $X_n$, including $X_0=X$, satisfies
\begin{equation}\label{eq:fm-finite-restriction}
 (\cA*\cB)_n\simeq\cA_n*\cB_n,
 \qquad (\Phi_{\cQ}M)_n\simeq\Phi_{\cQ_n}(M_n),
 \qquad (\cQ^R)_n\simeq(\cQ_n)^R.
\end{equation}
The identity kernel restricts to the identity kernel, and the
unit and counit maps restrict to those of the restricted kernels.
The analogous operations descend to the categorical generic fibre:
\begin{equation}\label{eq:convolution-base-change}
  (\cA*\cB)_K\simeq\cA_K*\cB_K.
\end{equation}
For the unit and counit, the compatibility above reads
\begin{equation}\label{eq:fm-adjunction-restriction}
 \eta_n=\eta^{(n)},\qquad\varepsilon_n=\varepsilon^{(n)},
\end{equation}
where the superscript denotes the actual unit and counit for
$\Phi_{\cQ_n}\dashv\Phi_{(\cQ_n)^R}$.

If $\Phi_{\cQ_0}$ is an equivalence, then $\Phi_{\cQ}$ and all
$\Phi_{\cQ_n}$ are equivalences on the corresponding categories of
perfect complexes, and $\Phi_{\cQ_K}$ is an equivalence on the
categorical generic fibre. The kernel $\cQ^R$ is a relative inverse:
\[
 \cQ^R*\cQ\simeq\OO_{\Delta_{\cX}},\qquad
 \cQ*\cQ^R\simeq\OO_{\Delta_{\cX}}.
\]
Consequently, all integral powers and finite ordered compositions
of relative equivalences commute with restriction; in particular,
\[
 (\cQ^{*m})_s\simeq(\cQ_s)^{*m}
 \quad(m\in\mathbb Z,\ s\in\{0,1,2,\ldots,K\}).
\]
\end{proposition}

\subsection{Gerbes and character weights}
\label{sec:gerbe-character-weights}

We work over $\mathbb C$. In \cref{sec:zero-branch-solved} we extend
the projective-frame torsor of a spherical bundle over a formal K3
deformation. The gerbe of its lifts carries a weight-one vector bundle.
To work with this bundle and its endomorphisms, we recall how the band
defines the character weights and how weight-zero complexes descend.

We work on the small étale site of a scheme or formal scheme $S$.
A \emph{gerbe} is a stack in groupoids that is locally nonempty and whose
objects are locally isomorphic \cite[\href{https://stacks.math.columbia.edu/tag/06NZ}{Definition~8.11.1}]{StacksProject}.
For $x\in\mathfrak G(U)$, write $\underline{\operatorname{Aut}}_U(x)$
for its automorphism sheaf.

\begin{definition}[Banding, étale-site form of {\cite[Definition~3.4]{BerghSchnuererGerbes}}]\label{def:gerbe-banding}
Let $\mathfrak G\to S$ be a gerbe and $G$ a sheaf of abelian groups on the
étale site of $S$. A \emph{banding by $G$} on $\mathfrak G$ is a specified family of isomorphisms of sheaves of groups
\[
 b_x:G|_U\xrightarrow{\sim}\underline{\operatorname{Aut}}_U(x)
 \qquad(x\in\mathfrak G(U)),
\]
subject to the following two compatibility conditions.
\begin{enumerate}[label=\textup{(\arabic*)}]
\item For an isomorphism
$u:x\xrightarrow{\sim}y$ over $U$ and $\xi\in G(U)$,
\[
 u\circ b_x(\xi)\circ u^{-1}=b_y(\xi),
 \qquad\text{equivalently}\qquad
 u\circ b_x(\xi)=b_y(\xi)\circ u.
\]
\item For $f:V\to U$, the natural pullback identifications give
\[
 f^*\bigl(b_x(\xi)\bigr)=b_{f^*x}(f^*\xi).
\]
\end{enumerate}
These identities are required on all further étale restrictions as well.
The pair $(\mathfrak G,(b_x)_x)$ is a \emph{$G$-banded gerbe}, and $G$
is its \emph{band}.
\end{definition}

We say that a functor $F$ between two gerbes with band $G$ preserves bandings
if
\[
 F\bigl(b_x(\xi)\bigr)=b'_{F(x)}(\xi).
\]
We use this condition when speaking of an equivalence of banded gerbes.

\paragraph{Character weights.}
Fix an integer $r\ge 1$ and let
$\pi:\mathfrak X\to\cX$ be a gerbe over a scheme or formal scheme $\cX$
banded by the sheaf $\mu_r$ of $r$th roots of unity. For each étale
morphism $U\to\cX$,
\[
 \mu_r(U)=\{\xi\in\Gamma(U,\OO_U)^\times:\xi^r=1\}.
\]
After an étale base change
$U\to\cX$ which trivializes the gerbe, we have
\[
  \mathfrak X_U\simeq B\mu_r\times U=[U/\mu_r],
\]
where $\mu_r$ acts trivially on $U$ and the equivalence preserves the
banding. Here $B\mu_r\times U$ is the stack of $\mu_r$-torsors over $U$.
A vector bundle on this quotient stack is a
$\mu_r$-equivariant vector bundle on $U$. For an object
$x\in\mathfrak X(U)$, the automorphisms $b_x(\xi)$ induce the
stabilizer action on the pullback of a vector bundle to $U$.
For $P\in\operatorname{Perf}(\mathfrak X)$, choose a local representative
$P^\bullet$ by finite-rank equivariant vector bundles and write $\theta$
for the stabilizer action. For $i\in\mathbb Z/r\mathbb Z$, the projector
onto the character $\chi_i(\xi)=\xi^i$ is
\[
 e_i=\frac1r\sum_{j=0}^{r-1}\zeta^{-ij}\theta(\zeta^j),
\]
where $\zeta\in\mu_r(\mathbb C)$ is a primitive $r$th root of unity.
Equivariance of the differential makes $e_i$ a map of complexes.
Character orthogonality gives $e_i e_k=\delta_{ik}e_i$ and $\sum_i e_i=\id$.

For an isomorphism $u:x\xrightarrow{\sim}y$ over $U$, write
$\gamma_u:P_y\xrightarrow{\sim}P_x$ for the induced isomorphism, where
$P_x=Lx^*P$. By the banding condition,
\[
 \gamma_u\theta_y(\xi)=\theta_x(\xi)\gamma_u
 \quad\Longrightarrow\quad
 \gamma_u e_{i,y}=e_{i,x}\gamma_u.
\]
Likewise, $Lf^*e_{i,x}=e_{i,f^*x}$ for $f:V\to U$. Thus the local
images of $e_i$ glue to global perfect complexes $P^{(i)}$.
Taking a weight summand is exact and gives the decomposition
of perfect complexes (see \cite[Theorem~5.4]{BerghSchnuererGerbes}
for the algebraic stack case)
\begin{equation}\label{eq:weight-decomposition}
  \operatorname{Perf}(\mathfrak X)
  =
  \bigoplus_{i\in\mathbb Z/r\mathbb Z}
  \operatorname{Perf}(\mathfrak X)^{(i)}.
\end{equation}
Here $P\in\operatorname{Perf}(\mathfrak X)^{(i)}$ means that every
$\xi\in\mu_r$ acts on $P$ through the character $\chi_i$. Note that morphisms
between two distinct weights vanish.  Pullbacks from $\cX$ have weight
zero, tensor products add weights, and duals reverse them:
\[
  \operatorname{wt}(P\otimes Q)
    =\operatorname{wt}(P)+\operatorname{wt}(Q),
  \qquad
  \operatorname{wt}(P^\vee)=-\operatorname{wt}(P).
\]
The weight-one part
$\operatorname{Perf}(\mathfrak X)^{(1)}$ is the stack-theoretic realization
of the twisted derived category used in the main proof.

\begin{lemma}[Weight-zero descent]\label{lem:weight-zero-descent}
Let $\pi:\mathfrak X\to\cX$ be a banded $\mu_r$-gerbe as above.
On a chart trivializing $\pi$, pushforward takes the invariant summand
$e_0$ and is exact on quasi-coherent sheaves. Pullback gives an exact
equivalence
\[
 \pi^*:\operatorname{Perf}(\cX)\xrightarrow{\sim}
 \operatorname{Perf}(\mathfrak X)^{(0)},\qquad
 (\pi^*)^{-1}=R\pi_*.
\]
This equivalence preserves tensor products, duals and evaluation maps.

For $F\in\operatorname{Perf}(\mathfrak X)$ and
$P\in\operatorname{Perf}(\cX)$, the projection formula is
\[
 R\pi_*F\otimes^{\mathbf L}P
 \xrightarrow{\sim}R\pi_*(F\otimes^{\mathbf L}L\pi^*P).
\]
For a base change $g:Y\to\cX$, write $\pi':\mathfrak X\times_{\cX}Y\to Y$
and $g':\mathfrak X\times_{\cX}Y\to\mathfrak X$ for the projections.
The canonical map
\[
 Lg^*R\pi_*F\xrightarrow{\sim}R\pi'_*L(g')^*F
\]
is natural in $F$. The same statements hold when the base has an étale
atlas by schemes or formal schemes, with weights taken relative to $\pi$.
\end{lemma}
\begin{proof}
For algebraic stacks, weight-zero descent follows from \cite[Proposition~5.7]{BerghSchnuererGerbes}.
Since $\pi$ is flat and concentrated \cite[Remark~5.3]{BerghSchnuererGerbes},
\cite[Corollaries~4.12--4.13]{HallRydhPerfect} give the projection formula and base change.
On a trivializing formal chart $\operatorname{Spf}A$, pushforward takes the summand
$e_0C^\bullet$. For any $A$-complex $D$ with trivial action,
$(e_0C^\bullet)\otimes_A^{\mathbf L}D\simeq e_0(C^\bullet\otimes_A^{\mathbf L}D)$,
including $D=B$ for a base change $A\to B$.
\end{proof}

\section{Proof of Theorem~\ref{thm:main}}
\label{sec:proof-conjugacy}

We now apply the deformation tools from
\cref{sec:preliminaries} to prove \cref{thm:main}.
\subsection{Reduction to the structure sheaf}

\begin{proposition}\label{prop:reduction}
Under the hypotheses of \cref{thm:main}, it is enough to treat the case
$S=\OO_X$.
\end{proposition}

\begin{proof}
Choose $G\in\Aut(\Db(X))$ and $r\in\mathbb Z$ with
$G(S)\simeq\OO_X[r]$. Then
\[
  G T_S G^{-1}\simeq T_{G(S)}\simeq T_{\OO_X[r]}\simeq T_{\OO_X}.
\]
 Moreover $G\Psi G^{-1}$ still acts trivially on the Mukai lattice.  Hence
\[
  G(T_S\Psi)G^{-1}
  \simeq T_{\OO_X}(G\Psi G^{-1}).
\]
 Replacing
$\Psi$ by $G\Psi G^{-1}$ proves this reduction.
\end{proof}

\subsection{Point object and calculations}
\label{sec:common-family}
\label{sec:formal-points}
\label{sec:point-growth}

We first recall the deformation result used below.
\begin{huybrechtsdeformation}[{\cite[(4.2)]{HuyICM}}]
Let $X$ be a smooth projective complex K3 surface, and suppose that
two exact $\mathbb C$-linear autoequivalences $\Phi_1,\Phi_2$ of
$\Db(X)$ satisfy
\[
 \Phi_1^H=\Phi_2^H
 \quad\text{on }\Mukai(X,\mathbb Z).
\]
One can choose a common formal K3 deformation
$\cX\to\Spf\mathbb C[[t]]$ together with Fourier--Mukai lifts
$\widetilde\Phi_1,\widetilde\Phi_2$ such that
\[
 (\widetilde\Phi_1)_0\simeq\Phi_1,\qquad
 (\widetilde\Phi_2)_0\simeq\Phi_2.
\]
Over $K=\mathbb C((t))$, their generic transforms become isomorphic
after composing one of them with a shift and an integral power of
the spherical twist at $\OO_{\cX_K}$.
\end{huybrechtsdeformation}

The following theorem is central to the proof of \cref{thm:main}.
Its analogue, \cref{prop:twisted-family-for-spherical-bundle}, is the main ingredient
in the proof for all K3 surfaces of Picard rank one.
\begin{theorem}\label{thm:simultaneous}
Let $\Psi\in\Aut(\Db(X))$ act trivially on the integral Mukai lattice.
There exist a smooth proper formal K3 deformation
$\cX\to\Spf R$ and a perfect kernel
$\widehat\cP\in D_{\mathrm{perf}}(\cX\times_R\cX)$ defining a
relative Fourier--Mukai equivalence $\widehat\Psi$ with
$\widehat\Psi_0\simeq\Psi$.  If $A=\OO_{\cX_K}$, then for some
integers $a,b$,
\begin{equation}\label{eq:generic-psi}
  \widehat\Psi_K\simeq T_A^a[b].
\end{equation}
\end{theorem}

\begin{proof}
Apply the preceding deformation theorem to
$(\Phi_1,\Phi_2)=(\Psi,\mathrm{id})$,  and denote the
Fourier--Mukai lifts by $\widehat P,\widehat Q$ respectively.
Then there exist integers $a,b\in\mathbb Z$ with
$\widehat P_K\simeq T_A^a[b]\widehat Q_K$.
In this convention put
$\widehat\Psi=\widehat P\widehat Q^{-1}$, then
\[
 \widehat\Psi_0\simeq\Psi\circ\id^{-1}=\Psi,
 \qquad
 \widehat\Psi_K\simeq
 T_A^a[b]\widehat Q_K\widehat Q_K^{-1}=T_A^a[b].
\]
If instead $\widehat P_K\simeq\widehat Q_K T_A^a[b]$, put
$\widehat\Psi=\widehat Q^{-1}\widehat P$. Its special restriction is
$\id^{-1}\Psi=\Psi$, and its generic restriction is again $T_A^a[b]$.
$\widehat\Psi$ has a perfect Fourier--Mukai kernel by
\cref{prop:fm-composition,prop:fm-formal-restriction}.
\end{proof}

\begin{corollary}[Restriction of compositions and powers]\label{lem:relative-quotient}
The object $A=\OO_{\cX_K}$ is $2$-spherical. The relative evaluation
kernel at $\OO_{\cX}$ defines an equivalence $\widehat T$ with
\[
 \widehat T_0\simeq T_{\OO_X},\qquad
 \widehat T_K\simeq T_A.
\]
For any $r\ge1$, $\widehat\Upsilon_i\in\{\widehat\Psi,\widehat T\}$ and
$m_i\in\mathbb Z$, restriction satisfies
\[
 \left(\widehat\Upsilon_1^{m_1}\circ\cdots\circ\widehat\Upsilon_r^{m_r}\right)_s
 \simeq
 (\widehat\Upsilon_1)_s^{m_1}\circ\cdots\circ(\widehat\Upsilon_r)_s^{m_r},
 \qquad s\in\{0,K\}.
\]
\end{corollary}

\begin{proof}
Consider the evaluation kernel of \cref{ex:fm-spherical-kernel},
\[
 \cT=\Cone(\OO_{\cX}\boxtimes_R\OO_{\cX}
              \longrightarrow\OO_{\Delta_{\cX}}).
\]
The two terms are perfect. By \cref{prop:fm-formal-restriction},
restriction to the special fibre gives
\[
 \cT_0\simeq\Cone(\OO_X\boxtimes\OO_X\longrightarrow\OO_{\Delta_X}),
 \qquad \Phi_{\cT_0}\simeq T_{\OO_X}.
\]
This is an equivalence, so \cref{prop:fm-formal-restriction} makes
$\widehat T:=\Phi_{\cT}$ a relative equivalence with an adjoint
inverse kernel.

 For $A=\OO_{\cX_K}$, \cref{lem:formal-canonical} and
\eqref{eq:formal-hom-base-change} give
\[
 \RHom(A,A)\simeq(R\oplus R[-2])\otimes_RK
 =K\oplus K[-2].
\]
The generic Serre functor is $[2]$ \cite[Proposition~3.5]{HMSformal},
so $A$ is $2$-spherical.

Restricting the evaluation triangle to the generic fibre gives
$\widehat T_K\simeq T_A$.
The compatibility of every ordered composition and every integral
power is now exactly \cref{prop:fm-formal-restriction}, applied to
$\widehat\Psi$ and $\widehat T$.
\end{proof}

Let $\cX\to\Spf R$ be a smooth proper formal K3 deformation.
Fix $x\in X$. Formal smoothness lifts its section successively along
$R_{n+1}\twoheadrightarrow R_n$, giving
\[
 s:\Spf R\longrightarrow\cX,\qquad s|_{t=0}=x.
\]
Since the family is separated and smooth of relative dimension two,
$s$ is a regular closed immersion of codimension two. Put
\[
 \cB=s_*\OO_{\Spf R},\qquad B_0=\OO_x,\qquad
 A=\OO_{\cX_K},\qquad B=\cB_K.
\]
The sheaf $\cB$ is $R$-flat and perfect, with special fibre $B_0$;
its nonzero generic image is the point object used below.

We next do some calculation between $A,B$ in $\Db(\cX_K)$ which can help us determine the parity of $a,b$ above.

\begin{lemma}\label{lem:point-object}
On the generic K3 category $\Db(\cX_K)$ one has
\begin{equation}\label{eq:point-ext}
\begin{aligned}
  &\RHom(A,B)\simeq K,\\
  &\RHom(B,A)\simeq K[-2],\\
  &\Ext^*(B,B):=\bigoplus_{i\in\mathbb Z}\Ext^i(B,B)
      \simeq K\oplus K^2\oplus K
      \quad\text{in degrees }0,1,2.
\end{aligned}
\end{equation}
\end{lemma}

\begin{proof}
By \eqref{eq:formal-hom-base-change}
\[
\begin{aligned}
 \RHom(A,B)
 &\simeq\RHom_{\cX}(\OO_{\cX},s_*\OO_{\Spf R})\otimes_RK\\
 &=R\Gamma(\cX,s_*\OO_{\Spf R})\otimes_RK
 \simeq R\Gamma(\Spf R,\OO_{\Spf R})\otimes_RK
 =K.
\end{aligned}
\]
Serre duality gives
$\RHom(B,A)\simeq\RHom(A,B)^{\vee_K}[-2]\simeq K[-2]$.

Let $I_s$ be the ideal of the section, i.e. the ideal of $s(\Spf R)$ and
$N_s=(I_s/I_s^2)^\vee$. Locally $I_s=(z_1,z_2)$ is a regular
sequence, it gives the  Koszul resolution
\[
 0\longrightarrow\OO_{\cX}
 \xrightarrow{\binom{-z_2}{z_1}}\OO_{\cX}^{\oplus2}
 \xrightarrow{(z_1\ z_2)}\OO_{\cX}
 \longrightarrow\cB\longrightarrow0.
\]
 Hence, by Proposition~11.1(iii) in Huybrechts~\cite{HuyFM}, we have
\[
 \mathcal Ext^q_{\cX}(\cB,\cB)
 \simeq s_*\bigwedge^q N_s\quad(0\le q\le2),
\]
and these sheaves vanish for other $q$. 
Since $N_s$ is a rank-two bundle on the local affine formal scheme
$\Spf R$, it is free. The local-to-global spectral sequence
\[
 H^p(\cX,\mathcal Ext^q_{\cX}(\cB,\cB))
 \ \Longrightarrow\ \Ext^{p+q}_{\cX}(\cB,\cB)
\]
has only its $p=0$ column, because
\[
 H^p(\cX,s_*\textstyle\bigwedge^qN_s)
 =H^p(\Spf R,\textstyle\bigwedge^qN_s)=0\qquad(p>0).
\]
Here the global-sections functor on the one-point ringed space
$\Spf R$ is exact; see also \cite[\href{https://stacks.math.columbia.edu/tag/0DEL}{Lemma~87.35.3, Tag~0DEL}]{StacksProject}
for the cohomology of its structure sheaf.
Thus $\Ext^q_{\cX}(\cB,\cB)\simeq\bigwedge^qR^2$.
Applying \eqref{eq:formal-hom-base-change} again gives the asserted groups over $K$.
\end{proof}

It follows immediately that
\begin{equation}\label{eq:euler-point}
  \chi(A,B)=\chi(B,A)=1,
  \qquad
  \chi(B,B)=0.
\end{equation}

Apply \cref{thm:simultaneous} to $\Psi$. This gives
\[
 \widehat\Psi_0\simeq\Psi,\qquad
 \widehat\Psi_K\simeq T_A^a[b],\qquad A=\OO_{\cX_K}.
\]
The point calculation \eqref{eq:point-ext} and its Euler pairings
\eqref{eq:euler-point} apply. We can now show that $a$ and $b$ are even.

\begin{lemma}\label{lem:parity}
The integers $a,b$ in \eqref{eq:generic-psi} are both even.
\end{lemma}

\begin{proof}
For any perfect relative Hom complex, its special and generic Euler
characteristics agree: a bounded finite free representative $P^\bullet$
has Euler characteristic $\sum_i(-1)^i\operatorname{rank}_R P^i$
over either field. Apply this to the relative pairs
$(\widehat\Psi\OO_{\cX},\cB)$ and $(\cB,\widehat\Psi\cB)$.
By Riemann--Roch and $\Psi^H=\id$,
\[
 \chi(\Psi\OO_X,B_0)=\chi(\OO_X,B_0)=1,\qquad
 \chi(B_0,\Psi B_0)=\chi(B_0,B_0)=0.
\]
Since $T_A^a(A)=A[-a]$, the first equality becomes
\[
 \begin{aligned}
 1&=\chi(\widehat\Psi_{K}\OO_{\cX_{K}},\cB_{K})=\chi(T_A^a[b]A,B)\\
  &=\chi(A[b-a],B)=(-1)^{b-a}\chi(A,B)=(-1)^{b-a}.
 \end{aligned}
\]

Put $\epsilon_a=0$ when $a$ is even and $\epsilon_a=1$ otherwise.
As $\chi(A,B)=1$, we obtain
\[
 \begin{aligned}
 [T_A^aB]&=[B]-\epsilon_a[A],\\
 0&=\chi(B,T_A^aB[b])
   =(-1)^b\bigl(\chi(B,B)-\epsilon_a\chi(B,A)\bigr)
   =-(-1)^b\epsilon_a.
 \end{aligned}
\]
Therefore $a$ is even. The first equality then implies that $b$ is even.
\end{proof}

For objects in a proper category over a field $L$, put
\[
 \iota(M,N):=\sum_i\dim_L\Ext^i(M,N).
\]
We use this notation over both $K=\mathbb C((t))$ and $k=\mathbb C$.
\begin{lemma}\label{lem:ext-growth}
Let $\mathcal D$ be a proper $2$-Calabi--Yau dg-enhanced $K$-linear
triangulated category and let $A$ be $2$-spherical. Suppose, for an
integer $e\ge1$, that
\[
 \RHom(A,B)\simeq K^e,\qquad
 \dim_K\Ext^i(B,B)=
 \begin{cases}1&i=0,2,\\2&i=1,\\0&\text{otherwise}.\end{cases}
\]
For every nonzero integer $m$,
\begin{equation}\label{eq:ext-growth}
 \iota(B,T_A^mB)=e^2|m|+2.
\end{equation}
\end{lemma}
\begin{proof}
Put $V=\RHom(A,B)$, $d=(\dim_KV)^2=e^2$ and
$E_j=\RHom(B,T_A^jB)$. We first treat $j\ge0$,
 $T_A^{-j}A=A[j]$ and Serre duality give
\[
\begin{aligned}
 \RHom(A,T_A^jB)&\simeq\RHom(T_A^{-j}A,B)
                    \simeq V[-j],\\
 \RHom(B,A)&\simeq V^\vee[-2].
\end{aligned}
\]
Apply $\RHom(B,-)$ to the distinguished triangle
\[
\RHom(A,T_A^jB)\otimes^{L} A\longrightarrow T_A^jB\longrightarrow T_A^{j+1}B
\]
we get the following exact sequence:
\begin{equation}\label{eq:twist-growth-recurrence-triangle}
 (V\otimes V^\vee)[-j-2]\xrightarrow{u_j}E_j
 \longrightarrow E_{j+1}\longrightarrow(V\otimes V^\vee)[-j-1].
\end{equation}

For $j=0$, the map $H^2(u_0)$ is given by composition:
\[
 H^2(u_0):\Hom(A,B)\otimes_K\Ext^2(B,A)
 \longrightarrow\Ext^2(B,B),\qquad f\otimes g\longmapsto f[2]\circ g.
\]
The trace $\operatorname{tr}_B:\Ext^2(B,B)\to K$ is an isomorphism,
since it is Serre dual to the map $K\to\Hom(B,B)$ sending $1$ to
$\id_B$. The composite $\operatorname{tr}_B\circ H^2(u_0)$ is the
Serre pairing between $V$ and $V^\vee$, so $H^2(u_0)$ is surjective.
The nontrivial part of the cohomology exact sequence is
\[
 0\longrightarrow K^2\longrightarrow H^1(E_1)
 \longrightarrow K^d\xrightarrow{\mathrm{ev}}K
 \longrightarrow H^2(E_1)\longrightarrow0.
\]
Then we get 
\[
 \begin{gathered}
 H^0(E_1)=H^{0}(E_0)=K,\qquad \dim_K H^1(E_1)=2+(d-1)=d+1,\\
 H^i(E_1)=0\quad(i\ne0,1).
 \end{gathered}
\]

Suppose $j\ge1$ and $H^i(E_j)=0$ outside $0\le i\le j$.
Over the field $K$,
\[
 \Hom_{D(K)}(K^d[-j-2],E_j)
 =\Hom_K(K^d,H^{j+2}(E_j))=0.
\]
Thus $u_j=0$, this gives
$E_{j+1}\simeq E_j\oplus K^d[-j-1]$. In particular its cohomology
only exists in $0\le i\le j+1$. So, by induction, we get
\[
 E_m\simeq K\oplus K^{d+1}[-1]
       \oplus\bigoplus_{i=2}^{m}K^d[-i]\quad(m\ge1),
\]
where the final sum is empty for $m=1$. Summing dimensions gives
$1+(d+1)+(m-1)d=dm+2$.

For $m>0$, by Serre duality we have
\[
 \Ext^i(B,T_A^{-m}B)
 \simeq\Ext^{2-i}(T_A^{-m}B,B)^\vee
 \simeq\Ext^{2-i}(B,T_A^mB)^\vee.
\]
Summing over $i$ proves the formula for negative powers.
\end{proof}

At $m=0$ the total dimension is $4$, so this case is excluded from
\eqref{eq:ext-growth}.

\subsection{Specialization and entropy}
\label{sec:entropy-specialization}

Let $\mathcal D_R$ be an $R$-linear dg-enhanced triangulated category.
In this section, we use $\mathcal D_R=\Db(\cX)$, with special
restriction $Li^*$ for $i:X\hookrightarrow\cX$, and the generic restriction
is the canonical
quotient functor $\Db(\cX)\to\Db(\cX_K)$ defined in
\cref{sec:formal-families}. In
\cref{sec:zero-branch-solved}, we instead use
the weight-one category $\mathcal D_R=\operatorname{Perf}(\mathfrak X)^{(1)}$
of \cref{sec:gerbe-character-weights};
special restriction is followed by the chosen equivalence with
$\Db(X)$, and generic restriction is again a quotient functor.
The derived Hom base-change assumptions below are precisely
\eqref{eq:formal-hom-base-change}; their
weight-one counterparts are given in
\cref{lem:weight-localization,lem:weight-duality}.

The analogue of \cref{lem:point-object} in \cref{sec:zero-branch-solved} is \cref{prop:twisted-point-object}.
These two results give the Ext groups required by \cref{lem:ext-growth}, with $e=1$ and
$e=\operatorname{rk}E_\delta$, respectively.
We apply \cref{prop:entropy-transfer} below to prove \cref{thm:main}
 and \cref{thm:picard-body} in the general case.
The latter yields \cref{thm:picard-main}.

The following proposition transfers the lower bound to the special fibre:
the total Ext-dimension on the special fibre is at least that on the generic fibre.

\begin{proposition}\label{prop:entropy-transfer}
Let $\mathcal D_R$ be an $R$-linear dg-enhanced triangulated category,
with exact special restriction to $\Db(X)$ and generic restriction
to a proper $2$-Calabi--Yau dg-enhanced $K$-linear category
$\mathcal D_K$. Assume that the relative $\RHom$ complexes are
perfect over $R$ and satisfy derived Hom base change.
Let $\widehat\Upsilon$ be a relative autoequivalence whose restrictions
commute with composition, and write $\Upsilon=\widehat\Upsilon_0$.
Suppose $\mathcal B\in\mathcal D_R$ has special restriction $B_0$
and generic restriction $B$, and that $A,B\in\mathcal D_K$
satisfy the hypotheses of \cref{lem:ext-growth}, with $e\ge1$.
If, for integers $q,b$,
\[
 \widehat\Upsilon_K\simeq T_A^q[b],\qquad q\ne0,
\]
then
\[
 \iota(B_0,\Upsilon^nB_0)\ge e^2|q|n+2\quad(n\ge1).
\]
Consequently \(\hcat(\Upsilon)=0\) implies \(\hpol(\Upsilon)\ge1\).
\end{proposition}
\begin{proof}
For each fixed $n\ge1$, put
\[
 C_n=\RHom_{\mathcal D_R}(\mathcal B,\widehat\Upsilon^{\,n}\mathcal B)
 \in\operatorname{Perf}(R).
\]
The compatibility assumptions and derived Hom base change \eqref{eq:formal-hom-base-change} give
\[
\begin{aligned}
 C_n\otimes_R^L k
 &\simeq\RHom_X(\mathcal B_0,(\widehat\Upsilon^{\,n}\mathcal B)_0)
 \simeq\RHom_X(B_0,\Upsilon^nB_0),\\
 C_n\otimes_R K
 &\simeq\RHom_{\mathcal D_K}(\mathcal B_K,(\widehat\Upsilon^{\,n}\mathcal B)_K)
 \simeq\RHom_{\mathcal D_K}(B,(\widehat\Upsilon_K)^nB).
\end{aligned}
\]
 Since $\widehat\Upsilon_K^n\simeq T_A^{qn}[bn]$,
\[
 \iota(B,(\widehat\Upsilon_K)^nB)
 =\iota(B,T_A^{qn}B[bn])=\iota(B,T_A^{qn}B).
\]

 Represent $C_n$ by a
bounded finite free complex $P^\bullet=(P^i,d^i)$. Put
\[
 d_L^i:=d^i\otimes_R\id_L:
 P^i\otimes_R L\longrightarrow P^{i+1}\otimes_R L,
 \qquad L\in\{k,K\},
\]
\[
 r_i:=\operatorname{rank}_R P^i,\qquad
 a_i(L):=\operatorname{rank}_L(d_L^i)
        =\dim_L\operatorname{im}(d_L^i).
\]
A minor which is nonzero modulo $t$ is nonzero over $K$, so
$a_i(k)\le a_i(K)$. Therefore
\[
 \begin{aligned}
 \dim_L H^i(P^\bullet\otimes_RL)&=r_i-a_i(L)-a_{i-1}(L),\\
 \dim_k H^i(P^\bullet\otimes_Rk)&\ge\dim_K H^i(P^\bullet\otimes_RK).
 \end{aligned}
\]
There are only finitely many degrees. Summing and applying
\cref{lem:ext-growth}, with $qn\ne0$, gives
\[
 \iota(B_0,\Upsilon^nB_0)\ge\iota(B,T_A^{qn}B)=e^2|q|n+2.
\]

Choose a split generator $G_0$ of $\Db(X)$ and put $G=G_0\oplus B_0$,
then $G$ is still a split generator of $\Db(X)$.
Consequently $\iota(G,\Upsilon^nG)\ge \iota(B_{0}, \Upsilon^nB_{0} )\ge e^2|q|n+2$.
If $\hcat(\Upsilon)=0$, by definition
\[
 \hpol(\Upsilon)=\limsup_{n\to\infty}
 \frac{\log\iota(G,\Upsilon^nG)}{\log n}
 \ge\lim_{n\to\infty}
 \frac{\log(e^2|q|n+2)}{\log n}=1.
\]
\end{proof}

We now prove \cref{thm:main}.
\begin{theorem}\label{thm:conjugacy-body}
Let $X$ be a smooth projective complex K3 surface, let $S\in\Db(X)$ be
spherical, and let $\Psi\in\Torr(\Db(X))$.  Assume that there exist
$G\in\Aut(\Db(X))$ and $r\in\mathbb Z$ such that
\[
  G(S)\simeq\OO_X[r].
\]
Put
\[
  \Upsilon:=T_S\circ\Psi.
\]
If $\hcat(\Upsilon)=0$, then
\[
  \hpol(\Upsilon)\ge 1.
\]
In particular $\hpol(\Upsilon)>0$.
\end{theorem}

\begin{proof}
By \cref{prop:reduction}, take $S=\OO_X$.
By \cref{lem:parity}, write $a=2u$ and $b=2v$, with $u,v\in\mathbb Z$.
Let $\mathcal T$ be the relative evaluation kernel of
\cref{lem:relative-quotient}, and set
$\widehat\Upsilon:=\Phi_{\mathcal T}\circ\widehat\Psi$.
Over $K=\mathbb C((t))$, the same corollary gives
\[
 \begin{aligned}
 \widehat\Upsilon_0&\simeq T_{\OO_X}\circ\Psi,\\
 \widehat\Upsilon_K&\simeq T_A^q[2v],\qquad q:=2u+1\ne0,\\
 (\widehat\Upsilon^{\,n})_K
 &\simeq(\widehat\Upsilon_K)^n
 \simeq T_A^{qn}[2vn]\qquad(n\ge1).
 \end{aligned}
\]
By \cref{lem:relative-quotient} and \cref{lem:point-object},
\cref{lem:ext-growth} applies to $A,B\in\Db(\cX_K)$ with $e=1$.
Apply \cref{prop:entropy-transfer}, using formulas \eqref{eq:formal-hom-base-change}.
Here  $M=\cB$ and $N=\widehat\Upsilon^n\cB$ for each fixed $n$.
Their special restrictions are $\OO_x,(T_{\OO_X}\circ\Psi)^n\OO_x$, while their generic
restrictions are $B,T_A^{qn}B[2vn]$, by
\cref{lem:relative-quotient}. These are exactly the two Hom complexes
required in \cref{prop:entropy-transfer}.
It gives
\[
 \iota(B_0,(T_{\OO_X}\circ\Psi)^nB_0)\ge |q|n+2,\qquad
 \hpol(T_{\OO_X}\circ\Psi)\ge1
\]
under the hypothesis $\hcat(T_{\OO_X}\circ\Psi)=0$.
\end{proof}

\subsection{Picard-rank-one examples of degrees two, four and eight}
\label{sec:small-degree-examples}

In degrees two, four and eight, every spherical object on a K3 surface of Picard rank one satisfies the conjugacy hypothesis of \cref{thm:main}. 
\begin{corollary}[Degrees two, four and eight]
\label{cor:small-degree-conjugacy}
Let $\operatorname{Pic}(X)=\mathbb ZH$, with $H$ ample and
$H^2\in\{2,4,8\}$. For every spherical object $S\in\Db(X)$ there
is an autoequivalence $G$ such that $G(S)\simeq\OO_X$.
Consequently, for every $\Psi\in\Torr(\Db(X))$,
\[
 \hcat(T_S\Psi)=0\quad\Longrightarrow\quad\hpol(T_S\Psi)\ge1.
\]
\end{corollary}

\begin{proof}
Since $S$ is spherical, $(v(S),v(S))=-2$.
By \cref{cor:fan-lai-root-orbit}, choose $G\in\Aut(\Db(X))$ with
\[
 v(G(S))=G^H(v(S))=v(\OO_X).
\]
Both $G(S)$ and $\OO_X$ are spherical. By \cref{p3:2.34}, there exists
$g\in\Torr(\Db(X))$ such that
\[
 g(G(S))\simeq\OO_X.
\]
Thus $(g\circ G)(S)\simeq\OO_X$.
The polynomial entropy bound now follows from \cref{thm:main}.
\end{proof}

The geometric examples are as follows:
\begin{center}
\begin{tabular}{@{}cl@{}}
\toprule
$H^2$ & K3 surface \\
\midrule
$2$ & A double cover of $\mathbb P^2$ branched along a smooth sextic \\
$4$ & A smooth quartic surface in $\mathbb P^3$ \\
$8$ & A smooth intersection of three quadrics in $\mathbb P^5$ \\
\bottomrule
\end{tabular}
\end{center}
Therefore \cref{thm:main} answers
Fan--Lai's Question~6.7 for all spherical objects in these three degrees.

\begin{remark}
For comparison, when $H^2=6$, \cite[Lemma~4.5]{FanLai} gives two
orbits of $(-2)$-points. Thus not every spherical Mukai vector lies
in the orbit of $v(\OO_X)$, even up to sign, and the conjugacy
argument above does not apply to every spherical object in degree six.
\end{remark}

\section{Proof of Theorem~\ref{thm:picard-main}}
\label{sec:zero-branch-solved}

\subsection{Reduction to a stable spherical bundle}

Let $X$ be a smooth projective K3 surface with $\operatorname{Pic}(X)=\mathbb ZH$,
where $H$ is a primitive ample divisor and $H^2=2d$. As in
\cref{sec:autoequivalence-background}, let $E_\rho$ be the unique stable
spherical vector bundle with Mukai vector $\rho\in\Delta^+(X)$.

For a spherical object $S$, choose a shift $S[l]$ such that
$\delta=v(S[l])\in\Delta^+(X)$, as in \cref{sec:autoequivalence-background}.
By \cref{p3:2.34}, there is a $g\in\Torr(\Db(X))$ with
$g(S[l])\simeq E_\delta$. Since $T_{S[l]}\simeq T_S$, \eqref{eq:twist-basic} gives
\[
 g(T_S\circ\Psi)g^{-1}\simeq T_{E_\delta}\circ(g\Psi g^{-1}).
\]
Conjugation preserves both entropies. Hence it is enough to treat $S=E_\delta$.

The construction below includes rank one. From now on, we put
\[
  r:=\operatorname{rk}(E_\delta)\ge1.
\]

\subsection{The identity kernel on the weight-one category}
\label{sec:weight-categories}

Throughout \crefrange{sec:weight-categories}{sec:gerbe-HT-kernels},
let $\cX\to\Spf R$ be a smooth proper formal K3 family and
$\pi:\mathfrak X\to\cX$ a banded $\mu_r$-gerbe.
We identify the Fourier--Mukai kernel of the identity functor on the
weight-one category $\operatorname{Perf}(\mathfrak X)^{(1)}$ introduced in
\cref{sec:gerbe-character-weights}.

 Let
\[
  \Delta\colon\mathfrak X\longrightarrow
  \mathfrak X\times_R\mathfrak X
\]
be the diagonal map. For $r>1$, the diagonal kernel has the canonical character weight decomposition:
\begin{equation}\label{eq:diagonal-weight-decomposition}
  \Delta_*\OO_{\mathfrak X}
  \simeq
  \bigoplus_{i\in\mathbb Z/r\mathbb Z}\mathcal I_i,
  \qquad
  \mathcal I_i
  :=\bigl(\Delta_*\OO_{\mathfrak X}\bigr)^{(-i,i)}.
\end{equation}
Here the superscript $(-i,i)$ means the simultaneous eigensummand on which
$(\xi_1,\xi_2)\in\mu_r\times\mu_r$ acts by
$\xi_1^{-i}\xi_2^i$.  To see why these biweights occur, restrict
the character $(a,b)$ to the diagonal stabilizer
$\Delta\mu_r=\{(\xi,\xi)\}$.  It becomes $\xi^{a+b}$, where
$\OO_{\mathfrak X}$ has trivial stabilizer character.  Thus $a+b=0$. So only the biweight $(-i,i)$ survives.

\begin{lemma}\label{lem:diagonal-character-kernels}
Each $\mathcal I_i$ is perfect. For $P\in\operatorname{Perf}(\mathfrak X)^{(j)}$,
there is a natural isomorphism
\[
  \Phi_{\mathcal I_i}(P)
  =Rp_{2*}\bigl(p_1^*P\otimes^{\mathbf L}\mathcal I_i\bigr)
  \simeq
  \begin{cases}
    P,&j=i,\\
    0,&j\ne i.
  \end{cases}
\]
In particular, $\mathcal I_1$ is the identity kernel on
$\operatorname{Perf}(\mathfrak X)^{(1)}$.
\end{lemma}
\begin{proof}
The first stabilizer acts on $p_1^*P\otimes^{\mathbf L}\mathcal I_i$
with weight $j-i$. Since $p_2$ factors through $\pi\times\id_{\mathfrak X}$,
\cref{lem:weight-zero-descent} gives $\Phi_{\mathcal I_i}(P)=0$ for $i\ne j$.
Thus only $\mathcal I_j$ contributes to the transform in the diagonal
kernel of \eqref{eq:diagonal-weight-decomposition}.
As $\Delta$ is finite and $p_1\Delta=p_2\Delta=\id_{\mathfrak X}$,
the projection formula gives
\[
  \Phi_{\mathcal I_j}(P)
  \simeq Rp_{2*}(p_1^*P\otimes^{\mathbf L}\Delta_*\OO_{\mathfrak X})
  \simeq Rp_{2*}\Delta_*L\Delta^*p_1^*P
  \simeq P.
\]

To check perfection, we factor the diagonal map as
\[
  \mathfrak X\xrightarrow{\Delta_\pi}
  \mathfrak X\times_{\cX}\mathfrak X
  \xrightarrow{\iota_\Delta}\mathfrak X\times_R\mathfrak X.
\]
Here $\Delta_\pi$ is a $\mu_r$-torsor, so
$(\Delta_\pi)_*\OO_{\mathfrak X}$ is locally free of rank $r$.
The immersion $\iota_\Delta$ fits into the Cartesian square
\[
\begin{tikzcd}[column sep=large]
  \mathfrak X\times_{\cX}\mathfrak X
    \arrow[r,"\iota_\Delta"] \arrow[d,"\pi\circ\mathrm{pr}_1"'] &
  \mathfrak X\times_R\mathfrak X \arrow[d,"\pi\times\pi"] \\
  \cX \arrow[r,"\Delta_{\cX/R}"'] & \cX\times_R\cX .
\end{tikzcd}
\]
Since the formal scheme $\cX$ is smooth of relative dimension two over
$\Spf R$, its diagonal is a regular closed immersion of codimension two,
and so is its base change $\iota_\Delta$ along the flat map $\pi\times\pi$.
Hence $(\iota_\Delta\circ\Delta_\pi)_* \mathcal O_{\mathfrak X}=\Delta_*\mathcal O_{\mathfrak X}$ 
and its summands $\mathcal I_i$ are perfect.
\end{proof}

\Needspace{5\baselineskip}
\subsection{Central localization}
\label{sec:weight-localization}

\paragraph{Relative objects.}
Write
\[
  \mathfrak X_n:=\mathfrak X\times_R R/(t^{n+1})\quad(n\ge0),
  \qquad
  \mathfrak X_0=\mathfrak X\times_R\mathbb C.
\]
A \emph{relative object} $Q$ means a perfect complex on the formal stack
$\mathfrak X$. Writing $Q_n$ for its derived restriction to
$\mathfrak X_n$, then we have
\[
 L i_{m,n}^*Q_n\simeq Q_m,\qquad
 i_{m,n}:\mathfrak X_m\hookrightarrow\mathfrak X_n
 \quad(0\le m\le n).
\]

Put $\mathcal D_R=\operatorname{Perf}(\mathfrak X)^{(1)}$, and let
$\mathcal D_{R,0}$ be its full subcategory of objects with
$t$-power-torsion cohomology. Both inherit their triangulated
structures from the derived category of sheaves on $\mathfrak X$.
Choose the usual $R$-linear dg enhancement $\mathcal C_R$ of
$\mathcal D_R$, and let
$\mathcal C_{R,0}$ be its full dg subcategory on objects of
$\mathcal D_{R,0}$. We write
\[
 \RHom_{\mathcal D_R}(M,N)
 :=\Hom^\bullet_{\mathcal C_R}(M,N)\quad\text{in }D(R).
\]
For the quotient below, $\RHom$ is
understood in the induced dg enhancement constructed in the proof.

\begin{lemma}\label{lem:weight-localization}
Put $\mathcal D_K:=\mathcal D_R/\mathcal D_{R,0}$.
For relative perfect weight-one objects $M,N$,
\[
 \RHom_{\mathcal D_K}(M_K,N_K)
 \simeq \RHom_{\mathcal D_R}(M,N)\otimes_R K.
\]
This quotient has an induced $K$-linear dg enhancement.
\end{lemma}
\begin{proof}
We first show that
\[
 M\in\mathcal D_{R,0}
 \quad\Longleftrightarrow\quad
 t^a\id_M=0\text{ for some }a\ge1.
\]
If $t^a\id_M=0$, then $t^a$ annihilates every cohomology sheaf of $M$,
so $M\in\mathcal D_{R,0}$.

Conversely, we first work in the derived category of sheaves on $\mathfrak X$.
Consider a triangle
\[
 A\xrightarrow{i}B\xrightarrow{p}C\longrightarrow A[1]
\]
with $t^a\id_A=0$ and $t^c\id_C=0$. Since
$p\circ(t^c\id_B)=(t^c\id_C)\circ p=0$, exactness of $\Hom(B,-)$
gives a map $f\colon B\to A$ with $i\circ f=t^c\id_B$. Hence
\[
 t^{a+c}\id_B=i\circ(t^a\id_A)\circ f=0.
\]

Now let $M\in\mathcal D_{R,0}$. Only finitely many $\HH^j(M)$ are
nonzero, and each is annihilated by a power of $t$. Applying the
triangle argument successively to
\[
 \tau^{\le j-1}M\longrightarrow\tau^{\le j}M
 \longrightarrow\HH^j(M)[-j]\longrightarrow(\tau^{\le j-1}M)[1]
\]
shows that $t^N\id_M=0$ for some $N\ge1$. This equality also holds in
the full subcategory $\mathcal D_R=\operatorname{Perf}(\mathfrak X)^{(1)}$
of the derived category.
Moreover, the same
triangle argument, together with closure under shifts and direct
summands, shows that $\mathcal D_{R,0}$ is a thick subcategory.

Let $\mathcal L$ be a category that has the same objects as $\mathcal D_R$ and morphisms
\[
 \Hom_{\mathcal L}(M,N)
 :=\Hom_{\mathcal D_R}(M,N)\otimes_RK,
\]
with composition induced by that of $\mathcal D_R$.
Write $j:\mathcal D_R\to\mathcal L$ for the functor $x\mapsto x\otimes1$
and $q:\mathcal D_R\to\mathcal D_K$ for the quotient functor.
Apply Balmer's central localization theorem
\cite[Corollary~3.10]{BalmerCentralLocalization} to
$\operatorname{Perf}(\mathfrak X)$ with tensor unit $\OO_{\mathfrak X}$ and
$S=\{1,t,t^2,\ldots\}\subseteq\operatorname{End}(\OO_{\mathfrak X})$.
The resulting Verdier quotient has the same objects, and its morphism groups are
obtained by tensoring with $K=R[t^{-1}]$. In particular, an object $M$ maps
to zero precisely when $t^a\id_M=0$ for some $a\geq1$.
The character decomposition splits both the category and the subcategory
of such objects. By the criterion above, the latter has weight-one component
$\mathcal D_{R,0}$, so localization on the weight-one component identifies
$q$ with $j$.
This proves, globally,
\[
 \mathcal D_K\simeq\mathcal L,\qquad
 \Ext^j_{\mathcal D_K}(M_K,N_K)
 \simeq\Ext^j_{\mathcal D_R}(M,N)\otimes_RK.
\]
For the formal-scheme case, see \cite[Proposition~2.9]{HMSformal}.

For the derived-Hom isomorphism, use the dg enhancement
$\mathcal C_R$ fixed above and put
\[
 C_{M,N}^{\bullet}:=\Hom_{\mathcal C_R}^{\bullet}(M,N)
 \simeq\RHom_{\mathcal D_R}(M,N).
\]
Define a dg category $\mathcal C_K$ with the same objects by
\[
 \Hom_{\mathcal C_K}^{\bullet}(M,N):=C_{M,N}^{\bullet}\otimes_RK,
 \qquad d(u/t^a):=(du)/t^a,
\]
composition induced naturally by that of $\mathcal C_R$. Flatness of $K$ gives
\[
 H^i\Hom_{\mathcal C_K}^{\bullet}(M,N)
 \simeq H^i(C_{M,N}^{\bullet})\otimes_RK
 \simeq\Ext^i_{\mathcal D_K}(M_K,N_K).
\]
For $i=0$ these identifications preserve composition and give
$H^0(\mathcal C_K)\simeq\mathcal D_K$ as categories.

To obtain a dg enhancement of $\mathcal{D}_{K}$, we must also
check that shifts and cones are represented by objects of
$\mathcal C_K$ and induce the quotient triangles. Shifts and finite sums are inherited from
$\mathcal C_R$. For cones, let
$f=u/t^a\in\Hom_{\mathcal C_K}^{0}(M,N)$ satisfy $df=0$.
Here $(du)/t^a=0$ means that $t^bdu=0$ for some $b\ge0$.
Consequently
\[
 v:=t^bu,\qquad dv=0,\qquad n:=a+b,\qquad f=v/t^n.
\]
The closed morphism $v$ has a cone $P:=\Cone(v)$ in $\mathcal C_R$.
For each $W\in\mathcal C_R$, applying
$\Hom_{\mathcal C_R}^{\bullet}(W,-)$ to the dg cone $P=\Cone(v)$
and tensor this cone with $K$ gives
\[
 \Hom_{\mathcal C_K}^{\bullet}(W,P)
 \simeq
 \Cone\!\left(
 \Hom_{\mathcal C_K}^{\bullet}(W,M)
 \xrightarrow{\,v\circ-\,}
 \Hom_{\mathcal C_K}^{\bullet}(W,N)\right).
\]
In $\mathcal C_K$, the square
\[
\begin{tikzcd}
 M \arrow[r,"v"] \arrow[d,"t^n\id_M"'] &
 N \arrow[d,"\id_N"]\\
 M \arrow[r,"f"'] & N
\end{tikzcd}
\]
commutes because $f\circ(t^n\id_M)=v$. Both vertical arrows are
invertible. Applying $\Hom_{\mathcal C_K}^{\bullet}(W,-)$ therefore
gives an isomorphism between the cones of $v\circ-$ and $f\circ-$,
natural in $W$. Hence $P$ represents the cone of $f$ in $\mathcal C_K$.
The resulting triangle for $f$ is isomorphic to the image of the
triangle for $v$ under the exact quotient functor $q$. It is therefore distinguished in
the Verdier quotient, and $\mathcal C_K$ gives a dg enhancement
of $\mathcal D_K$.

For any $M,N\in\mathcal D_R$, we have:
\[
 \begin{aligned}
 \RHom_{\mathcal D_K}(M_K,N_K)
 &\simeq\Hom_{\mathcal C_K}^{\bullet}(M,N)\\
 &=C_{M,N}^{\bullet}\otimes_RK\\
 &\simeq\RHom_{\mathcal D_R}(M,N)\otimes_RK.
 \end{aligned}
\]
\end{proof}

\subsection{Relative duality and inverse kernels}
\label{sec:weight-duality}

For $n\ge 0$, let $\pi_n$ be the restriction of $\pi$ to the $n$th thickening.
The square
\[
 \begin{array}{ccc}
 \mathfrak X_n&\xrightarrow{\ i_n\ }&\mathfrak X\\
 {\scriptstyle\pi_n}\downarrow&&\downarrow{\scriptstyle\pi}\\
 \cX_n&\xrightarrow{\ \bar i_n\ }&\cX
 \end{array}
\]
is cartesian. Applying \cref{lem:weight-zero-descent} with $B=A/(t^{n+1})$
on a chart $\Spf A$ gives, for $W\in\operatorname{Perf}(\mathfrak X)$,
\begin{equation}\label{eq:invariants-base-change}
 L\bar i_n^*R\pi_*W\simeq R\pi_{n*}Li_n^*W.
\end{equation}

\begin{lemma}\label{lem:weight-duality}
For \(M,N\in\mathcal D_R\), put
\[
 V_{MN}:=\RHom_{\mathfrak X}(M,N)
 =\mathbf R\Gamma\!\left(
 \mathfrak X,\mathbf R\mathcal Hom_{\OO_{\mathfrak X}}(M,N)
 \right).
\]
Then $V_{MN}$ is perfect over $R$, and there is a natural duality
\begin{equation}\label{eq:weight-duality}
 V_{MN}^{\vee_R}\simeq V_{NM}[2].
\end{equation}
It commutes with special and generic restriction.
Consequently the categorical generic weight category has Serre functor
\([2]\).
\end{lemma}
\begin{proof}
Let
\[
 H_{MN}:=\mathbf R\mathcal Hom_{\OO_{\mathfrak X}}(M,N)
 \simeq M^\vee\otimes_{\OO_{\mathfrak X}}^{\mathbf L}N,
\]
where $M^\vee:=\mathbf R\mathcal Hom_{\OO_{\mathfrak X}}(M,\OO_{\mathfrak X})$.

Since $H_{MN}$ is perfect of weight zero,
\cref{lem:weight-zero-descent} implies that $P_{MN}=R\pi_*H_{MN}$ is perfect on $\cX$. We have
\[
 V_{MN}=R\Gamma(\mathfrak X,H_{MN})
 \simeq R\Gamma(\cX,R\pi_*H_{MN})=R\Gamma(\cX,P_{MN}).
\]
Since $\cX$ is proper over $\Spf R$, $R$ is a discrete valuation ring, and $P_{MN}$ is perfect,
$V_{MN}\in D^b_{\mathrm{coh}}(R)=\operatorname{Perf}(R)$ by
\cite[Proposition~2.10]{HMSformal}. So $V_{MN}$ is perfect over $R$.

Dualizing $H_{MN}$ gives
\[
 H_{MN}^\vee=(M^\vee\otimes^LN)^\vee
 \simeq N^\vee\otimes^LM=H_{NM}.
\]
By compatibility with duals in \cref{lem:weight-zero-descent},
$P_{MN}^\vee\simeq P_{NM}$. Apply
\eqref{eq:formal-duality-explicit} with $Z=\cX$, $d=2$, and
$P=P_{MN}$ we have:
\[
\begin{aligned}
 V_{MN}^{\vee_R}
 &\simeq\RHom_{\cX}(P_{MN},\omega_{\cX/R}[2])\\
 &=R\Gamma(\cX,P_{MN}^\vee\otimes\omega_{\cX/R})[2]
 \simeq R\Gamma(\cX,P_{NM})[2]=V_{NM}[2].
\end{aligned}
\]

For $n\geq 0$, put $M_n=Li_n^*M$ and $N_n=Li_n^*N$.
Applying \eqref{eq:formal-global-sections-base-change} and then
\eqref{eq:invariants-base-change} gives
\[
\begin{aligned}
 V_{MN}\otimes_R^{\mathbf L}R_n
 &\simeq R\Gamma(\cX_n,L\bar i_n^*P_{MN})\\
 &\simeq R\Gamma(\cX_n,R\pi_{n*}Li_n^*H_{MN})\\
 &\simeq R\Gamma(\mathfrak X_n,M_n^\vee\otimes^{\mathbf L}N_n)
 =\RHom_{\mathfrak X_n}(M_n,N_n).
\end{aligned}
\]
The third line uses \eqref{eq:perfect-operation-pullback}. By \eqref{eq:perfect-operation-pullback} and \eqref{eq:weight-duality}
$V_{MN}^{\vee_R}\otimes_R^{\mathbf L}R_n=(V_{MN}\otimes_R^{\mathbf L}R_n)^{\vee_{R_{n}}}
=(V_{MN,n})^{\vee_{R_{n}}}=V_{NM,n}[2]$.
When $n=0$ this means that duality commutes with special restriction.

For the categorical generic restriction, by \cref{lem:weight-localization} we have
\[
 \RHom_{\mathcal D_K}(M_K,N_K)=V_{MN}\otimes_RK.
\]
Representing $V_{MN}$ by a bounded finite free complex, then termwise duality
identifies
\[
 (V_{MN}\otimes_RK)^{\vee_K}
 =V_{MN}^{\vee_R}\otimes_RK
 \simeq(V_{NM}\otimes_RK)[2].
\]
Thus duality also commutes with generic fiber restriction.
The Serre functor on $\mathcal D_K$ is therefore $[2]$.
\end{proof}

In fact, formula \eqref{eq:weight-duality} can generalize to any two perfect complexes of the
same weight on $\mathfrak X$, since their internal Hom has weight zero.
On the product case, let $Z=\mathfrak X\times_R\mathfrak X$, let $P,Q$ be perfect complexes of the
same biweight $(a,b)$. Their internal Hom
$\mathbf R\mathcal Hom_Z(P,Q)\simeq P^\vee\otimes^{\mathbf L}Q$ has biweight
$(0,0)$, thus it descends along $\pi\times\pi$ to $\cX\times_R\cX$.
Fix a trivialization of canonical bundle $\sigma:\OO_{\cX}\xrightarrow{\sim}\omega_{\cX/R}$.
Let $q_1,q_2:\cX\times_R\cX\to\cX$ be the projections, we have
\[
  \OO_{\cX\times_R\cX}
  \cong q_1^*\omega_{\cX/R}\otimes q_2^*\omega_{\cX/R}
  \simeq\omega_{(\cX\times_R\cX)/R}.
\]
Since the product has relative dimension four, \eqref{eq:formal-duality-explicit} gives
\[
  \RHom_Z(P,Q)^{\vee_R}\simeq\RHom_Z(Q,P)[4].
\]
The product case will be used in the proof of \cref{lem:weight-adjoint}.

We next consider how Fourier--Mukai kernels behave under restriction to a thickening.
Pullback and derived tensor product commute with derived restriction, so it remains to
check base change for $p_{13}$ in kernel convolution and for $p_2$ in the formula of $\Phi_{\mathcal Q}(M)$.
This explicitly is given in the following lemma.

\begin{lemma}\label{lem:weight-kernel-restriction}
Let $\mathcal A,\mathcal B,\mathcal Q$ be perfect kernels of biweight $(-1,1)$
on $\mathfrak X\times_R\mathfrak X$, and let $M\in\operatorname{Perf}(\mathfrak X)^{(1)}$.
For each $n\geq 0$, put $R_n=R/(t^{n+1})$ and let
$i_n:\mathfrak X_n=\mathfrak X\times_R\operatorname{Spec}R_n\hookrightarrow\mathfrak X$
be the induced closed immersion. For objects on $\mathfrak X$, the subscript $n$
denotes $Li_n^*$. For kernels it denotes $Lj_n^*$ along the induced closed immersion
\[
 j_n:\mathfrak X_n\times_{R_n}\mathfrak X_n\hookrightarrow\mathfrak X\times_R\mathfrak X.
\]
These derived pullbacks give natural isomorphisms
\[
\begin{aligned}
 (\mathcal A*\mathcal B)_n &\simeq \mathcal A_n*\mathcal B_n,\\
 \bigl(\Phi_{\mathcal Q}(M)\bigr)_n &\simeq \Phi_{\mathcal Q_n}(M_n).
\end{aligned}
\]
\end{lemma}
\begin{proof}
For the convolution, $\mathcal A*\mathcal B=Rp_{13*}W$ with
$W=p_{12}^*\mathcal B\otimes^Lp_{23}^*\mathcal A$.
Since derived restriction commutes with pullback and derived tensor product, we have
$W_n\simeq p_{12,n}^*\mathcal B_n\otimes^Lp_{23,n}^*\mathcal A_n$.
So we just need to show that $(Rp_{13*}W)_n\simeq Rp_{13,n*}W_n$.
Writing $\mathfrak X^m_R$ for the $m$-fold fibre product over $R$,
we factor $p_{13}$ as
\[
 \mathfrak X^3_R\xrightarrow{q}
 \mathfrak X\times_R\cX\times_R\mathfrak X
 \xrightarrow{\bar p_{13}}\mathfrak X^2_R.
\]
Here $q=\id_{\mathfrak X}\times\pi\times\id_{\mathfrak X}$ and
$\bar p_{13}$ projects onto the first and third factors, so
$\bar p_{13}\circ q=p_{13}$. The map $q$ is a $\mu_r$-gerbe, and
$\bar p_{13}$ is smooth, proper and representable.
Since $\operatorname{wt}(W)=(-1,1,0)+(0,-1,1)=(-1,0,1)$,
$Rq_*W$ is obtained by exact weight-zero descent in the middle factor.
Using the factorization of $p_{13}$ gives
\begin{equation}\label{eq:weight-projection-base-change}
\begin{aligned}
 (Rp_{13*}W)_n
 &\simeq (R\bar p_{13*}Rq_*W)_n\\
 &\simeq R\bar p_{13,n*}(Rq_*W)_n\\
 &\simeq R\bar p_{13,n*}Rq_{n*}W_n
 \simeq Rp_{13,n*}W_n .
\end{aligned}
\end{equation}
The second line uses base change for the smooth proper projection
$\bar p_{13}$.
The third line uses \cref{lem:weight-zero-descent} for the gerbe $q$.
The first base-change map is natural in $Rq_*W$ and the second is
natural in $W$, so \eqref{eq:weight-projection-base-change} is natural
in morphisms $W\to W'$.

For the kernel action, set
\[
 H:=\mathcal Q\otimes^{\mathbf L}Lp_1^*M,
 \qquad \operatorname{wt}(H)=(-1,1)+(1,0)=(0,1),
 \qquad \Phi_{\mathcal Q}(M)=Rp_{2*}H.
\]
Here $\Phi_{\mathcal Q}:\mathcal D_R\to\mathcal D_R$ is an
$R$-linear exact functor.
Factor the second projection as
\[
 \mathfrak X\times_R\mathfrak X
 \xrightarrow{q_2}\cX\times_R\mathfrak X
 \xrightarrow{\bar p_2}\mathfrak X,
 \qquad q_2=\pi\times\id_{\mathfrak X},
 \qquad \bar p_2\circ q_2=p_2.
\]
As for $p_{13}$, apply base change
to the smooth proper representable projection $\bar p_2$ and then to
the gerbe $q_2$. Using \eqref{eq:perfect-operation-pullback} for $H_n$
gives, naturally in $\mathcal Q$ and $M$,
\[
 \bigl(\Phi_{\mathcal Q}(M)\bigr)_n
 \simeq Rp_{2,n*}H_n
 \simeq Rp_{2,n*}(\mathcal Q_n\otimes^{\mathbf L}Lp_{1,n}^*M_n)
 =\Phi_{\mathcal Q_n}(M_n). \qedhere
\]
\end{proof}

\emph{Projection formula.}
With the notation of the preceding proof, for $P\in\operatorname{Perf}(\mathfrak X^2_R)$
apply the projection
formula of \cref{lem:weight-zero-descent} to $q$, then
\eqref{eq:projection-formula-explicit} to $\bar p_{13}$ we obtain the projection formula for $p_{13}$:
\[
 \begin{aligned}
 Rp_{13*}(W\otimes^{\mathbf L}Lp_{13}^*P)
 &\simeq R\bar p_{13*}Rq_*
   (W\otimes^{\mathbf L}Lq^*L\bar p_{13}^*P)\\
 &\simeq R\bar p_{13*}(Rq_*W\otimes^{\mathbf L}L\bar p_{13}^*P)\\
 &\simeq Rp_{13*}W\otimes^{\mathbf L}P .
 \end{aligned}
\]
The same two steps for $p_2=\bar p_2\circ q_2$ give
$Rp_{2*}(H\otimes^{\mathbf L}Lp_2^*P)\simeq Rp_{2*}H\otimes^{\mathbf L}P$
for $P\in\operatorname{Perf}(\mathfrak X)$.

\emph{Passage to the categorical generic fibre.}
For $Z=\mathfrak X\times_R\mathfrak X$ above, write
\[
 \begin{aligned}
 \operatorname{Perf}(Z)_0
 &:=\{M\in\operatorname{Perf}(Z):
       \exists a\ge1,\ \forall i\in\mathbb Z,\
       t^a\mathcal H^i(M)=0\},\\
 \operatorname{Perf}(Z)_K
 &:=\operatorname{Perf}(Z)/\operatorname{Perf}(Z)_0.
 \end{aligned}
\]
For each fixed character component, we use the subscripts $0$ and $K$ for
its $t$-torsion subcategory and the corresponding quotient category, respectively.
We use the same quotient construction on $\mathfrak X$ and on the products
in the factorizations of $p_{13}$ and $p_2$. Write $P_K$ for the image of $P$ in
the corresponding quotient.

The following lemma is the counterpart of \cref{lem:weight-kernel-restriction}
on the categorical generic fibre.
\begin{lemma}\label{lem:weight-generic-kernel-restriction}
Let $\mathcal A,\mathcal B,\mathcal Q$ be perfect kernels of biweight $(-1,1)$
on $Z=\mathfrak X\times_R\mathfrak X$, and let $M\in\operatorname{Perf}(\mathfrak X)^{(1)}$.
Kernel convolution and kernel action descend to the categorical generic fibre,
with natural isomorphisms
\begin{equation}\label{eq:weight-generic-convolution-action}
 \begin{aligned}
 (\mathcal A*\mathcal B)_K
 &\simeq\mathcal A_K*\mathcal B_K,\\
 \bigl(\Phi_{\mathcal Q}(M)\bigr)_K
 &\simeq\Phi_{\mathcal Q_K}(M_K).
 \end{aligned}
\end{equation}
\end{lemma}
\begin{proof}
The argument of \cref{lem:weight-localization} gives
\[
 M\in\operatorname{Perf}(Z)_0
 \quad\Longleftrightarrow\quad
 t^a\id_M=0\text{ for some }a\ge1.
\]
We first consider the derived pushforwards $Rq_*$, $R\bar p_{13*}$,
$Rq_{2*}$, and $R\bar p_{2*}$. We also consider derived pullback along
a projection and derived tensor product with a fixed perfect complex. Each of these functors preserves perfect complexes.
For the gerbe pushforward this follows from
\cref{lem:weight-zero-descent}, and for $\bar p_{13}$ and $\bar p_2$
it follows from proper coherent pushforward and
regularity on the formal charts. Pullback and tensor product
preserve perfect complexes directly. Let $F$ denote any of these functors.
Since $F$ is exact and $R$-linear, we have
\[
 t^a\id_M=0
 \quad\Longrightarrow\quad
 t^a\id_{F(M)}=F(t^a\id_M)=0,
\]
so $F$ preserves the torsion subcategories.

Let $\ell_Z:\operatorname{Perf}(Z)\to\operatorname{Perf}(Z)_K$
denote the quotient functor. For
$F:\operatorname{Perf}(Z)\to\operatorname{Perf}(Z')$,
the composite $\ell_{Z'}F$ annihilates
$\operatorname{Perf}(Z)_0$. The universal property of the Verdier
quotient \cite[\href{https://stacks.math.columbia.edu/tag/05RJ}{Tag 05RJ}]{StacksProject} therefore gives an exact
functor $F_K$ satisfying
\[
 F_K\ell_Z\simeq\ell_{Z'}F,
 \qquad F_K(M_K)=(F(M))_K.
\]

For tensor products, let $M,N\in\operatorname{Perf}(Z)$. If
$t^a\id_M=0$, then
\[
 t^a\id_{M\otimes_{\OO_Z}^{\mathbf L}N}
 =(t^a\id_M)\otimes^{\mathbf L}\id_N=0.
\]
Thus tensor product preserves the torsion subcategory in either
variable, so $\operatorname{Perf}(Z)_0$ is a thick tensor ideal.
The quotient therefore inherits the standard tensor structure,
and $\ell_Z$ satisfies the natural compatibility
\[
 \ell_Z(M)\otimes^{\mathbf L}\ell_Z(N)
 \simeq\ell_Z\bigl(M\otimes_{\OO_Z}^{\mathbf L}N\bigr).
\]
Composing the induced pullbacks, tensor product and pushforwards in the
definitions of $\mathcal A*\mathcal B$ and $\Phi_{\mathcal Q}(M)$ gives
the natural isomorphisms in \eqref{eq:weight-generic-convolution-action}.
\end{proof}

The preceding proof shows that pullback, derived tensor product and pushforward
commute naturally with the quotient functors. Hence the projection formula also
holds on the categorical generic fibre.

We next show that the identity kernel restricts to the identity kernel on each
infinitesimal thickening, and that restriction to the special fibre preserves
the associativity and unit isomorphisms for convolution.

\begin{lemma}
\label{lem:weight-convolution-restriction}
For $n=0$, the convolution isomorphisms of \cref{lem:weight-kernel-restriction}
\[
 \beta_{\mathcal A,\mathcal B}:
 (\mathcal A*\mathcal B)_0\xrightarrow{\sim}
 \mathcal A_0*\mathcal B_0
\]
are natural in morphisms of the kernels and compatible with
associativity. For each $n\ge0$, the canonical diagonal base-change map
induces an isomorphism
\[
 (\mathcal I_1)_n=Lj_n^*\mathcal I_1\xrightarrow{\sim}\mathcal I_{1,n},
 \qquad \mathcal I_{1,n}:=(\Delta_{n*}\OO_{\mathfrak X_n})^{(-1,1)}.
\]
Write $\gamma$ for this isomorphism when $n=0$.
Under $\beta$ and $\gamma$, the restrictions of
$\mathcal I_1*\mathcal A\simeq\mathcal A$ and
$\mathcal A*\mathcal I_1\simeq\mathcal A$
agree with the corresponding isomorphisms on the special fibre.
\end{lemma}
\begin{proof}
The map $\beta_{\mathcal A,\mathcal B}$ is given by the composite
\[
\begin{aligned}
 (\mathcal A*\mathcal B)_0
 &=\bigl(Rp_{13*}(p_{12}^*\mathcal B\otimes^{\mathbf L}
 p_{23}^*\mathcal A)\bigr)_0\\
 &\xrightarrow[\sim]{\eqref{eq:weight-projection-base-change}}
 Rp_{13,0*}\bigl((p_{12}^*\mathcal B\otimes^{\mathbf L}
 p_{23}^*\mathcal A)_0\bigr)\\
 &\xrightarrow[\sim]{\eqref{eq:perfect-operation-pullback}}
 Rp_{13,0*}(p_{12,0}^*\mathcal B_0\otimes^{\mathbf L}
 p_{23,0}^*\mathcal A_0)
 =\mathcal A_0*\mathcal B_0.
\end{aligned}
\]
Let $u:\mathcal A\to\mathcal A'$ and $v:\mathcal B\to\mathcal B'$ be morphisms.
By the naturality of
\eqref{eq:weight-projection-base-change} to the tensor map
$p_{12}^*v\otimes^{\mathbf L}p_{23}^*u$ before pushforward, and the naturality of
\eqref{eq:perfect-operation-pullback} to $p_{12}^*v$ and $p_{23}^*u$, the following diagram commutes
\[
 \begin{tikzcd}[column sep=large,row sep=large]
 (\mathcal A*\mathcal B)_0
   \arrow[r,"\beta_{\mathcal A,\mathcal B}","\sim"']
   \arrow[d,"(u*v)_0"']
 &\mathcal A_0*\mathcal B_0\arrow[d,"u_0*v_0"]\\
 (\mathcal A'*\mathcal B')_0
   \arrow[r,"\beta_{\mathcal A',\mathcal B'}","\sim"']
 &\mathcal A'_0*\mathcal B'_0.
 \end{tikzcd}
\]
So this means that $\beta$ is natural in morphisms of the kernels.

We next check that $\beta$ is compatible with associativity. On $\mathfrak X_R^4$, put
\[
 \mathcal K:=p_{12}^*\mathcal C\otimes^{\mathbf L}
 p_{23}^*\mathcal B\otimes^{\mathbf L}p_{34}^*\mathcal A,
\]
where $p_{ij}$ denotes projection onto factors $i,j$.
The associativity isomorphism is
\[
 a_{\mathcal A,\mathcal B,\mathcal C}:
 (\mathcal A*\mathcal B)*\mathcal C
 \xrightarrow{\sim}Rp_{14*}\mathcal K
 \xrightarrow{\sim}\mathcal A*(\mathcal B*\mathcal C).
\]
Compatibility of pullback, derived tensor product and pushforward
with restriction gives the following commutative diagram
\[
 \begin{tikzcd}[column sep=large,row sep=large]
 ((\mathcal A*\mathcal B)*\mathcal C)_0
   \arrow[r,"(a_{\mathcal A,\mathcal B,\mathcal C})_0"]
   \arrow[d,"{(\beta_{\mathcal A,\mathcal B}*\id_{\mathcal C_0})\circ
     \beta_{\mathcal A*\mathcal B,\mathcal C}}"']
 &(\mathcal A*(\mathcal B*\mathcal C))_0
   \arrow[d,"{(\id_{\mathcal A_0}*\beta_{\mathcal B,\mathcal C})\circ
     \beta_{\mathcal A,\mathcal B*\mathcal C}}"]\\
 (\mathcal A_0*\mathcal B_0)*\mathcal C_0
   \arrow[r,"a_{\mathcal A_0,\mathcal B_0,\mathcal C_0}"']
 &\mathcal A_0*(\mathcal B_0*\mathcal C_0).
 \end{tikzcd}
\]

Fix $n\ge0$, put $Z=\mathfrak X\times_R\mathfrak X$ and let
$i_n:\mathfrak X_n\hookrightarrow\mathfrak X$ and
$j_n:Z_n=\mathfrak X_n\times_{R_n}\mathfrak X_n\hookrightarrow Z$
be the closed immersions. We have the following natural map:
\[
 Lj_n^*(\Delta_*\OO_{\mathfrak X})
 \xrightarrow{b_\Delta}\Delta_{n*}Li_n^*\OO_{\mathfrak X}
 \simeq\Delta_{n*}\OO_{\mathfrak X_n}.
\]
Since $\mathfrak X$ is flat over $R$, we have the natural exact sequence
\[
 0\longrightarrow\OO_{\mathfrak X}
 \xrightarrow{\ t^{n+1}\ }\OO_{\mathfrak X}
 \longrightarrow i_{n*}\OO_{\mathfrak X_n}
 \longrightarrow0.
\]
The diagonal $\Delta$ factors as
\[
 \mathfrak X\xrightarrow{\Delta_\pi}
 \mathfrak X\times_{\cX}\mathfrak X
 \xrightarrow{\iota_\Delta}\mathfrak X\times_R\mathfrak X.
\]
Here $\Delta_\pi$ is finite étale. The formal scheme $\cX$ is separated over $R$, and $\iota_\Delta$
is the base change of the diagonal map of $\cX$ over $R$,
so $\iota_\Delta$ is a closed immersion. Thus $\Delta$ is finite and
hence affine, so
$\Delta_*$ is exact on quasi-coherent sheaves.
Since $\Delta\circ i_n=j_n\circ\Delta_n$, applying $\Delta_*$
to the above exact sequence gives
\[
 0\longrightarrow\Delta_*\OO_{\mathfrak X}
 \xrightarrow{\ t^{n+1}\ }\Delta_*\OO_{\mathfrak X}
 \longrightarrow j_{n*}\Delta_{n*}\OO_{\mathfrak X_n}
 \longrightarrow0.
\]
Since $Z$ is flat over $R$, we have the following locally free resolution
\[
 Rj_{n*}\OO_{Z_n}=j_{n*}\OO_{Z_n}
 \simeq[\OO_Z\xrightarrow{\ t^{n+1}\ }\OO_Z],
\]
with the two terms in degrees $-1,0$. The projection formula gives
\[
 \begin{aligned}
 Rj_{n*}Lj_n^*(\Delta_*\OO_{\mathfrak X})
 &\simeq(Rj_{n*}\OO_{Z_n})
     \otimes_{\OO_Z}^{\mathbf L}\Delta_*\OO_{\mathfrak X}\\
 &\simeq[\OO_Z\xrightarrow{\ t^{n+1}\ }\OO_Z]
     \otimes_{\OO_Z}\Delta_*\OO_{\mathfrak X}\\
 &=\bigl[\Delta_*\OO_{\mathfrak X}
     \xrightarrow{\ t^{n+1}\ }\Delta_*\OO_{\mathfrak X}\bigr].
 \end{aligned}
\]
Under $Lj_n^*\dashv Rj_{n*}$, the adjoint of $b_\Delta$ is the
quotient map given by the composite
\[
 \Delta_*\OO_{\mathfrak X}
 \xrightarrow{\eta}Rj_{n*}Lj_n^*(\Delta_*\OO_{\mathfrak X})
 \xrightarrow{Rj_{n*}b_\Delta}j_{n*}\Delta_{n*}\OO_{\mathfrak X_n},
\]
where $\eta$ is the adjunction unit.
If we represent $Rj_{n*}Lj_n^*(\Delta_*\OO_{\mathfrak X})$ by
$[\Delta_*\OO_{\mathfrak X}\xrightarrow{t^{n+1}}\Delta_*\OO_{\mathfrak X}]$,
then $\eta$ is the map that sends a local section $s$ to the same
section in degree zero. So $\mathcal H^0(\eta):\Delta_*\OO_{\mathfrak X}\to
(\Delta_*\OO_{\mathfrak X})/t^{n+1}(\Delta_*\OO_{\mathfrak X})$ is the quotient map.
Thus
\[
 \mathcal H^0(Rj_{n*}b_\Delta):
 (\Delta_*\OO_{\mathfrak X})/t^{n+1}(\Delta_*\OO_{\mathfrak X})
 \xrightarrow{\sim}j_{n*}\Delta_{n*}\OO_{\mathfrak X_n},
\]
so $Rj_{n*}b_\Delta$ is a quasi-isomorphism.
The functor $j_{n*}$ is exact and faithful on quasi-coherent sheaves.
Thus $b_\Delta$ is an isomorphism.
Taking the $(-1,1)$ character summand gives
$(\mathcal I_1)_n\xrightarrow{\sim}\mathcal I_{1,n}$.

For a biweight $(-1,1)$ kernel $\mathcal A$, the middle weights of
$\mathcal I_i*\mathcal A$ and $\mathcal A*\mathcal I_i$ are $1-i$ and
$i-1$; then $Rp_{*}\mathcal I_i*\mathcal A=Rp_{*}\mathcal A*\mathcal I_i=0$
 if $i-1\ne 0$. Only $\mathcal I_1$ survives, so
$\mathcal I_1*\mathcal A= \mathcal I*\mathcal A\simeq\mathcal A\simeq \mathcal A*\mathcal I=
\mathcal A*\mathcal I_1$.
Write $\ell_{\mathcal A}:\mathcal I_1*\mathcal A\xrightarrow{\sim}\mathcal A$
and $\ell_{\mathcal A_0}:\mathcal I_{1,0}*\mathcal A_0\xrightarrow{\sim}\mathcal A_0$
for the canonical isomorphisms. By base change and the naturality of the
projection formula, $(\ell_{\mathcal A})_0$ is the composite
\[
 (\mathcal I_1*\mathcal A)_0
 \xrightarrow{\beta_{\mathcal I_1,\mathcal A}}
 (\mathcal I_1)_0*\mathcal A_0
 \xrightarrow{\gamma*\id_{\mathcal A_0}}
 \mathcal I_{1,0}*\mathcal A_0
 \xrightarrow{\ell_{\mathcal A_0}}\mathcal A_0.
\]
The same argument can also apply to $\mathcal A*\mathcal I_1\xrightarrow{\sim}\mathcal A$.

\end{proof}

We next show that if $\Phi_{\mathcal Q_0}$ is an equivalence, then the right
adjoint kernel $\mathcal Q^R$ is an inverse to $\mathcal Q$ under convolution over $R$.
This lemma will be used in \cref{prop:twisted-family-for-spherical-bundle}.
\begin{lemma}\label{lem:weight-adjoint}
Let \(\mathcal Q\) be a perfect biweight \((-1,1)\) kernel. Its right
adjoint is represented by
\[
 \mathcal Q^R=\tau^*(\mathcal Q^\vee)[2],
\]
where \(\tau\) exchanges the factors. If the special transform is an
equivalence, then \(\mathcal Q^R\) is a relative inverse.
Convolution and inverse kernels commute with special and generic
restriction.
\end{lemma}
\begin{proof}
Put $Z=\mathfrak X\times_R\mathfrak X$ and
$Z_0=\mathfrak X_0\times_k\mathfrak X_0$, with projections $p_1,p_2$.
For $M,N\in\mathcal D_R$, we have
\[
 \begin{aligned}
 &\RHom_{\mathfrak X}(\Phi_{\mathcal Q}M,N)\\
 &\overset{\text{\cref{lem:weight-duality}}}{\simeq}
   \RHom_{\mathfrak X}(N,\Phi_{\mathcal Q}M)^{\vee_R}[-2]\\
 &\simeq\RHom_Z
   (p_2^*N,p_1^*M\otimes^{\mathbf L}\mathcal Q)^{\vee_R}[-2]\\
 &\overset{\text{\cref{lem:weight-duality}}}{\simeq}
   \RHom_Z(p_1^*M\otimes^{\mathbf L}\mathcal Q,p_2^*N)[4-2]\\
 &\simeq\RHom_Z
   (p_1^*M,\mathcal Q^\vee\otimes^{\mathbf L}p_2^*N)[2]\\
 &\simeq\RHom_{\mathfrak X}
   \bigl(M,Rp_{1*}(\mathcal Q^\vee\otimes^Lp_2^*N)[2]\bigr)\\
 &\simeq\RHom_{\mathfrak X}
   \bigl(M,\Phi_{\tau^*(\mathcal Q^\vee)[2]}(N)\bigr).
 \end{aligned}
\]
\[
 \operatorname{wt}(\mathcal Q^\vee)=(1,-1),\qquad
 \operatorname{wt}(\tau^*(\mathcal Q^\vee)[2])=(-1,1).
\]
So $\mathcal Q^R=\tau^*(\mathcal Q^\vee)[2]$.
For perfect biweight $(-1,1)$ kernels $\mathcal K,\mathcal L$, the
same duality argument on the double and triple products gives
\[
 \begin{aligned}
 \Hom_Z(\mathcal Q*\mathcal K,\mathcal L)
 &\simeq \Hom_{\mathfrak X_R^3}
   (p_{12}^*\mathcal K\otimes^{\mathbf L}p_{23}^*\mathcal Q,
       p_{13}^*\mathcal L[6-4])\\
 &\simeq \Hom_Z\bigl(\mathcal K,
       Rp_{12*}(p_{13}^*\mathcal L\otimes^{\mathbf L}
                             p_{23}^*\mathcal Q^\vee)[2]\bigr)\\
 &\simeq \Hom_Z(\mathcal K,\mathcal Q^R*\mathcal L).
 \end{aligned}
\]
The last isomorphism exchanges the second and third factors. Denote
the composite by $\alpha_{\mathcal K,\mathcal L}$.

As in \eqref{eq:fm-identities-to-adjunction-maps}, define the maps
\[
 \eta=\alpha_{\mathcal I_1,\mathcal Q}(\id_{\mathcal Q}),\qquad
 \varepsilon=\alpha_{\mathcal Q^R,\mathcal I_1}^{-1}
                  (\id_{\mathcal Q^R}).
\]
Here $\mathcal I_{1}$ is the identity kernel.

As in the convolution adjunction of \cref{prop:fm-kernel-adjunction},
base change and the projection formula make this adjunction compatible
with right convolution. Its unit at $\mathcal K$ and
counit at $\mathcal L$ are therefore $\eta*\id_{\mathcal K}$ and
$\varepsilon*\id_{\mathcal L}$, respectively. The triangle identities
give
\[
 \begin{aligned}
 (\varepsilon*\id_{\mathcal Q})
 \circ(\id_{\mathcal Q}*\eta)&=\id_{\mathcal Q},\\
 (\id_{\mathcal Q^R}*\varepsilon)
 \circ(\eta*\id_{\mathcal Q^R})&=\id_{\mathcal Q^R}.
 \end{aligned}
\]

By \cref{lem:weight-convolution-restriction}, restricting these
identities to the special fibre gives
\[
 \begin{aligned}
 (\varepsilon_0*\id_{\mathcal Q_0})
 \circ(\id_{\mathcal Q_0}*\eta_0)&=\id_{\mathcal Q_0},\\
 (\id_{(\mathcal Q^R)_0}*\varepsilon_0)
 \circ(\eta_0*\id_{(\mathcal Q^R)_0})&=\id_{(\mathcal Q^R)_0}.
 \end{aligned}
\]

By \cref{lem:adjunction-triangle-identities}, $\eta_0$ and
$\varepsilon_0$ induce the unit and counit of the adjunction
\[
 \Phi_{\mathcal Q_0}\dashv\Phi_{(\mathcal Q^R)_0}.
\]
Since $\Phi_{\mathcal Q_0}$ is an equivalence, the natural
transformations induced by $\eta_0$ and $\varepsilon_0$ are
isomorphisms. 
Let
\[
 \mathcal U:=\Cone(\eta),\qquad
 \mathcal V:=\Cone(\varepsilon).
\]
The maps $\eta$ and $\varepsilon$ have perfect source and target, so
$\mathcal U,\mathcal V\in\operatorname{Perf}(Z)$. Exactness of
restriction and of kernel action gives
\[
 \Phi_{\mathcal U_0}=0,\qquad \Phi_{\mathcal V_0}=0.
\]

We now check that a zero special transform has zero kernel, as in
\cref{lem:fm-zero-kernel}. For each closed point $x\in X$, let
$i_x:\mathfrak G_x\hookrightarrow\mathfrak X_0$ be
its residual gerbe. Since $\mathfrak G_x\simeq B\mu_r$ over
$\mathbb C$, choose a weight-one line $\ell_x$ on it. Set
$h=i_x\times\id:\mathfrak G_x\times\mathfrak X_0\to Z_0$,
and let $r_1,r_2$ be the projections of $\mathfrak G_x\times\mathfrak X_0$.
For a perfect biweight $(-1,1)$ kernel $\mathcal W$, we have
\[
 \begin{aligned}
 \Phi_{\mathcal W}(i_{x*}\ell_x)
 &\simeq Rp_{2*}\bigl(Lp_1^*(i_{x*}\ell_x)
                \otimes^{\mathbf L}\mathcal W\bigr)\\
 &\simeq Rp_{2*}\bigl(Rh_*r_1^*\ell_x
                \otimes^{\mathbf L}\mathcal W\bigr)\\
 &\simeq Rp_{2*}Rh_{*}\bigl(r^{*}_{1}\ell_{x}\otimes^{\mathbf L} Lh^{*}\mathcal W\bigr)\\
 &\simeq Rr_{2*}\mathcal H_x,\\
 \mathcal H_x&:=r_1^*\ell_x\otimes^{\mathbf L}Lh^*\mathcal W,
 \qquad\operatorname{wt}(\mathcal H_x)=(0,1).
 \end{aligned}
\]
By \cref{lem:weight-zero-descent} in the first factor,
$Lr_2^*Rr_{2*}\mathcal H_x\simeq\mathcal H_x$. Hence
\[
 \begin{aligned}
 \Phi_{\mathcal W}(i_{x*}\ell_x)=0
 &\Longrightarrow\mathcal H_x=0\\
 &\Longrightarrow Lh^*\mathcal W
 \simeq r_1^*(\ell_x^\vee)\otimes^{\mathbf L}\mathcal H_x=0.
 \end{aligned}
\]
As this holds for every $x$, further restriction to closed points
on an étale chart of $Z_0$ gives zero at every such point.
Local derived Nakayama implies $\mathcal W=0$.
Thus $\mathcal U_0=\mathcal V_0=0$. Applying
\eqref{eq:perfect-nakayama} to $\mathcal U,\mathcal V$ then gives $\mathcal U=\mathcal V=0$.

Thus the unit and counit are isomorphisms:
\[
 \mathcal Q^R*\mathcal Q\simeq\mathcal I_1,
 \qquad\mathcal Q*\mathcal Q^R\simeq\mathcal I_1.
\]

Let $n\geq0$. By \eqref{eq:perfect-operation-pullback},
\eqref{eq:weight-projection-base-change}, and
$(\mathcal I_1)_n\simeq\mathcal I_{1,n}$ from \cref{lem:weight-convolution-restriction}, we have
\[
 \begin{aligned}
 (\mathcal Q_n)^R*\mathcal Q_n
 &\simeq(\mathcal Q^R)_n*\mathcal Q_n
 \simeq(\mathcal Q^R*\mathcal Q)_n\simeq\mathcal I_{1,n},\\
 \mathcal Q_n*(\mathcal Q_n)^R
 &\simeq\mathcal Q_n*(\mathcal Q^R)_n
 \simeq(\mathcal Q*\mathcal Q^R)_n\simeq\mathcal I_{1,n}.
 \end{aligned}
\]

For perfect biweight $(-1,1)$ kernels $\mathcal A,\mathcal B$,
\cref{lem:weight-localization} and
\eqref{eq:weight-generic-convolution-action} give
\[
 \begin{aligned}
 &\Hom_{\operatorname{Perf}(Z)_K}
   (\mathcal Q_K*\mathcal A_K,\mathcal B_K)\\
 &\simeq\Hom_Z(\mathcal Q*\mathcal A,\mathcal B)\otimes_R K\\
 &\overset{\alpha_{\mathcal A,\mathcal B}\otimes1}{\simeq}
   \Hom_Z(\mathcal A,\mathcal Q^R*\mathcal B)\otimes_R K\\
 &\simeq\Hom_{\operatorname{Perf}(Z)_K}
   (\mathcal A_K,(\mathcal Q^R)_K*\mathcal B_K).
 \end{aligned}
\]
These isomorphisms are natural in $\mathcal A_K,\mathcal B_K$.
Thus $(\mathcal Q^R)_K$ is a right adjoint kernel of $\mathcal Q_K$,
and uniqueness of right adjoint kernels gives
\[
 (\mathcal Q^R)_K\simeq(\mathcal Q_K)^R.
\]
So we have
\[
 \begin{aligned}
 (\mathcal Q_K)^R*\mathcal Q_K\simeq(\mathcal Q^R)_K*\mathcal Q_K
 &\simeq(\mathcal Q^R*\mathcal Q)_K\simeq(\mathcal I_1)_K,\\
 \mathcal Q_K*(\mathcal Q_K)^R\simeq\mathcal Q_K*(\mathcal Q^R)_K
 &\simeq(\mathcal Q*\mathcal Q^R)_K\simeq(\mathcal I_1)_K.
 \end{aligned}
\]
The above isomorphisms show that convolution and inverse kernels commute with special and generic restriction.
\end{proof}

\subsection{Spherical objects and the global Cartier obstruction}
\label{sec:cartier-obstruction}

\paragraph{First-order obstructions.}
A weight-one object $Q\in\operatorname{Perf}(\mathfrak X)^{(1)}$
is called relatively $2$-spherical if
\[
 \RHom_{\mathfrak X}(Q,Q)\simeq R\oplus R[-2]
\]
with $\Hom_{\mathfrak X}(Q,Q)=R\cdot\id_Q$. In our setting, such an object is also called a relative $\mathbb{P}^1$-object.
By \cref{lem:weight-duality}, the relative Serre pairing is perfect and is given by
\[
 \Hom_{\mathfrak X}(Q,Q)\otimes_R\Ext^2_{\mathfrak X}(Q,Q)\longrightarrow R,
 \qquad \langle f,u\rangle=\operatorname{Tr}_{Q/R}(u\circ f).
\]
Since $\id_Q$ generates $\Hom_{\mathfrak X}(Q,Q)$ over $R$, pairing with $\id_Q$
gives the isomorphism
\[
 \Ext^2_{\mathfrak X}(Q,Q)\xrightarrow{\sim}R,
 \qquad u\longmapsto\langle\id_Q,u\rangle=\operatorname{Tr}_{Q/R}(u).
\]

Let $\iota_0\colon\mathfrak X_0\hookrightarrow\mathfrak X_1$ be the inclusion
of the central fibre into its first-order thickening.
Put $I=t\OO_{\mathfrak X_1}$. Then $I^2=0$.
Since $\mathfrak X$ is flat over $R$, multiplication by $t$ induces an isomorphism
$\OO_{\mathfrak X_0}\xrightarrow{\sim} I$, given by $\bar a\mapsto ta\bmod t^2$.
For a perfect complex $Q_0$ on $\mathfrak X_0$, the obstruction to lifting
$Q_0$ to $\mathfrak X_1$ is the class
\begin{equation}\label{eq:Q0-first-obstruction}
 \operatorname{ob}_{\mathfrak X}(Q_0)
 \in\Ext^2_{\mathfrak X_0}(Q_0,Q_0\otimes I)
 \simeq\Ext^2_{\mathfrak X_0}(Q_0,Q_0).
\end{equation}
This class vanishes if and only if $Q_0$ admits a perfect first-order lift
\cite[\S1.3 and \S9]{LieblichOlssonTraces}.
Since derived restriction commutes with taking weight components, the weight-one
component of any lift of a weight-one object $Q_0$ is again a lift of $Q_0$.

If $Q_0$ is a vector bundle, we will describe its first-order lifting obstruction
as the connecting morphism in the triangle \eqref{eq:cartier-self-intersection-triangle} below.
On an ordinary smooth scheme its expression is
$(\id\otimes\kappa)\circ\operatorname{At}(Q_0)$, where $\operatorname{At}(Q_0)$
is the Atiyah class of $Q_0$ and $\kappa$ is the Kodaira--Spencer class,
by \cite[Proposition~3.1]{HT}.

\paragraph{The divisor boundary and the obstruction to lifting a bundle.}
Let $i\colon D\hookrightarrow M$ be a representable effective Cartier
divisor cut out by a global parameter $t$, where $M$ is a smooth formal
Deligne--Mumford stack over $\mathbb C[[t]]$ and $D$ is its central fibre.
So, the sheaf $i_*\OO_D$ has the locally free resolution
\[
 0\longrightarrow\OO_M\xrightarrow{\,t\,}\OO_M
 \longrightarrow i_*\OO_D\longrightarrow0.
\]

Write $D_1$ for the first-order thickening of $D$ cut out by $t^2$.

Let $V$ be a vector bundle on $D$. Since $i_*$ is exact, the projection formula gives
\[
 \begin{aligned}
 i_*\mathcal H^{-q}(Li^*i_*V)
 &\simeq\mathcal H^{-q}(Ri_*Li^*i_*V)\\
 &\simeq\mathcal H^{-q}\!\left(
   (i_*\OO_D)\otimes_{\OO_M}^{\mathbf L}i_*V\right)\\
 &=\mathcal{T}\!or^{\OO_M}_q(i_*\OO_D,i_*V).
 \end{aligned}
\]
Put $I=t\OO_M$. The resolution of $i_*\OO_D$ can also be written
$[I\to\OO_M]$ in degrees $-1,0$. Since $t$ acts by zero on $i_*V$, this gives
\[
 \mathcal{T}\!or^{\OO_M}_q(i_*\OO_D,i_*V)\simeq
 \begin{cases}
  i_*V,&q=0,\\
  i_*\bigl(V\otimes_{\OO_D}I/I^2\bigr)\simeq i_*V,&q=1,\\
  0,&q>1.
 \end{cases}
\]
The isomorphism for $q=1$ uses
$\OO_D\xrightarrow{\sim}I/I^2$, $1\mapsto t\bmod t^2$.
Since $i_*$ is exact and fully faithful on sheaves,  we have
$\mathcal H^0(Li^*i_*V)\simeq V$ and
$\mathcal H^{-1}(Li^*i_*V)\simeq V$, with no other cohomology.
Its truncation triangle is therefore
\begin{equation}\label{eq:cartier-self-intersection-triangle}
 V[1]\longrightarrow Li^*i_*V
 \xrightarrow{\epsilon_V}V
 \xrightarrow{o_i(V)}V[2].
\end{equation}
Here $\epsilon_V$ is the counit of pullback--pushforward adjunction.
We define $o_i(V)$ as the last arrow of this triangle.

Let $j\colon D\hookrightarrow D_1$. The quotient
$\OO_M\to\OO_{D_1}=\OO_M/I^2$ induces the comparison
\begin{equation}\label{eq:divisor-first-thickening-comparison}
 Li^*i_*V\xrightarrow{\sim}\tau_{\geq-1}Lj^*j_*V .
\end{equation}
Indeed, it induces the identity on $\mathcal H^0=V$ and on
$\mathcal H^{-1}=V\otimes I/I^2$, since it sends the conormal generator
$t\bmod I^2$ to the same generator for $j$.

Since $j$ is a nilpotent thickening, $D$ and $D_1$ have equivalent small
étale sites. On this common site, $\OO_{D_1}\twoheadrightarrow\OO_D$
has square-zero kernel $I/I^2$. Choose a surjection $P\twoheadrightarrow j_*V$
from a flat $\OO_{D_1}$-module, with kernel $L$. Then $[j^*L\to j^*P]$
in degrees $-1,0$ represents the truncation in
\eqref{eq:divisor-first-thickening-comparison}. Its boundary is the class of
the two-extension
\[
 0\longrightarrow V\otimes I/I^2\longrightarrow j^*L
 \longrightarrow j^*P\longrightarrow V\longrightarrow0,
\]
as in \cite[(9.11.1)]{LieblichOlssonTraces}.
By \cite[Propositions~9.12 and~9.14]{LieblichOlssonTraces}, this class
vanishes if and only if $V$ admits a perfect lift to $D_1$.
Such a lift is locally free in degree zero, since its derived fibre at
each point is that of $V$. Thus $o_i(V)$ in
\eqref{eq:cartier-self-intersection-triangle} is the obstruction to
extending $V$ to a vector bundle on $D_1$.

Let $W$ be another vector bundle on $D$. Choose an affine étale atlas of $D$ trivializing $V,W$.
On $D_1$, choose lifts $\widetilde g_{ab}$ of the transition
matrices of $V$.
On a triple overlap write
\[
 \widetilde g_{ab}\widetilde g_{bc}\widetilde g_{ac}^{-1}=1+t a_{abc}.
\]
By \cite[\href{https://stacks.math.columbia.edu/tag/0CK0}{proof of Tag 0CK0}]{StacksProject} and the argument of
\cite[Proposition~2.6]{ArinkinCaldararu} applied on the common étale site of $D$ and $D_1$,
the \v{C}ech cocycle $\{a_{abc}\}$ represents $o_i(V)$ in
\eqref{eq:cartier-self-intersection-triangle} up to sign.
On the same overlap, write $a=a_{abc}$ for $V$ and $b=b_{abc}$ for $W$.
The transition matrices for $V\otimes W$ are tensor products, and those
for $V^\vee$ are inverse transposes. Since $t^2=0$,  we get
\[
 \begin{aligned}
 (1+ta)\otimes(1+tb)
    &=1+t(a\otimes\id_W+\id_V\otimes b),\\
 \bigl((1+ta)^{-1}\bigr)^{\mathsf T}
    &=1-ta^{\mathsf T}.
 \end{aligned}
\]
Passing to cohomology gives
\begin{equation}\label{eq:bundle-obstruction-tensor-dual}
 \begin{split}
 o_i(V\otimes W)&=o_i(V)\otimes\id_W+
                   \id_V\otimes o_i(W),\\
 o_i(V^\vee)&=-o_i(V)^\vee.
 \end{split}
\end{equation}
For an external product over the same parameter $t$, pull back the two
cocycles along the respective projections and apply the tensor product formula.

\begin{lemma}[Cartier duality]\label{lem:cartier-duality}
Let $M$ be a smooth noetherian formal Deligne--Mumford stack over
$R=\mathbb C[[t]]$, and let $i:D\hookrightarrow M$ be its central
fibre. The right adjoint $i^!$ of $Ri_*$ sends perfect complexes to
perfect complexes, and the parameter $t$ determines a functorial
isomorphism
\[
 i^!B\simeq Li^*B[-1]
 \qquad\bigl(B\in\operatorname{Perf}(M)\bigr).
\]
\end{lemma}

For schemes, this is \cite[\href{https://stacks.math.columbia.edu/tag/0AA4}{Lemma~48.14.2, Tag 0AA4}]{StacksProject},
with the normal line trivialized by the global equation $t$.
The same construction applies on formal affine étale charts:
for $U=\Spf\Lambda$, $\Lambda_0=\Lambda/(t)$ and
$U_0=\Spec\Lambda_0$, it gives
\begin{equation}\label{eq:cartier-local-right-adjoint}
 (i^!B)|_{U_0}
 \simeq R\operatorname{Hom}_\Lambda(\Lambda_0,B|_U)
 \simeq\bigl(\Lambda_0\otimes_\Lambda^{\mathbf L}B|_U\bigr)[-1].
\end{equation}
The second isomorphism uses the resolution
$[\Lambda\xrightarrow{t}\Lambda]$ of $\Lambda_0$ and is compatible with étale
pullback, so these isomorphisms can glue on $M$.

\subsection{The Huybrechts--Thomas kernel}
\label{sec:gerbe-HT-kernels}

For a perfect complex $Q$ on $\mathfrak X$, the notation
\[
 Q^\vee:=\mathbf R\mathcal Hom_{\OO_{\mathfrak X}}
          (Q,\OO_{\mathfrak X})
\]
denotes its derived sheaf dual, with the analogous notation on
$\mathfrak X_0$.

Let $Q_0$ be a weight-one $2$-spherical vector bundle on $\mathfrak X_0$. 
We first describe the special-fibre twist kernel. Put
$A=Q_0^\vee\boxtimes Q_0$ and let
$\mathcal I_{1,0}$ denote the weight-one identity kernel on
$\mathfrak X_0\times\mathfrak X_0$.
Represent the degree-two generator by $h:Q_0[-2]\to Q_0$, and write
$h^\vee:Q_0^\vee[-2]\to Q_0^\vee$ for its shifted dual. Set
\[
 H=h^\vee\boxtimes\id-\id\boxtimes h:A[-2]\longrightarrow A,
 \qquad \mathcal C_h=\Cone(H).
\]
Then we will show in \cref{prop:gerbe-HT} that the evaluation kernel map $\operatorname{ev}_0:A\to \mathcal I_{1,0}$ has a unique
extension $\overline{\operatorname{ev}}_0:\mathcal C_h\to \mathcal I_{1,0}$ along
the cone map $\iota:A\to\mathcal C_h$, i.e.
$\overline{\operatorname{ev}}_0\circ\iota=\operatorname{ev}_0$.
 The weight-one version of the
Huybrechts--Thomas $\mathbb P^1$-twist kernel and its functor are
\[
 \mathcal P_{Q_0}:=
 \Cone\!\left(\mathcal C_h
   \xrightarrow{\overline{\operatorname{ev}}_0}\mathcal I_{1,0}\right),
 \qquad P_{Q_0}:=\Phi_{\mathcal P_{Q_0}},
\]
as in \cite[Lemma~2.1 and Definitions~2.2--2.3]{HT}.
For part (iii), take $h=\operatorname{ob}_{\mathfrak X}(Q_0)\ne0$.
We use \emph{relative Huybrechts--Thomas kernel} for
$\mathcal L_{Q_0}$ on $\mathfrak X\times_R\mathfrak X$, constructed
in \eqref{eq:HT-relative-kernel}; part (iii) identifies its special
restriction with $\mathcal P_{Q_0}$.

Part~(iii) of the following proposition is a key step in the proof of
Theorem~\ref{thm:picard-main}. In the setting of $\mu_r$-gerbes, it plays
a role analogous to that of Huybrechts' deformation theorem in
Section~\ref{sec:proof-conjugacy}. Most of the subsequent results have
counterparts in that section, and the rest of the proof follows the same strategy.

\begin{proposition}[Weight-one Huybrechts--Thomas kernel]
\label{prop:gerbe-HT}
Let $X$ be a K3 surface, let $\cX\to\Spf R$ be a smooth formal
deformation of $X$, and let $\mathfrak X\to\cX$ be a smooth $\mu_r$-gerbe.
Put
\[
  \mathcal D_R:=\operatorname{Perf}(\mathfrak X)^{(1)}.
\]
The Fourier--Mukai endofunctors used below are represented by kernels of
biweight $(-1,1)$ on $\mathfrak X\times_R\mathfrak X$.  More precisely:
\begin{enumerate}[label=\textup{(\roman*)}]
\item the identity kernel is the $(-1,1)$-summand $\mathcal I_1$ of the
  diagonal kernel $\Delta_*\OO_{\mathfrak X}$;
\item if $Q$ is a weight-one $2$-spherical relative object, the evaluation
  cone
  \[
    \Cone\bigl(Q^\vee\boxtimes Q\longrightarrow\mathcal I_1\bigr)
  \]
  is the relative spherical-twist kernel on $\mathcal D_R$;
\item assume that $X$ is projective and choose a weight-one line bundle
  $W$ on $\mathfrak X_0$. Let $Q_0$ be a weight-one vector bundle on
  $\mathfrak X_0$ which is a $\mathbb P^1$-object.
  For the gerbe projection $\pi_0:\mathfrak X_0\to X$, define
  \[
    \begin{aligned}
      \Psi_W:\operatorname{Perf}(X)
        &\longrightarrow\operatorname{Perf}(\mathfrak X_0)^{(1)},
        &G&\longmapsto\pi_0^*G\otimes W,\\
      S&:=R\pi_{0*}(Q_0\otimes W^\vee).
    \end{aligned}
  \]
  Assume that the obstruction to extending $Q_0$ to the first-order thickening
  $\mathfrak X_1=\mathfrak X\times_R R/(t^2)$ is nonzero:
  \[
    0\ne\operatorname{ob}_{\mathfrak X}(Q_0)
    \in\Ext^2_{\mathfrak X_0}(Q_0,Q_0),
  \]
  where the class is defined in \eqref{eq:Q0-first-obstruction}.
  Then $\Psi_W$ is an equivalence and $S$ is a $\mathbb P^1$-object.
  The Huybrechts--Thomas construction gives a kernel
  $\mathcal L_{Q_0}\in\operatorname{Perf}(\mathfrak X\times_R\mathfrak X)^{(-1,1)}$
  with special transform
  \[
    \Phi_{(\mathcal L_{Q_0})_0}
    \simeq P_{Q_0}
    \simeq \Psi_W\circ P_S\circ\Psi_W^{-1}
    \simeq T_{Q_0}^2,
  \]
  where $P_S$ is the $\mathbb P^1$-twist on $X$.
  The categorical generic transform of $\mathcal L_{Q_0}$ is the identity.
\end{enumerate}
The kernel constructions carry their natural étale descent data and
commute with derived restriction to the infinitesimal thickenings, the
special fibre, and the categorical generic fibre.  A kernel in (ii) or (iii) whose special functor
is an equivalence has a relative adjoint inverse.
\end{proposition}

\begin{proof}
Write
\[
  Z:=\mathfrak X\times_R\mathfrak X,
  \qquad p_1,p_2\colon Z\longrightarrow\mathfrak X.
\]

\medskip
\noindent\textup{(i)}\quad
Assertion (i) follows from \cref{lem:diagonal-character-kernels} with $i=1$.

\medskip
\noindent\textup{(ii)}\quad
Since $Q$ has weight one, its dual has weight $-1$, so
\[
  Q^\vee\boxtimes Q
  =p_1^*Q^\vee\otimes p_2^*Q
\]
has biweight $(-1,1)$. By the adjunction $L\Delta^*\dashv\Delta_*$, the evaluation
\[
 L\Delta^*(Q^\vee\boxtimes Q)\simeq Q^\vee\otimes Q
 \xrightarrow{\operatorname{ev}_Q}\OO_{\mathfrak X}
\]
corresponds to a kernel map
$Q^\vee\boxtimes Q\to\Delta_*\OO_{\mathfrak X}$.
Its unique factorization through the $(-1,1)$ summand is
\[
 Q^\vee\boxtimes Q\xrightarrow{\operatorname{ev}_{Q,\Delta}}
 \mathcal I_1\hookrightarrow\Delta_*\OO_{\mathfrak X}.
\]

For $M\in\mathcal D_R$, set
$C_M=Q^\vee\otimes^LM$ and let $a:\mathfrak X\to\Spf R$.
Write $a=f\pi$, where $\pi:\mathfrak X\to\cX$ and
$f:\cX\to\Spf R$. Since the weight of $C_{M}$ is zero, we have
\[
 \overline{C_M}:=R\pi_*C_M,\qquad C_M\simeq\pi^*\overline{C_M}.
\]
Factor the second projection as
\[
 \mathfrak X\times_R\mathfrak X
 \xrightarrow{\ q=\pi\times\id\ }\cX\times_R\mathfrak X
 \xrightarrow{\ \bar p_2\ }\mathfrak X,
 \qquad p_2=\bar p_2q,
\]
and let $\bar p_1:\cX\times_R\mathfrak X\to\cX$ be the first
projection. Since $q$ is a $\mu_r$-gerbe, and $\bar p_1^*\overline{C_M}$ is weight zero,
the following isomorphisms are natural:
\[
 \begin{aligned}
 \pi p_1&=\bar p_1q,\qquad
 p_1^*C_M\simeq q^*\bar p_1^*\overline{C_M},\\
 Rq_*p_1^*C_M
 &\simeq Rq_*q^*\bar p_1^*\overline{C_M}
 \simeq\bar p_1^*\overline{C_M}.
 \end{aligned}
\]
Considering the  cartesian square
\[
 \begin{array}{ccc}
 \cX\times_R\mathfrak X&\xrightarrow{\ \bar p_1\ }&\cX\\
 {\scriptstyle\bar p_2}\downarrow&&\downarrow{\scriptstyle f}\\
 \mathfrak X&\xrightarrow{\ a\ }&\Spf R
 \end{array}
\]
Since $a$ is flat, flat base change and the isomorphisms above yield
\[
 \begin{aligned}
 Rp_{2*}p_1^*C_M
 &\simeq R\bar p_{2*}Rq_*p_1^*C_M\\
 &\simeq R\bar p_{2*}\bar p_1^*\overline{C_M}\\
 &\simeq a^*Rf_*\overline{C_M}
 =a^*Rf_*R\pi_*C_M\\
 &\simeq a^*Ra_*C_M
 =a^*R\Gamma(\mathfrak X,C_M).
 \end{aligned}
\]

Since $Q$ is perfect, the projection formula yields
\[
\begin{aligned}
 \Phi_{Q^\vee\boxtimes Q}(M)
 &=Rp_{2*}(p_1^*C_M\otimes^Lp_2^*Q)\\
 &\simeq Rp_{2*}p_1^*C_M\otimes^LQ\\
 &\simeq a^*R\Gamma(\mathfrak X,C_M)\otimes^LQ
 =\RHom_{\mathfrak X}(Q,M)\otimes_R^LQ.
\end{aligned}
\]
Under this natural identification, the kernel map
$\operatorname{ev}_{Q,\Delta}$ induces evaluation, as in
\cref{ex:fm-spherical-kernel}. Hence
\[
 \begin{aligned}
 \Phi_{\Cone(\operatorname{ev}_{Q,\Delta})}(M)
 &\simeq\Cone\!\left(
 \RHom_{\mathfrak X}(Q,M)\otimes_R^{\mathbf L}Q
 \xrightarrow{\operatorname{ev}_M}M\right)\\
 &=T_Q(M).
 \end{aligned}
\]

\medskip
\noindent\textup{(iii)}\quad
Let $Q_0$ be a weight-one vector bundle on $\mathfrak X_0$
which is a $\mathbb P^1$-object, and put
\[
 Z_0:=\mathfrak X_0\times_k\mathfrak X_0,
 \qquad j_0\colon Z_0\hookrightarrow Z,
 \qquad A:=Q_0^\vee\boxtimes Q_0.
\]
$Z_0$ is the Cartier divisor when $t=0$.
Write $\mathcal I_1$ for the relative weight-one identity kernel and
$\mathcal I_{1,0}$ for the identity kernel on $Z_0$.
The construction in (ii), applied to $Q_0$ and $\Delta_0$ on the
special fibre, gives
\[
 \operatorname{ev}_0:=\operatorname{ev}_{Q_0,\Delta_0}
 \colon A\longrightarrow\mathcal I_{1,0}.
\]
Define $\xi$ to be the morphism corresponding to $\operatorname{ev}_0$
under the isomorphism
\begin{equation}\label{eq:HT-adjoint-trace}
 \begin{split}
 \Hom_{Z}(j_{0*}A[-1],\mathcal I_1)
 &\simeq\Hom_{Z_0}(A[-1],j_0^!\mathcal I_1)\\
 &\overset{\text{\cref{lem:cartier-duality}}}{\simeq}
   \Hom_{Z_0}(A[-1],Lj_0^*\mathcal I_1[-1])\\
 &\overset{\text{\cref{lem:weight-convolution-restriction}}}{\simeq}
   \Hom_{Z_0}(A,\mathcal I_{1,0}).
 \end{split}
\end{equation}
We set
\begin{equation}\label{eq:HT-relative-kernel}
 \mathcal L_{Q_0}:=
 \Cone\bigl(j_{0*}A[-1]\xrightarrow{\xi}\mathcal I_1\bigr).
\end{equation}
Both $j_{0*}A$ and $\mathcal I_1$ are perfect of biweight
$(-1,1)$, and so is $\mathcal L_{Q_0}$.

Let $h:=o_{i_0}(Q_0)\ne0$, where
$i_0\colon\mathfrak X_0\hookrightarrow\mathfrak X$.
By \eqref{eq:bundle-obstruction-tensor-dual}, we have
\[
 o_{j_0}(A)=\id\boxtimes h-h^\vee\boxtimes\id.
\]
Shifting \eqref{eq:cartier-self-intersection-triangle} for $A$ by
$[-1]$ and rotating backwards gives
\begin{equation}\label{eq:HT-inner-cone-global}
 A[-2]\xrightarrow{H}A\xrightarrow{\iota}
 C:=Lj_0^*j_{0*}A[-1]\longrightarrow A[-1],
 \qquad
 H=h^\vee\boxtimes\id-\id\boxtimes h.
\end{equation}
Here $H=-o_{j_0}(A)[-2]$.

\textbf{Step 1.} We show that $\bar\xi:=Lj_0^*\xi\colon C\to\mathcal I_{1,0}$
satisfies $\bar\xi\circ\iota=\operatorname{ev}_0$.
Writing $\eta_A$ for the unit of the adjunction $j_{0*}\dashv j_0^!$ at $A$, put
\[
 u_A:=\bigl(A\xrightarrow{\eta_A}j_0^!j_{0*}A
                  \xrightarrow{\sim}C\bigr).
\]
We first prove $u_A=\iota$. Since $A$ is a vector bundle on $Z_0$ with biweight $(-1,1)$, we can choose
an affine formal étale chart $u:U=\Spf\Lambda\to Z$ such that $A|_{U_0}=\Lambda_0^{\oplus m}$.
Here $\Lambda_0=\Lambda/(t)$
and $U_0=U\times_Z Z_0=\Spec\Lambda_0$.
Use the free resolution
\[
 K^\bullet=[\Lambda\xrightarrow{t}\Lambda]
 \longrightarrow\Lambda_0,
 \qquad K^\bullet\text{ in degrees }-1,0.
\]
Locally, $j_{0*}A$ corresponds to $\Lambda_0^{\oplus m}$ viewed as a $\Lambda$-module.
By \eqref{eq:cartier-local-right-adjoint}, using the free resolution
$K^\bullet$ and $t\Lambda_0^{\oplus m}=0$, we obtain the local models
\[
 \begin{aligned}
 C|_{U_0}
 &\simeq\bigl(\Lambda_0\otimes_\Lambda
                    (K^\bullet)^{\oplus m}\bigr)[-1]
   =[\Lambda_0^{\oplus m}\xrightarrow{0}\Lambda_0^{\oplus m}],\\
 (j_0^!j_{0*}A)|_{U_0}
 &\simeq\operatorname{Hom}_\Lambda^\bullet(K^\bullet,\Lambda_0^{\oplus m})
   =[\Lambda_0^{\oplus m}\xrightarrow{0}\Lambda_0^{\oplus m}],
 \end{aligned}
\]
both in degrees $0,1$. In each degree, the map
$(j_0^!j_{0*}A)|_{U_0}\to C|_{U_0}$ is
\[
 \operatorname{Hom}_\Lambda(\Lambda,\Lambda_0^{\oplus m})
 \longrightarrow \Lambda_0^{\oplus m},\qquad f\longmapsto f(1).
\]
In degree zero, $\iota$ is $n\mapsto n$, and the unit is
\[
 \begin{aligned}
 \Lambda_0^{\oplus m}
 &\longrightarrow\operatorname{Hom}_\Lambda(\Lambda,\Lambda_0^{\oplus m})
   \xrightarrow{\sim}\Lambda_0^{\oplus m},\\
 n&\longmapsto(\lambda\mapsto\lambda n)\longmapsto n.
 \end{aligned}
\]
Thus
\[
 \mathcal H^0(A)=A\simeq\mathcal H^0(C),\qquad
 \mathcal H^0(u_A)=\mathcal H^0(\iota)=\id_A.
\]
Since $A$ is a sheaf, $\Hom_{Z_0}(A,A[-2])=\Hom_{Z_0}(A,A[-1])=0$.
Applying $\Hom_{Z_0}(A,-)$ to \eqref{eq:HT-inner-cone-global} therefore gives an isomorphism
\[
 \Hom_{Z_0}(A,A)\xrightarrow[\sim]{\iota\circ(-)}\Hom_{Z_0}(A,C).
\]
Its inverse is $\mathcal H^0$ under the identification above, so
$\mathcal H^0(u_A)=\mathcal H^0(\iota)$ gives $u_A=\iota$.
By naturality of Cartier duality, the adjunction isomorphism
\eqref{eq:HT-adjoint-trace} sends $f$ to $Lj_0^*f\circ u_A$
under the identification $Lj_0^*\mathcal I_1\simeq\mathcal I_{1,0}$.
Since $u_A=\iota$ and $\xi$ corresponds to $\operatorname{ev}_0$, we obtain
\begin{equation}\label{eq:HT-outer-trace-global}
 \bar\xi\circ\iota=\operatorname{ev}_0\colon A\to\mathcal I_{1,0}.
\end{equation}

\textbf{Step 2.} We show that $\bar\xi$ is the unique morphism from $C$ to $\mathcal I_{1,0}$ lifting $\operatorname{ev}_0$. 
Applying $\Hom_{Z_0}(-,\mathcal I_{1,0})$ to
\eqref{eq:HT-inner-cone-global} gives
\[
 \Ext^1_{Z_0}(A,\mathcal I_{1,0})\longrightarrow\Hom_{Z_0}(C,\mathcal I_{1,0})
 \xrightarrow{(-)\circ \iota}\Hom_{Z_0}(A,\mathcal I_{1,0})
 \xrightarrow{(-)\circ H}\Ext^2_{Z_0}(A,\mathcal I_{1,0}).
\]
Meanwhile, we have
\[
\begin{aligned}
 \RHom_{Z_0}(A,\mathcal I_{1,0})
 &\simeq\RHom_{Z_0}(A,\Delta_{0*}\OO_{\mathfrak X_0})\\
 &\simeq\RHom_{\mathfrak X_0}(L\Delta_0^*A,\OO_{\mathfrak X_0})\\
 &=R\Gamma(\mathfrak X_0,(Q_0^\vee\otimes Q_0)^\vee)
 \simeq\RHom_{\mathfrak X_0}(Q_0,Q_0).
\end{aligned}
\]
Then $\Ext^1_{Z_0}(A,\mathcal I_{1,0})=\Ext^1_{\mathfrak X_0}(Q_0,Q_0)=0$.
Thus $\bar\xi$ is the unique lift of $\operatorname{ev}_0$.
Since $h=o_{i_0}(Q_0)\ne0$ and $\Ext^2(Q_0,Q_0)$ is one-dimensional,
$h$ is a generator. Hence the arrow $H$ in \eqref{eq:HT-inner-cone-global}
is the arrow defining $\mathcal C_h$ in the $\mathbb P^1$-twist kernel.
The identification $C\simeq\mathcal C_h$ carries $\iota$ to the cone map
$A\to\mathcal C_h$, so uniqueness gives $\bar\xi=\overline{\operatorname{ev}}_0$
under this identification. Therefore
\[
 \mathcal P_{Q_0}=
 \Cone\!\left(
  \Cone\!\left(A[-2]\xrightarrow{H}A\right)
  \xrightarrow{\bar\xi}\mathcal I_{1,0}
 \right)\simeq  Lj_0^*\mathcal L_{Q_0}
 \]

\textbf{Step 3.} We prove that $Lj_0^*\mathcal L_{Q_0}$ is the kernel of $T^2_{Q_0}$ and $(\mathcal L_{Q_0})_K\cong (\mathcal I_1)_K$.

\Cref{lem:weight-zero-descent} gives the inverse
\[
 \Psi_W^{-1}(M)=R\pi_{0*}(M\otimes W^\vee),
 \qquad S=\Psi_W^{-1}(Q_0).
\]
Put $h_S=\Psi_W^{-1}(h):S[-2]\to S$. Then
\[
 \Ext^\bullet_X(S,S)\simeq
 \Ext^\bullet_{\mathfrak X_0}(Q_0,Q_0)\simeq\mathbb C[h_S]/(h_S^2),
 \qquad S\otimes\omega_X\simeq S.
\]
Thus $S$ is a $\mathbb P^1$-object on $X$.

On kernels, we define an equivalence and its inverse like $\Psi_W$ as:
\[
 \begin{aligned}
 \Theta:\operatorname{Perf}(X\times X)
 &\xrightarrow{\ \sim\ }\operatorname{Perf}(Z_0)^{(-1,1)},\\
 \Theta(\mathcal K)&=(\pi_0\times\pi_0)^*\mathcal K
                 \otimes(W^\vee\boxtimes W),\\
 \Theta^{-1}(\mathcal B)&=R(\pi_0\times\pi_0)_*
                 \bigl(\mathcal B\otimes(W\boxtimes W^\vee)\bigr).
 \end{aligned}
\]
In particular,
\[
 \begin{aligned}
 \Theta(S^\vee\boxtimes S)
 &\simeq(\pi_0^*S^\vee\otimes W^\vee)
       \boxtimes(\pi_0^*S\otimes W)\\
 &\simeq Q_0^\vee\boxtimes Q_0=A.
 \end{aligned}
\]
By
\eqref{eq:diagonal-weight-decomposition}, after tensoring
$\Delta_{0*}\OO_{\mathfrak X_0}$ with $W\boxtimes W^\vee$, its weight-zero
summand comes from $\mathcal I_{1,0}$. Writing $\Delta_X$ for the
diagonal map of $X$, we have
\[
 \begin{aligned}
 \Theta^{-1}(\mathcal I_{1,0})
 &\simeq R(\pi_0\times\pi_0)_*
       \bigl(\Delta_{0*}\OO_{\mathfrak X_0}\otimes(W\boxtimes W^\vee)\bigr)\\
 &\simeq \Delta_{X*}R\pi_{0*}\bigl(\Delta_0^*(W\boxtimes W^\vee)\bigr)
 \simeq \Delta_{X*}\OO_X .
 \end{aligned}
\]
Here we used $(\pi_0\times\pi_0)\circ\Delta_0=\Delta_X\circ\pi_0$,
the projection formula, and $\Delta_0^*(W\boxtimes W^\vee)\simeq\OO_{\mathfrak X_0}$.

Let $\operatorname{ev}_{S,\Delta}$ be the morphism corresponding to
$\operatorname{ev}_S$ under the adjunction $L\Delta_X^*\dashv\Delta_{X*}$.
On an étale chart of $\mathfrak X_0$, choose a frame $w$
of $W$ with dual frame $w^\vee$. For local sections $\lambda$ of
$S^\vee$ and $v$ of $S$,
the evaluation defining $\operatorname{ev}_0$ gives
\[
 \operatorname{ev}_{Q_0}\bigl(
   (\pi_0^*\lambda\otimes w^\vee)\otimes(\pi_0^*v\otimes w)
 \bigr)
 =\pi_0^*(\lambda(v))\,w^\vee(w)
 =\pi_0^*(\operatorname{ev}_S(\lambda\otimes v)).
\]
So $\Theta(\operatorname{ev}_{S,\Delta})=\operatorname{ev}_0$.
Since $h=\pi_0^*h_S\otimes\id_W$, taking the shifted dual gives
$h^\vee=\pi_0^*(h_S^\vee)\otimes\id_{W^\vee}$. Therefore
\[
 \begin{aligned}
 \Theta(h_S^\vee\boxtimes\id_S)
   &=(\pi_0\times\pi_0)^*(h_S^\vee\boxtimes\id_S)
     \otimes\id_{W^\vee\boxtimes W}\\
   &=(\pi_0^*h_S^\vee\boxtimes\id_{\pi_0^*S})
     \otimes(\id_{W^\vee}\boxtimes\id_W)\\
   &=(\pi_0^*h_S^\vee\otimes\id_{W^\vee})
     \boxtimes(\id_{\pi_0^*S}\otimes\id_W)\\
   &=(\pi_0^*h_S^\vee\otimes\id_{W^\vee})\boxtimes\id_{Q_0}
    =h^\vee\boxtimes\id_{Q_0},\\[3pt]
  \end{aligned}
\]
Same calculation gives
\[
\begin{aligned}
 \Theta(\id_{S^\vee}\boxtimes h_S)
   &=\id_{Q_0^\vee}\boxtimes(\pi_0^*h_S\otimes\id_W)
    =\id_{Q_0^\vee}\boxtimes h.
 \end{aligned}
\]
Then we have
$\Theta(h_S^\vee\boxtimes\id_S-\id_{S^\vee}\boxtimes h_S)=H$.
Let $\overline{\operatorname{ev}}_{S,\Delta}$ be the evaluation lift
defining the Huybrechts--Thomas kernel $\mathcal P_S$ on $X\times X$.
Since $\Theta(\operatorname{ev}_{S,\Delta})=\operatorname{ev}_0$ and
$\Theta$ is an exact equivalence, uniqueness of the lift gives
\[
 \Theta(\overline{\operatorname{ev}}_{S,\Delta})
 =\overline{\operatorname{ev}}_0.
\]
Taking cones gives
$\Theta(\mathcal P_S)\simeq\mathcal P_{Q_0}$.

Write $p_{i,0}:Z_0\to\mathfrak X_0$ and
$\operatorname{pr}_i:X\times X\to X$ for the projections, and let
$\widetilde p_2:X\times\mathfrak X_0\to\mathfrak X_0$ be the second
projection. For $\mathcal K\in\operatorname{Perf}(X\times X)$ and
$G\in\operatorname{Perf}(X)$, we have
\[
 \begin{aligned}
 &\Phi_{\Theta(\mathcal K)}(\Psi_W(G))\\
 &\quad\simeq Rp_{2,0*}\bigl(
 p_{1,0}^*(\pi_0^*G\otimes W)
 \otimes^{\mathbf L}(\pi_0\times\pi_0)^*\mathcal K
 \otimes(W^\vee\boxtimes W)\bigr)\\
 &\quad\simeq Rp_{2,0*}\bigl(
 p_{1,0}^*\pi_0^*G\otimes^{\mathbf L}(\pi_0\times\pi_0)^*\mathcal K
 \otimes p_{2,0}^*W\bigr)\\
 &\quad\simeq W\otimes^{\mathbf L}Rp_{2,0*}(\pi_0\times\pi_0)^*
       (\operatorname{pr}_1^*G\otimes^{\mathbf L}\mathcal K)\\
 &\quad\simeq W\otimes^{\mathbf L}R\widetilde p_{2*}
 R(\pi_0\times\id)_*
 \bigl((\pi_0\times\id)^*(\id\times\pi_0)^*
       (\operatorname{pr}_1^*G\otimes^{\mathbf L}\mathcal K)\bigr)\\
 &\quad\simeq W\otimes^{\mathbf L}R\widetilde p_{2*}(\id\times\pi_0)^*
       (\operatorname{pr}_1^*G\otimes^{\mathbf L}\mathcal K)\\
 &\quad\simeq W\otimes^{\mathbf L}\pi_0^*R\operatorname{pr}_{2*}
       (\operatorname{pr}_1^*G\otimes^{\mathbf L}\mathcal K)
 \simeq \Psi_W(\Phi_{\mathcal K}(G)).
 \end{aligned}
\]
By \cite[Proposition~2.9]{HT} and the isomorphism above, we have
\[
 \Phi_{Lj_0^*\mathcal L_{Q_0}}
 \simeq \Phi_{\mathcal P_{Q_0}}
 \simeq \Psi_W P_S\Psi_W^{-1}
 \simeq \Psi_W T_S^2\Psi_W^{-1}
 \simeq T_{Q_0}^{\,2}.
\]

Finally, $j_{0*}A[-1]$ is killed by $t$, so its categorical generic
restriction is zero.  Thus
\[
 (\mathcal L_{Q_0})_K\simeq(\mathcal I_1)_K,
\]
and the generic functor is the identity.  This proves (iii).

\medskip
\noindent\emph{Compatibility with base change and inverse kernels.}
For each $n\ge0$ and each relative perfect complex $Q$, put $Q_n=Li_n^*Q$.
By \eqref{eq:perfect-operation-pullback}, we have:
\[
 Lj_n^*(Q^\vee\boxtimes Q)
 \simeq p_{1,n}^*(Q_n^\vee)\otimes^Lp_{2,n}^*Q_n.
\]
By \cref{lem:weight-convolution-restriction},
$Lj_n^*\mathcal I_1\simeq\mathcal I_{1,n}$.
Consequently
\[
 Lj_n^*\Cone(Q^\vee\boxtimes Q\to\mathcal I_1)
 \simeq\Cone(Q_n^\vee\boxtimes Q_n\to\mathcal I_{1,n}).
\]
Applying \eqref{eq:weight-projection-base-change}, we get
$(\mathcal A*\mathcal B)_n=\mathcal A_n*\mathcal B_n$.

Derived restriction preserves the defining cone in (iii).
Compatibility with categorical generic restriction follows from
\cref{lem:weight-localization,lem:weight-generic-kernel-restriction}, and the existence of relative inverse
kernels and their compatibility with restriction follow from
\cref{lem:weight-adjoint}.
\end{proof}

\subsection{Construction of the twisted formal family}
\label{sec:twisted-family-construction}

We now construct a smooth proper formal deformation $\cX\to\Spf R$ of the
K3 surface $X$, together with a $\mu_r$-gerbe $\mathfrak X\to\cX$,
where $r=\rk(E_\delta)$. In this family, $T_{E_\delta}$
extends to a relative spherical twist, and each $T_{E_\rho}^{\,2}$
with $\rho\ne\delta$ extends to a relative autoequivalence whose
categorical generic restriction is the identity.

\paragraph{Lifting gerbes and the root convention.}
We work on the étale site of $X$, with $r$ invertible on $X$.
A right $G$-torsor on $U$ is a sheaf with a right $G_U$-action which
becomes $G_U$, acting on itself by right multiplication, after an étale
cover of $U$.

\begin{definition}
\label{def:frame-torsors}
Let $E$ be a rank-$r$ vector bundle on $X$. Its \emph{frame torsor}
is the sheaf
\[
 \begin{aligned}
 \operatorname{Fr}(E)&:=
 \underline{\operatorname{Isom}}_{\OO_X}(\OO_X^{\oplus r},E),\\
 \operatorname{Fr}(E)(U)&=
 \operatorname{Isom}_{\OO_U}(\OO_U^{\oplus r},u^*E)
 \qquad(u:U\to X),
 \end{aligned}
\]
with restriction given by pullback. A section
$h:\OO_U^{\oplus r}\xrightarrow{\sim}u^*E$ is called a \emph{frame}.
The action $h\cdot g=h\circ g$ makes $\operatorname{Fr}(E)$ a right
$\operatorname{GL}_r$-torsor.
The \emph{projective-frame torsor} is the quotient sheaf
\[
 \operatorname{PFr}(E):=\operatorname{Fr}(E)/\mathbb G_m,
\]
where $\mathbb G_m$ acts by scalar matrices. The quotient identifies
frames differing by a common invertible scalar and is a right
$\operatorname{PGL}_r$-torsor, with
$\operatorname{PGL}_r=\operatorname{GL}_r/\mathbb G_m$.
\end{definition}

We write $\mathbb P(E)$ for the associated projective-space bundle:
\[
 \mathbb P(E)
 \simeq\operatorname{PFr}(E)\times^{\operatorname{PGL}_r}\mathbb P^{r-1}.
\]
Here $\times^{\operatorname{PGL}_r}$ denotes the sheaf quotient of
$\operatorname{PFr}(E)\times\mathbb P^{r-1}$ by the action
\[
 (q,z)\cdot g=(qg,g^{-1}z),\qquad g\in\operatorname{PGL}_r.
\]
On a trivializing neighbourhood $U$, this quotient is
$U\times\mathbb P^{r-1}$, via $[(u,g),z]\mapsto(u,gz)$.
Thus $\operatorname{PFr}(E)$ and $\mathbb P(E)$ have fibres
$\operatorname{PGL}_r$ and $\mathbb P^{r-1}$, respectively.
We use the central extensions
\[
\begin{aligned}
1&\longrightarrow\mathbb G_m\longrightarrow\operatorname{GL}_r
 \longrightarrow\operatorname{PGL}_r\longrightarrow1,\\
1&\longrightarrow\mu_r\longrightarrow\operatorname{SL}_r
 \longrightarrow\operatorname{PGL}_r\longrightarrow1.
\end{aligned}
\]
Their first maps are the scalar embeddings
\[
 \lambda\longmapsto\lambda I_r,\qquad
 \zeta\longmapsto\zeta I_r,\qquad
 \mu_r(U)=\{\zeta\in\Gamma(U,\OO_U)^\times:\zeta^r=1\}.
\]

For a $\operatorname{PGL}_r$-torsor $\mathcal P$, the
\emph{gerbe of $\operatorname{SL}_r$-lifts} is the stack
$\mathfrak G_{\mathcal P}\to X$ whose groupoid over $U\to X$ has objects
\[
 (Q,\alpha),\qquad Q\text{ a right }\operatorname{SL}_{r,U}\text{-torsor},
 \qquad \alpha:Q_{\operatorname{PGL}}\xrightarrow{\sim}\mathcal P|_U.
\]
Here $Q_{\operatorname{PGL}}$ is a $\operatorname{PGL}_r$-torsor defined as the quotient sheaf
\[
 Q_{\operatorname{PGL}}
 :=(Q\times_U\operatorname{PGL}_{r,U})/\operatorname{SL}_{r,U},\qquad
 (q,h)\cdot g=(qg,\bar g^{-1}h),
\]
with $\bar g$ the image of $g$ in $\operatorname{PGL}_r$.
A morphism $(Q,\alpha)\to(Q',\alpha')$ is an equivariant isomorphism
$u:Q\to Q'$ satisfying $\alpha'\circ u_{\operatorname{PGL}}=\alpha$.
Restriction to $U'\to U$ pulls back both $Q$ and $\alpha$.
Descent for torsors and their isomorphisms makes this a stack.
Trivializing $\mathcal P$ gives a local object; any two lifts become
isomorphic locally since $\operatorname{SL}_r\to\operatorname{PGL}_r$
is surjective as an étale sheaf. These are the local nonemptiness and
local isomorphism conditions in the definition of a gerbe
\cite[\href{https://stacks.math.columbia.edu/tag/06NY}{Tag 06NY}]{StacksProject}.

For a vector bundle $E$ on $X$, put
$\mathfrak G_E:=\mathfrak G_{\operatorname{PFr}(E)}$ and denote its structure map
by $\pi\colon\mathfrak G_E\to X$.
There is an equivalent vector-bundle description of its objects:
\[
 \mathfrak G_E(U):\quad
 (V,\eta,\beta),\qquad
 \begin{cases}
 V\text{ is a rank-}r\text{ vector bundle on }U,\\
 \eta:\det V\xrightarrow{\sim}\OO_U,\\
 \beta:\operatorname{PFr}(V)\xrightarrow{\sim}
                    \operatorname{PFr}(E|_U).
 \end{cases}
\]
A morphism is a linear
isomorphism $f:V\to V'$ with
\[
 \eta'\circ\bigwedge^r f=\eta,\qquad
 \beta'\circ\operatorname{PFr}(f)=\beta.
\]
From $(Q,\alpha)$ take $V=Q\times^{\operatorname{SL}_r}\OO_U^r$
with its determinant trivialization and induced $\beta$.
Conversely, take the sheaf of determinant-one frames of $(V,\eta)$;
for $W\to U$ its sections are
\[
 Q(W)=\{h:\OO_W^r\xrightarrow{\sim}V|_W:
       \eta|_W\circ\bigwedge^r h=\id_{\OO_W}\}.
\]
The canonical isomorphism
\[
 Q_{\operatorname{PGL}}\xrightarrow{\sim}\operatorname{PFr}(V),
 \qquad [h,g]\longmapsto[h]\cdot g,
\]
where $[h]$ is the projective class of the frame $h$, gives the required map
\[
 \alpha:Q_{\operatorname{PGL}}\xrightarrow{\sim}\operatorname{PFr}(V)
 \xrightarrow{\beta}\operatorname{PFr}(E|_U).
\]
These constructions also identify the morphisms and commute with pullback.
The equivalence of the two descriptions is given by the constructions above
(see \cite[\S3.3, pp.~1203--1204]{AsokHoyoisWendtII} and \cite[\S3, p.~13]{GomezPrincipalBundles}).

\begin{definition}
\label{def:standard-scalar-banding}
The \emph{standard scalar banding} on $\mathfrak G_E$ is the family
of isomorphisms
\[
 b_x:\mu_{r,U}\xrightarrow{\sim}
       \underline{\operatorname{Aut}}_U(x),\qquad
 b_x(\zeta)=\zeta\,\id_V,
\]
for every object $x=(V,\eta,\beta)$ over $U$.
\end{definition}

Indeed, an automorphism preserving $\beta$ is scalar, and preserving
$\eta$ requires its scalar to satisfy $\zeta^r=1$.
The isomorphisms $b_x$ commute with restriction and, for $f:x\to x'$, satisfy
\[
 f\,b_x(\zeta)\,f^{-1}=b_{x'}(\zeta).
\]
These are precisely the two compatibility conditions in
\cref{def:gerbe-banding}. In vector-bundle notation the displayed equality is
\[
 f\circ(\zeta\id_V)=(\zeta\id_{V'})\circ f.
\]
The \emph{tautological bundle} $\mathcal E$ on $\mathfrak G_E$ satisfies
$x^*\mathcal E=V$ for each $x=(V,\eta,\beta)$ over $U$.
Since $b_x(\zeta)$ acts on $V$ as $\zeta\id_V$, $\mathcal E$ has weight one.
A morphism $f:(V,\eta,\beta)\to(V',\eta',\beta')$ induces the same map
$f:V\to V'$ on the tautological bundle. The same construction applies to
$\mathfrak G_{\mathcal P}$ for any $\mathcal P$.
Replacing $\operatorname{SL}_r$ by $\operatorname{GL}_r$ gives the
$\mathbb G_m$-gerbe of general linear lifts; its scalar band sends
$\lambda$ to $\lambda\id_V$ without the condition $\lambda^r=1$.

The resulting lifting gerbes have classes
$\alpha(\mathcal P)\in\operatorname{Br}(X)[r]$ and
$w(\mathcal P)\in H^2(X,\mu_r)$, related by the Kummer sequence
\begin{equation}\label{eq:kummer-background}
0\longrightarrow\operatorname{Pic}(X)/r\operatorname{Pic}(X)
\longrightarrow H^2(X,\mu_r)
\longrightarrow\operatorname{Br}(X)[r]\longrightarrow0.
\end{equation}
Here $\operatorname{Br}(X)=H^2_{\mathrm{et}}(X,\mathbb G_m)_{\mathrm{tors}}$ is the Brauer group of $X$.
the classes used below come from finite-rank projective bundle.
Vanishing of $\alpha(\mathcal P)$ means that there exists a vector bundle $V$ such that $\mathcal P\simeq\operatorname{PFr}(V)$.
The projectivization determines $V$ only up to
tensoring with a line bundle on $X$.
For the projective-frame torsor induced by $E$, our band convention gives
$w(\operatorname{PFr}(E))=-c_1(E)\bmod r$; compare
\cite[Lemma~1.2]{Yoshioka} for the convention using $\mathbb P(E^\vee)$.

\begin{definition}
\label{def:root-gerbe}
For a line bundle $D$ on $X$, the \emph{root gerbe}
$\sqrt[r]{D/X}$ is a $\mu_r$-gerbe over $X$. Its objects and morphisms
over $U\to X$ are
\[
 (M,\varphi),\qquad M\text{ a line bundle on }U,\qquad
 \varphi:M^{\otimes r}\xrightarrow{\sim}D|_U,
\]
\[
 a:(M,\varphi)\longrightarrow(M',\varphi')
 \quad\Longleftrightarrow\quad
 a:M\xrightarrow{\sim}M',\qquad \varphi'\circ a^{\otimes r}=\varphi.
\]
Pullback is ordinary pullback of these data; see
\cite[\S2.2]{AJTRootGerbes}.
The usual band sends $\zeta$ to $\zeta\id_M$.
We use the notation $\sqrt[r]{D/X}_{\mathrm{inv}}$ to denote the same
stack with the inverse band given by
\[
 b^{\mathrm{inv}}_{(M,\varphi)}(\zeta):=\zeta^{-1}\id_M.
\]
The tautological root line pulls back to $M$ at the object $(M,\varphi)$;
it has weight $-1$ with this inverted band.
\end{definition}

The following lemma identifies $\mathfrak G_E$ and $\sqrt[r]{\det E/X}_{\mathrm{inv}}$
as banded $\mu_r$-gerbes. In the proof of \cref{prop:twisted-family-for-spherical-bundle}
we use the tautological root line to construct the special-fibre equivalence $\Phi_0$
in part~(a) and to compute the first-order obstructions in part~(c).

\begin{lemma}
\label{lem:lift-root-gerbe}
Let $X$ be a scheme, let $E$ be a rank-$r$
vector bundle, and let $\operatorname{PFr}(E)$ be the
$\operatorname{PGL}_r$-torsor of projective frames of $\mathbb P(E)$.
Denote by
\[
  \pi\colon\mathfrak G_E\longrightarrow X
\]
the $\mu_r$-gerbe of $\operatorname{SL}_r$-lifts of
$\operatorname{PFr}(E)$, with its standard scalar band.

Let $\sqrt[r]{\det E/X}_{\mathrm{inv}}$ denote the root gerbe with
its band inverted: $\zeta$ in the specified band acts on a root line
by $\zeta^{-1}$.  There is an equivalence of banded gerbes
\begin{equation}\label{eq:lift-root-gerbe}
  \mathfrak G_E\simeq \sqrt[r]{\det E\,/\,X}_{\mathrm{inv}}.
\end{equation}
Its tautological root line $\mathcal L$ has weight $-1$ and satisfies
\[
  \mathcal L^{\otimes r}\simeq\pi^*\det E.
\]
The rank-$r$ bundle associated with the tautological
$\operatorname{SL}_r$-lift has weight one and satisfies
\begin{equation}\label{eq:tautological-lift-bundle}
  \mathcal E_{\mathrm{taut}}
  \simeq \pi^*E\otimes\mathcal L^{-1}.
\end{equation}
In particular, the projective-frame torsors and their associated
projective-space bundles satisfy, respectively:
\[
 \begin{aligned}
 \operatorname{PFr}(\mathcal E_{\mathrm{taut}})
 &\simeq\pi^*\operatorname{PFr}(E),\\
 \mathbb P(\mathcal E_{\mathrm{taut}})
 &\simeq\pi^*\mathbb P(E).
 \end{aligned}
\]
\end{lemma}

\begin{proof}
Let $U\rightarrow X$ be an étale morphism and let $(M,\varphi)$ be an object of the root gerbe on $U$.
It gives an object $(V_M,\eta_M,\beta_M)\in \mathfrak G_{E}(U)$, where
\[
 V_M=E_U\otimes M^{-1},\qquad
 \eta_M:\det V_M=\det E_U\otimes M^{-r}
   \xrightarrow{\varphi^{-1}\otimes\id}
   M^r\otimes M^{-r}\xrightarrow{\mathrm{ev}}\OO_U.
\]
Here $E_U=E\mid_{U}$.
Note that tensoring with a line bundle does not change projective frames.
So $\beta_M:\operatorname{PFr}(V_M)\xrightarrow{\sim}\operatorname{PFr}(E_U)$ 
is a natural isomorphism. Let $(M',\varphi')$ be another object and let $a:(M,\varphi)\rightarrow (M',\varphi')$ be a morphism.
Then $a$ determines a morphism:
\[
 f_a:=\id_{E_U}\otimes(a^{-1})^\vee:V_M\xrightarrow{\sim}V_{M'}.
\]

The equality $\varphi' a^{\otimes r}=\varphi$ gives
$\eta_{M'}\bigwedge^r f_a=\eta_M$; projective compatibility is automatic.

Conversely, let $(V,\eta,\beta)$ be an object of $\mathfrak G_{E}(U)$. 
Let $U_i\rightarrow U$ be an étale covering for $i\in I$ such that for every $i$,
 there exists a lift of $\beta$ to linear
isomorphisms $g_i:V_i\xrightarrow{\sim}E_i$. Here $V_i=V\mid_{U_{i}},E_i=E\mid_{U_{i}}$.
On overlaps $g_i=c_{ij}g_j$ for a unique invertible scalar $c_{ij}$. This scalar $c_{ij}$ satisfies:
\[
c_{ij}c_{jk}=c_{ik}
\]

Let $\OO\,g_a\subset\mathcal Hom(V,E_U)$ denote the line subbundle
generated by $g_a$, whose local sections are $f g_a$ for local functions $f$.
These line subbundles therefore glue to a line bundle $M$. This gives an isomorphism:
\[
 \mathrm{ev}:V\otimes M\xrightarrow{\sim}E_U,
 \qquad v\otimes g\longmapsto g(v).
\]

Taking determinants and using $\eta$ gives
\[
 \varphi:M^r
 \xrightarrow{\eta^{-1}\otimes\id}\det V\otimes M^r
 \xrightarrow{\det(\mathrm{ev})}\det E_U.
\]

Thus we get an object $(M,\varphi)$ of the root gerbe on $U$.
If $f:(V,\eta,\beta)\to(V',\eta',\beta')$ is a morphism between two objects of $\mathfrak G_{E}(U)$, the induced root
isomorphism is
\[
 a: M\xrightarrow{\sim}M',\qquad g\longmapsto g\circ f^{-1}.
\]

If $g_{1}\otimes g_{2}...\otimes g_{r}\in M^{\otimes r}(U)$ and $\eta^{-1}(1)=k v_{1}\wedge v_{2}...\wedge v_{r}$, then 

\[
\begin{aligned}
&\varphi'\circ a^{\otimes r}(g_{1}\otimes g_{2}...\otimes g_{r})\\
&\quad=\varphi'(g_{1}\circ f^{-1}\otimes g_{2}\circ f^{-1}...\otimes g_{r}\circ f^{-1})\\
&\quad=det(ev)\bigl(\bigwedge^{r}f\circ \eta^{-1}(1)\\
&\qquad\qquad{}\otimes g_{1}\circ f^{-1}\otimes g_{2}\circ f^{-1}\otimes...\otimes g_{r}\circ f^{-1}\bigr)\\
&\quad=det(ev)\bigl(k f(v_{1})\wedge f(v_{2})\wedge...\wedge f(v_{r})\\
&\qquad\qquad{}\otimes g_{1}\circ f^{-1}\otimes g_{2}\circ f^{-1}\otimes...\otimes g_{r}\circ f^{-1}\bigr)\\
&\quad=k g_{1}(v_{1})\wedge g_2( v_2)\wedge...\wedge g_r(v_r)\\
&\quad=\varphi(g_{1}\otimes g_{2}...\otimes g_{r})
\end{aligned}
\]

So we have $\varphi'\circ a^{\otimes r}=\varphi$.

Starting with a root $(M,\varphi)$, denote the line subbundle recovered
from $V_M=E_U\otimes M^{-1}$ by $\widetilde M$. Then the following map is an isomorphism by the above construction:
\[
 M\xrightarrow{\sim}\widetilde M,\qquad
 m\longmapsto g_m,\qquad g_m(v\otimes\ell)=\ell(m)v.
\]

Here $m$, $v$ and $\ell$ are local sections of $M$, $E_U$ and
$M^{-1}=\mathcal Hom(M,\OO_U)$, respectively.
For a local generator $e$ of $M$ with dual generator $e^\vee$, we have
$g_e(v\otimes e^\vee)=v$. Thus locally
$\widetilde M=\OO\,g_e$, and the displayed map is the isomorphism
$\OO\,e\to\OO\,g_e$, $fe\mapsto f g_e$.
Starting with a $SL_r$-lift $(V,\eta,\beta)$, evaluation recovers
$V\simeq E_U\otimes M^{-1}$, including $\eta$ and $\beta$.
The displayed maps also identify the composites on morphisms and
commute with pullback. Hence they define an equivalence between $\mathfrak G_{E}$ and $\sqrt[r]{\det E\,/\,X}_{\mathrm{inv}}.$

Finally, the band action on the root and on its associated lift is
\[
 \zeta^{-1}\id_M
 \quad\longmapsto\quad
 f_{ \zeta^{-1}\id_M} =\id_{E_U}\otimes
   \bigl((\zeta^{-1}\id_M)^{-1}\bigr)^\vee
 =\zeta\id_{V_M}.
\]
Thus the inverted root band agrees with the standard scalar
band on $\mathfrak G_E$. By the construction above, on the universal objects this naturally gives
\[
 \mathcal L^r\simeq\pi^*\det E,\qquad
 \mathcal E_{\mathrm{taut}}\simeq\pi^*E\otimes\mathcal L^{-1},\qquad
 \operatorname{wt}(\mathcal L)=-1,\quad
 \operatorname{wt}(\mathcal E_{\mathrm{taut}})=1.
\]
Then the last two isomorphisms in the lemma are obvious.
\end{proof}

The following formal extension statement follows from the infinitesimal
lifting result in \cite[proof of Proposition~3.17]{Yoshioka}.

\begin{lemma}
\label{lem:projective-frame-extension}
Let $X$ be a smooth projective complex K3 surface and let $E$ be a
simple vector bundle of rank $r\ge1$ on $X$, that is,
$\operatorname{Hom}_X(E,E)=\mathbb C\id_E$.
Let $R=\mathbb C[[t]]$ and let $\cX\to\Spf R$ be a smooth proper
formal deformation with special fibre identified with $X$.
Then there exists a $\operatorname{PGL}_r$-torsor
\[
 \mathcal P\longrightarrow\cX,\qquad
 \mathcal P|_X\simeq\operatorname{PFr}(E).
\]
\end{lemma}

The following proposition constructs a family in which $T_{E_\delta}$ deforms
to $T_{\mathcal E_K}$ on the categorical generic fibre and each $T_{E_\rho}^2$
with $\rho\ne\delta$ deforms to the identity. In the proof of \cref{thm:picard-main},
this reduces the generic transform of $T_{E_\delta}\circ\Psi$, up to a shift,
to an odd power of $T_{\mathcal E_K}$. We can then use \cref{lem:ext-growth} to finish the proof of \cref{thm:picard-main}.

\begin{proposition}
\label{prop:twisted-family-for-spherical-bundle}
Let $E=E_\delta$ be a stable spherical vector bundle of rank $r\ge1$ on the
Picard-rank-one K3 surface $X$.  There exist a smooth
proper formal K3 deformation $\cX\to\Spf R$, a class
$w\in H^2(\cX,\mu_r)$, and a $\mu_r$-gerbe
\[
  \pi\colon\mathfrak X\longrightarrow\cX
\]
representing $w$.  Let $\alpha\in\operatorname{Br}(\cX)[r]$ be the image of
$w$ under $\mu_r\hookrightarrow\mathbb G_m$, and put
\[
  \mathcal D_R:=\operatorname{Perf}(\mathfrak X)^{(1)},
\]
the weight-one perfect category on $\mathfrak X$, equivalently the perfect
$\alpha$-twisted derived category.  These data have the following
properties.

\begin{enumerate}[label=\textup{(\alph*)}]
\item There is an equivalence
  \[
    \Phi_0:\Db(X)\xrightarrow{\sim}\operatorname{Perf}(\mathfrak X_0)^{(1)}
  \]
  and a relative $\alpha$-twisted bundle $\mathcal E\in\mathcal D_R$
  such that $\mathcal E_0\simeq\Phi_0(E)$.
\item There is a relative perfect kernel $\mathcal T_{\mathcal E}$
  whose special transform corresponds to $T_E$ under the equivalence
  $\Phi_0$, and whose generic transform is $T_{\mathcal E_K}$.
  Here the special transform is the Fourier--Mukai functor with kernel
  $(\mathcal T_{\mathcal E})_0$, the derived restriction of
  $\mathcal T_{\mathcal E}$ to
  $\mathfrak X_0\times_{\mathbb C}\mathfrak X_0$.
  Consequently, $\mathcal K_\delta:=\mathcal T_{\mathcal E}*\mathcal T_{\mathcal E}$
  is a relative perfect kernel whose special transform corresponds to
  $P_{E_\delta}$ under $\Phi_0$, and whose generic transform is
  $T_{\mathcal E_K}^2$.
\item For every positive root $\rho\ne\delta$, there is a relative
  perfect kernel $\mathcal K_\rho$ whose special transform corresponds to
  $P_{E_\rho}$ under $\Phi_0$, and whose generic transform is the identity.
\end{enumerate}
Each kernel in (b) and (c), including the single-twist kernel, has a relative adjoint inverse; its special and
generic functors are the corresponding inverses of those displayed above.
\end{proposition}

\begin{proof}
Write $v(E)=(r,cH,s)$. Here $H$ also denotes 
$c_1(\OO_X(H))\in H^1(\Omega_X^1)$. The Serre pairing
\[
 H^1(T_X)\otimes H^1(\Omega_X^1)
 \longrightarrow H^2(\OO_X)\simeq\mathbb C
\]
is perfect.
Since $H^2=2d>0$, $H$ is nonzero.
Thus there exists $\kappa\in H^1(T_X)$ such that
\begin{equation}\label{eq:transverse-kappa}
 H\lrcorner\kappa\ne0.
\end{equation}

The space $H^1(X,T_X)$ parametrizes the isomorphism classes of first-order
deformations of $X$ \cite[\href{https://stacks.math.columbia.edu/tag/0D14}{Lemma~91.8.1, Tag 0D14}]{StacksProject}.
The obstruction to extending a smooth deformation from $R_n$ to
$R_{n+1}$ lies in
$H^2(T_X)\otimes_k(t^{n+1}/t^{n+2})$. Since $X$ is a smooth K3 surface,
$H^1(\OO_X)=H^0(\Omega_X^1)=0$;
Serre duality therefore gives
\[
 H^2(T_X)\simeq H^0(\Omega_X^1)^\vee=0.
\]

So, we can choose successive lifts of the first-order deformation corresponding to $\kappa$. Their compatible formal limit is
$\cX\to\Spf R$. Its thickenings are smooth over $R_n$ and proper because
properness is unchanged by a nilpotent thickening.

\medskip
\noindent\emph{\textup{(a)}}
Since $E$ is spherical, it is simple. By
\cref{lem:projective-frame-extension}, there exists
a $\operatorname{PGL}_r$-torsor $\mathcal P$ on $\cX$ 
with $\mathcal P|_X\simeq\operatorname{PFr}(E)$.

Let $\pi:\mathfrak X=\mathfrak G_{\mathcal P}\to\cX$ be the
$\mu_r$-gerbe of $\operatorname{SL}_r$-lifts of $\mathcal P$ with its
standard scalar band of \cref{def:standard-scalar-banding}, and let
$\mathcal E$ be its tautological weight-one vector bundle.
Set $w=w(\mathcal P)=[\mathfrak X]\in H^2(\cX,\mu_r)$.

Let $\mathcal L$ be the tautological root line of weight $-1$ on
$\mathfrak X_0$ given by \cref{lem:lift-root-gerbe}. For
$\pi_0:\mathfrak X_0\to X$, define
\begin{equation}\label{eq:central-weight-one-equivalence}
\begin{aligned}
 \Phi_0:\Db(X)&\longrightarrow\operatorname{Perf}(\mathfrak X_0)^{(1)},
 &G&\longmapsto\pi_0^*G\otimes\mathcal L^{-1},\\
 \Phi_0^{-1}:\operatorname{Perf}(\mathfrak X_0)^{(1)}
 &\longrightarrow\Db(X),
 &M&\longmapsto R\pi_{0*}(M\otimes\mathcal L).
\end{aligned}
\end{equation}
For a weight-one $M$, the tensor $M\otimes\mathcal L$ has weight
zero. We have
\[
\begin{aligned}
 \Phi_0^{-1}(\Phi_0(G))
 &=R\pi_{0*}(\pi_0^*G\otimes\mathcal L^{-1}\otimes\mathcal L)
 \simeq G\otimes^LR\pi_{0*}\OO\simeq G,\\
 \Phi_0(\Phi_0^{-1}(M))
 &=\pi_0^*R\pi_{0*}(M\otimes\mathcal L)\otimes\mathcal L^{-1}
 \simeq M.
\end{aligned}
\]
Thus $\Phi_0$ is an equivalence.
By \cref{lem:lift-root-gerbe},
$\Phi_0(E)=\pi_0^*E\otimes\mathcal L^{-1}\simeq\mathcal E_0$.

\medskip
\noindent\emph{\textup{(b)}}
Let $P=R\pi_*(\mathcal E^\vee\otimes\mathcal E)$. Applying
\eqref{eq:formal-global-sections-base-change},
\eqref{eq:invariants-base-change}, and the equivalence
\eqref{eq:central-weight-one-equivalence}, we have
\[
\begin{aligned}
 C_{\mathcal E}
 &:=\RHom_{\mathfrak X}(\mathcal E,\mathcal E)
 =R\Gamma(\cX,P)\in\operatorname{Perf}(R),\\
 C_{\mathcal E}\otimes_R^L k
 &\simeq R\Gamma(X,P_0)
 \simeq\RHom_{\mathfrak X_0}(\mathcal E_0,\mathcal E_0)\\
 &\simeq\RHom_X(E,E)\simeq k\oplus k[-2].
\end{aligned}
\]
\Cref{lem:minimal-complex} gives $C_{\mathcal E}\simeq R\oplus R[-2]$.

So $\Hom(\mathcal E,\mathcal E)=R\id_{\mathcal E}$.
If $h$ generates $\Ext^2(\mathcal E,\mathcal E)$, then
$h^2\in\Ext^4(\mathcal E,\mathcal E)=0$. Thus, as graded $R$-algebras,
\[
 \Ext^*(\mathcal E,\mathcal E)\simeq R[h]/(h^2),\qquad |h|=2.
\]
Thus $\mathcal E$ is relatively $2$-spherical. By
\cref{lem:weight-localization}, the generic restriction $\mathcal E_K$
satisfies
\[
 \RHom_{\mathcal D_K}(\mathcal E_K,\mathcal E_K)
 \simeq C_{\mathcal E}\otimes_R K
 \simeq K\oplus K[-2].
\]
Since \cref{lem:weight-duality} gives $[2]$ as the Serre functor on
$\mathcal D_K$, $\mathcal E_K$ is $2$-spherical.
By \cref{prop:gerbe-HT}, the kernel
\begin{equation}\label{eq:relative-spherical-kernel}
 \mathcal T_{\mathcal E}
 :=\Cone(\mathcal E^\vee\boxtimes\mathcal E\longrightarrow\mathcal I_1)
\end{equation}
has special transform $\Phi_0T_E\Phi_0^{-1}$ and generic transform
$T_{\mathcal E_K}$.
Put $\mathcal K_\delta=\mathcal T_{\mathcal E}*\mathcal T_{\mathcal E}$.
By \eqref{eq:weight-projection-base-change} and
\eqref{eq:weight-generic-convolution-action}, we have
\[
 (\mathcal K_\delta)_0
 \simeq(\mathcal T_{\mathcal E})_0*(\mathcal T_{\mathcal E})_0,
 \qquad
 (\mathcal K_\delta)_K
 \simeq(\mathcal T_{\mathcal E})_K*(\mathcal T_{\mathcal E})_K.
\]
Consequently their functors satisfy
\[
 \Phi_0^{-1}\Phi_{(\mathcal K_\delta)_0}\Phi_0\simeq T_E^2,
 \qquad\Phi_{(\mathcal K_\delta)_K}\simeq T_{\mathcal E_K}^2.
\]

\medskip
\noindent\emph{\textup{(c)}}
Write $v(E_\rho)=(r_\rho,c_\rho H,s_\rho)$, $Q_\rho=\Phi_0(E_\rho)$,
and $N_\rho=\det Q_\rho$.
For a locally free sheaf $M$ of finite rank on $\mathfrak X_0$, let
\[
 o(M):=\operatorname{ob}_{\mathfrak X}(M)
 \in\Ext^2_{\mathfrak X_0}(M,M)
\]
denote the obstruction to extending $M$ to the first-order thickening
$\mathfrak X_1$. In particular, set $o_\rho=o(Q_\rho)$.
For a line bundle $N$, we view $o(N)$ in
$H^2(\mathfrak X_0,\OO_{\mathfrak X_0})$ via the isomorphism
$\Ext^2_{\mathfrak X_0}(N,N)\simeq H^2(\mathfrak X_0,\OO_{\mathfrak X_0})$.
Let $\operatorname{tr}_{Q_\rho}:
\mathcal{E}\!nd(Q_\rho)\to\OO_{\mathfrak X_0}$ be the sheaf trace map,
given in local trivializations by $(a_{ij})\mapsto\sum_i a_{ii}$.
Since $Q_\rho$ is locally free, it induces the map denoted by
$\operatorname{tr}$:
\[
 \Ext^2_{\mathfrak X_0}(Q_\rho,Q_\rho)
 \simeq H^2\!\left(\mathfrak X_0,\mathcal{E}\!nd(Q_\rho)\right)
 \xrightarrow{\ H^2(\operatorname{tr}_{Q_\rho})\ }
 H^2(\mathfrak X_0,\OO_{\mathfrak X_0}).
\]
\cite[Theorem~1.6(i), Remark~10.2]{LieblichOlssonTraces} give
\[
 \operatorname{tr}(o_\rho)=o(N_\rho),\qquad
 r\,o(N_\rho)=o(N_\rho^{\otimes r}).
\]
By \cref{lem:lift-root-gerbe}, $\mathcal L^{\otimes r}\simeq\pi_0^*\det E$, so
\[
 N_\rho^{\otimes r}
 \simeq\pi_0^*\bigl((\det E_\rho)^{\otimes r}
                   \otimes(\det E)^{\otimes(-r_\rho)}\bigr).
\]
Let $M_\rho=(\det E_\rho)^{\otimes r}
           \otimes(\det E)^{\otimes(-r_\rho)}.$
 Its first Chern class is $(rc_\rho-r_\rho c)H$. The line-bundle
obstruction on $X$ is therefore
$ o_{X}(M_\rho)=(rc_\rho-r_\rho c)(H\lrcorner\kappa)\in \Ext^2_X(M_\rho,M_\rho)=H^2(X,\mathcal O_X)$.
 
The family morphism $\pi$ pulls this class back to the obstruction
of $\pi_0^*M_\rho=N_\rho^{\otimes r}$. Exact weight-zero descent
identifies $H^2(\mathfrak X_0,\OO)$ with $H^2(X,\OO_X)$.
So we can get $r\,o(N_\rho)=o(M_\rho)\in \mathbb{C}$, thus
\begin{equation}\label{eq:relative-obstruction}
 \operatorname{tr}(o_\rho)
 =\left(c_\rho-\frac{r_\rho c}{r}\right)(H\lrcorner\kappa).
\end{equation}

The root equation $rs-dc^2=1$ implies $\gcd(r,c)=1$.
Similarly, $\gcd(r_\rho,c_\rho)=1$. If $rc_\rho=r_\rho c$, this implies $r\mid r_\rho$ and $r_\rho\mid r$.
Since the ranks are positive, we find that
\[
 r=r_\rho,\qquad c=c_\rho,\qquad
 s=\frac{1+dc^2}{r}=s_\rho.
\]
This includes $c=0$, in which case $r=1$.
Consequently $c_\rho-r_\rho c/r\ne0$ whenever $\rho\ne\delta$.
Thus \eqref{eq:transverse-kappa} and \eqref{eq:relative-obstruction} imply
\begin{equation}\label{eq:nonzero-twisted-obstruction}
 o_\rho\ne0\qquad(\rho\ne\delta).
\end{equation}
Since $\mathcal L^{-1}$ is a weight-one line bundle on $\mathfrak X_0$ and
$\Psi_{\mathcal L^{-1}}=\Phi_0$, the $\mathbb P^1$-object $Q_\rho$ satisfies
\cref{prop:gerbe-HT}(iii). Its relative kernel $\mathcal K_\rho$ has
special functor $T_{Q_\rho}^2$, hence $T_{E_\rho}^2$ under $\Phi_0$,
and generic functor $\mathrm{id}$.

The special transforms of all kernels in (b) and (c) are equivalences.
By \cref{lem:weight-adjoint}, their right adjoint kernels are relative
inverses and induce the inverse functors on the special and generic fibres.
\end{proof}

Let $S=\Spf R$ and let $s:S\to\cX$ be a section of the formal K3 family $\cX\to S$.
Pulling back $\pi:\mathfrak X\to\cX$ along $s$ gives the $\mu_r$-gerbe
\[
 a_s:\mathfrak Z:=\mathfrak X\times_{\cX,s}S\longrightarrow S.
\]
To obtain the weight-one line bundle on $\mathfrak Z$ used in the point-object
construction below, we show that $a_s$ admits a section $z:S\to\mathfrak Z$.

Choose a nonempty étale morphism $U\to S$ on which the gerbe has an object
$y\in\mathfrak Z(U)$. Put $S_0=\Spec\mathbb C$ and $U_0=U\times_S S_0$.
By \cite[\href{https://stacks.math.columbia.edu/tag/0DEG}{Lemma~87.34.6}]{StacksProject}, restriction gives a bijection
\[
 \operatorname{Hom}_S(S,U)\xrightarrow{\sim}
 \operatorname{Hom}_{S_0}(S_0,U_0),\qquad
 \sigma\longmapsto\sigma|_{S_0}.
\]
Since $U_0$ is nonempty and étale over $\mathbb C$, it has a $\mathbb C$-point.
This point lifts uniquely to a section $\sigma:S\to U$. Thus $z=\sigma^*y\in\mathfrak Z(S)$
is a global section of $a_s$. By \cite[\S5, p.~32]{MilneGerbes}, this
section gives the band-preserving equivalence
\[
 \mathfrak Z\simeq B_S\mu_r=B\mu_r\times S,\qquad
 v\longmapsto\underline{\operatorname{Isom}}(z|_V,v)
 \quad(v\in\mathfrak Z(V)).
\]

The following proposition is the analogue of \cref{lem:point-object} for the twisted family.
\begin{proposition}
\label{prop:twisted-point-object}
Let $\pi:\mathfrak X\to\cX$, $\Phi_0$, and the rank-$r$ bundle
$\mathcal E$ be as in \cref{prop:twisted-family-for-spherical-bundle}(a).
For every closed point $x\in X$, there is a relative object
$\mathcal B\in\mathcal D_R$ such that $\mathcal B_0\simeq\Phi_0(\OO_x)$.
Put $A:=\mathcal E_K$ and $B:=\mathcal B_K$, where $K=\mathbb C((t))$.
In $\mathcal D_K$ we have
\begin{equation}\label{eq:twisted-point-ext}
 \RHom(A,B)\simeq K^r,\qquad
 \RHom(B,A)\simeq K^r[-2],
\end{equation}
and
\[
 \Ext^i(B,B)\simeq
 \begin{cases}
  K&i=0,2,\\ K^2&i=1,\\0&\text{otherwise}.
 \end{cases}
\]
\end{proposition}

\begin{proof}
Lift $x$ to a section $s:\Spf R\to\cX$ as in \cref{sec:formal-points},
and form the cartesian square
\[
\begin{array}{ccc}
 \mathfrak Z:=\mathfrak X\times_{\cX,s}\Spf R
 &\xrightarrow{\ i\ }&\mathfrak X\\
 {\scriptstyle a_s}\downarrow&&\downarrow{\scriptstyle\pi}\\
 \Spf R&\xrightarrow{\ s\ }&\cX.
\end{array}
\]
Under the band-preserving equivalence $\mathfrak Z\simeq B\mu_r\times\Spf R$
constructed above, let $\mathcal J_s$ be the weight-one line bundle
corresponding to the rank-one representation $(R,\chi_1)$, where
$\chi_1(\zeta)(v)=\zeta v$. Put
\[
 \mathcal B:=i_*\mathcal J_s.
\]
Since $\cX\to\Spf R$ is separated and smooth of relative dimension two,
its section $s$ is a regular closed immersion of codimension two, and so
is its flat base change $i$. On formal étale charts trivializing
$\mathcal J_s$ over the inverse image of $\mathfrak Z$, the finite Koszul
resolution of $i_*\OO_{\mathfrak Z}$ also resolves $\mathcal B$. Thus
$\mathcal B$ is perfect and has weight one, so it belongs to $\mathcal D_R$.

We compute the special restriction $\mathcal B$: $Li^*_{sp}\mathcal B$. Write
\[
 i_{\mathrm{sp}}:\mathfrak X_0\hookrightarrow\mathfrak X,
 \qquad i_0:\mathfrak Z_0\hookrightarrow\mathfrak X_0,
 \qquad \mathcal J_{s,0}:=\mathcal J_s|_{\mathfrak Z_0}.
\]
Let $j:\mathfrak Z_0\hookrightarrow\mathfrak Z$ be the special-fibre
immersion. These maps form the commutative square
\[
\begin{array}{ccc}
 \mathfrak Z_0&\xrightarrow{\ j\ }&\mathfrak Z\\
 {\scriptstyle i_0}\downarrow&&\downarrow{\scriptstyle i}\\
 \mathfrak X_0&\xrightarrow{\ i_{\mathrm{sp}}\ }&\mathfrak X.
\end{array}
\]
Let $\mathcal J_{s,0}=j^*\mathcal J_s$. Reduction modulo $t$ gives
the short exact sequence on $\mathfrak Z$:
\[
 0\longrightarrow\mathcal J_s\xrightarrow{\ t\ }\mathcal J_s
 \longrightarrow j_*\mathcal J_{s,0}\longrightarrow0.
\]
Since $i$ is a closed immersion, applying $i_*$ to this sequence gives
\[
 0\longrightarrow\mathcal B\xrightarrow{\ t\ }\mathcal B
 \longrightarrow(i_{\mathrm{sp}})_*i_{0*}\mathcal J_{s,0}
 \longrightarrow0.
\]
Here we used $i\circ j=i_{sp}\circ i_0$ to identify the last term.
In particular $\mathcal B$ is $t$-torsion-free and hence $R$-flat,
since $R$ is a discrete valuation ring.
Because $\mathfrak X$ is $R$-flat, we have the short exact sequence
\[
 0\longrightarrow\OO_{\mathfrak X}\xrightarrow{\ t\ }
 \OO_{\mathfrak X}\longrightarrow
 (i_{\mathrm{sp}})_*\OO_{\mathfrak X_0}\longrightarrow0.
\]
Then on $\mathfrak X$ :
\[
\begin{aligned}
 (i_{\mathrm{sp}})_*Li_{\mathrm{sp}}^*\mathcal B
 &\simeq\mathcal B\otimes^L_{\OO_{\mathfrak X}}
       (i_{\mathrm{sp}})_*\OO_{\mathfrak X_0}\\
 &\simeq[\,\mathcal B\xrightarrow{\ t\ }\mathcal B\,],
 \qquad\text{in degrees }-1,0.
\end{aligned}
\]
Taking cohomology gives
\[
 (i_{\mathrm{sp}})_*\mathcal H^{-1}
       (Li_{\mathrm{sp}}^*\mathcal B)
 =\ker(t:\mathcal B\to\mathcal B)=0,
\]
and
\[
\begin{aligned}
 (i_{\mathrm{sp}})_*\mathcal H^0
       (Li_{\mathrm{sp}}^*\mathcal B)
 &\simeq\mathcal B/t\mathcal B
 &\simeq(i_{\mathrm{sp}})_*i_{0*}\mathcal J_{s,0}.
\end{aligned}
\]
Since $(i_{\mathrm{sp}})_*$ is exact and fully faithful on
quasi-coherent sheaves, it follows that
\[
 \mathcal B_0:=Li_{\mathrm{sp}}^*i_*\mathcal J_s
 \simeq i_{0*}\mathcal J_{s,0}.
\]

To show that $\Phi_0(\OO_x)=\mathcal B_0$, consider the cartesian square
\[
\begin{array}{ccc}
 \mathfrak Z_0&\xrightarrow{i_0}&\mathfrak X_0\\
 {\scriptstyle q_x}\downarrow&&\downarrow{\scriptstyle\pi_0}\\
 \Spec\mathbb C&\xrightarrow{x}&X.
\end{array}
\]
Note that both $\mathcal J_{s,0}$ and
$\mathcal L^{-1}|_{\mathfrak Z_0}$ have weight one. So $ \mathcal J_{s,0}^{\vee}\otimes
       \mathcal L^{-1}|_{\mathfrak Z_0}$ has
weight zero, thus
\[
 \mathcal J_{s,0}^{\vee}\otimes
       \mathcal L^{-1}|_{\mathfrak Z_0}\simeq q_x^*\mathbb C=\mathcal O_{\mathfrak Z_0}
\]
This gives
\[
 \mathcal J_{s,0}\simeq\mathcal L^{-1}|_{\mathfrak Z_0},
 \qquad
 \mathcal B_0\simeq i_{0*}\mathcal J_{s,0}
 \simeq i_{0*}(\mathcal L^{-1}|_{\mathfrak Z_0}).
\]
Since the gerbe map $\pi_0$ is flat,
$\pi_0^*x_*\mathbb C=\pi_0^*\mathcal O_x=i_{0*}q_x^*\mathbb C$.
Then we have
\[
 \Phi_0(\OO_x)=\pi_0^*\OO_x\otimes\mathcal L^{-1}
 \simeq i_{0*}(q_x^*\mathbb C\otimes i_0^*\mathcal L^{-1})
  \simeq i_{0*}(\mathcal L^{-1}|_{\mathfrak Z_0} )=\mathcal B_0.
\]
Write $a_s:\mathfrak Z\to\Spf R$ for the projection. For the $\Hom$ calculation,
\[
\begin{aligned}
 \RHom_{\mathfrak X}(\mathcal E,\mathcal B)
 &=R\Gamma(\mathfrak X,\mathcal E^\vee\otimes i_*\mathcal J_s)\\
 &\simeq R\Gamma(\mathfrak X,i_*(i^*\mathcal E^\vee\otimes\mathcal J_s))\\
 &\simeq R\Gamma(\mathfrak Z,i^*\mathcal E^\vee\otimes\mathcal J_s)\\
 &\simeq R\Gamma(\Spf R,a_{s*}(i^*\mathcal E^\vee\otimes\mathcal J_s))
 \simeq R^r,\\
 \RHom_{\mathcal D_K}(A,B)&\simeq K^r,\qquad
 \RHom_{\mathcal D_K}(B,A)\simeq K^r[-2].
\end{aligned}
\]
For the last isomorphism, $i^*\mathcal E^\vee\otimes\mathcal J_s$
has weight zero and rank $r$ on $B\mu_r\times\Spf R$, so
$a_{s*}(i^*\mathcal E^\vee\otimes\mathcal J_s)$ has rank $r$ on $\Spf R$.
Then $R\Gamma(\Spf R,a_{s*}(i^*\mathcal E^\vee\otimes\mathcal J_s))\simeq R^r$
 by \cite[\href{https://stacks.math.columbia.edu/tag/0DEL}{Lemma~87.35.3, Tag~0DEL}]{StacksProject}.
The generic Hom calculation then uses
\cref{lem:weight-localization,lem:weight-duality}.

Let $N_s$ and $N_i$ be the normal bundles of $s$ and $i$, on $\Spf R$
and $\mathfrak Z$, respectively. Flat base change for the conormal
sheaves gives
\[
 N_i\simeq a_s^*N_s
 \simeq a_s^*\OO_{\Spf R}^{\oplus2}
 =\OO_{\mathfrak Z}^{\oplus2},
\]
where $N_s$ is free of rank two because $R$ is local.
The local Koszul calculation in
\cite[Remark~11.3 and Proposition~11.8]{HuyFM}
applies on these formal étale charts, so we obtain
\[
 \mathcal Ext^q_{\mathfrak X}(\mathcal B,\mathcal B)
 \simeq i_*\bigl(\bigwedge^q N_i\otimes
                  \mathcal End_{\mathfrak Z}(\mathcal J_s)\bigr)
 \simeq i_*\bigwedge^q N_i\quad(0\le q\le2),
\]
and these sheaves vanish for $q>2$. The local-to-global spectral sequence
\[
 H^p(\mathfrak X,\mathcal Ext^q_{\mathfrak X}(\mathcal B,\mathcal B))
 \ \Longrightarrow\ \Ext^{p+q}_{\mathfrak X}(\mathcal B,\mathcal B)
\]
has only its $p=0$ column, because $a_{s*}$ is exact and
\[
 H^p(\mathfrak X,i_*\textstyle\bigwedge^q N_i)
 \simeq H^p(\mathfrak Z,\textstyle\bigwedge^q N_i)
 \simeq H^p(\Spf R,a_{s*}\textstyle\bigwedge^q N_i)=0\qquad(p>0).
\]
Thus $\Ext^q_{\mathfrak X}(\mathcal B,\mathcal B)\simeq\bigwedge^q R^2$
for $0\le q\le2$, and the other groups vanish. Applying
\cref{lem:weight-localization} therefore gives
\[
 \Ext^i(B,B)\simeq\bigwedge^iK^2\quad(0\le i\le2),
 \qquad\Ext^i(B,B)=0\quad\text{otherwise}.
\]
\end{proof}

\subsection{Completion of the proof}
\label{sec:fan-lai-group}

\begin{corollary}
\label{thm:picard-body}
Let $X$ be a smooth projective complex K3 surface with
$\operatorname{Pic}(X)=\mathbb ZH$, where $H$ is ample, let $S\in\Db(X)$ be any spherical object,
and let $\Psi\in\Torr(\Db(X))$.  Put $\Upsilon:=T_S\circ\Psi$.  If
$\hcat(\Upsilon)=0$, then
\[
  \hpol(\Upsilon)\ge1.
\]
In particular, $\hpol(\Upsilon)>0$.
\end{corollary}

\begin{proof}
By the Torelli reduction, assume $S=E_\delta$ and write
\[
 \Psi=[2a]w,\qquad
 w=P_{E_{\rho_1}}^{e_1}\cdots P_{E_{\rho_N}}^{e_N}.
\]
By \cref{prop:twisted-family-for-spherical-bundle}(a), for
$r=\operatorname{rk}E_\delta$ there exist a smooth proper formal deformation
$\cX\to\Spf R$ of $X$, a $\mu_r$-gerbe $\pi:\mathfrak X\to\cX$, and a
weight-one vector bundle $\mathcal E$ on $\mathfrak X$. The equivalence
$\Phi_0:\Db(X)\xrightarrow{\sim}\operatorname{Perf}(\mathfrak X_0)^{(1)}$
identifies $E_\delta$ with $\mathcal E_0$. Put $A:=\mathcal E_K\in\mathcal D_K$.
Use the kernels $\mathcal T_{\mathcal E}$ and $\mathcal K_\rho$ from
\cref{prop:twisted-family-for-spherical-bundle}(b)--(c), put
\[
 \mathcal W=\mathcal K_{\rho_1}^{*e_1}*\cdots*
              \mathcal K_{\rho_N}^{*e_N},\qquad
 \widehat w=\Phi_{\mathcal W},\qquad
 \mathcal K_\Upsilon=\mathcal T_{\mathcal E}*\mathcal W[2a].
\]
Here $\mathcal K^{-1}_{\rho_i}\simeq\tau^*(\mathcal K_{\rho_i}^{\vee})[2]$ by \cref{lem:weight-adjoint}.
$\Phi_{\mathcal W}$ is the Fourier-Mukai functor defined by kernel $\mathcal W$.
 When $w$ is an empty word, set $\mathcal W=\mathcal I_1$. 
  Let $\widehat\Psi=[2a]\widehat w,
 \widehat\Upsilon=\Phi_{\mathcal K_\Upsilon}=T_{\mathcal E}\widehat\Psi.$
Their restrictions to the weight-one special category and the generic
category satisfy
\begin{equation}\label{eq:twisted-generic-normal-form}
 \begin{aligned}
 \widehat\Upsilon_0&\simeq\Phi_0\Upsilon\Phi_0^{-1},\\
 \widehat\Upsilon_K&\simeq T_A^q[2a],\qquad
 q=1+2\nu_\delta(w)\in2\mathbb Z+1.
 \end{aligned}
\end{equation}
Here $ \nu_\delta(w)=\sum\limits_{\{j:\rho_j=\delta\}}e_j$, so $q$ is an odd number.

Choose a closed point $x\in X$ and let $\mathcal B$ be the object
given by \cref{prop:twisted-point-object}. Set $B:=\mathcal B_K$. Then
$(A,B)$ satisfies the hypotheses of \cref{lem:ext-growth} with
$e=r=\operatorname{rk}E_\delta$. By
\cref{lem:weight-duality,lem:weight-localization,lem:weight-adjoint},
the relative complex $C_n=\RHom_{\mathfrak X}
(\mathcal B,\Phi_{\mathcal K_\Upsilon^{*n}}\mathcal B)$ is perfect for each
fixed $n$. By \eqref{eq:weight-projection-base-change},
$(\mathcal K_\Upsilon^{*n})_0\simeq\mathcal K_{\Upsilon,0}^{*n}$, and by
\eqref{eq:weight-generic-convolution-action},
$(\mathcal K_\Upsilon^{*n})_K\simeq\mathcal K_{\Upsilon,K}^{*n}$.
Applying \cref{lem:weight-duality} to these two objects and using
the equivalence $\Phi_0$ yields
\[
\begin{aligned}
 C_n\otimes_R^L k
 &\simeq\RHom_{\mathfrak X_0}
   (\mathcal B_0,\Phi_{\mathcal K_{\Upsilon,0}}^{\,n}\mathcal B_0)
 \simeq\RHom_X(\OO_x,\Upsilon^n\OO_x),\\
 C_n\otimes_RK
 &\simeq\RHom_{\mathcal D_K}(B,(T_A^q[2a])^nB)
 \simeq\RHom_{\mathcal D_K}(B,T_A^{qn}B)[2an].
\end{aligned}
\]
\Cref{prop:entropy-transfer} gives
\[
 \begin{aligned}
 \iota(\mathcal B_0,\widehat\Upsilon_0^{\,n}\mathcal B_0)
 &=\iota(\OO_x,\Upsilon^n\OO_x)\\
 &\ge r^2|1+2\nu_\delta(w)|n+2.
 \end{aligned}
\]
\[
 \hcat(\Upsilon)=0\ \Longrightarrow\ \hpol(\Upsilon)\ge1.
\]
\end{proof}

In degree two ($d=1$), the group $\widetilde{\mathcal I}(\Db(X))$ contains 
one more autoequivalence: the covering involution $\iota$. More explicitly,
the complete linear system $|H|$ gives a double
cover $f:X\to\mathbb P^2$ branched along a smooth sextic. Its covering
involution $\iota$ exchanges the two points in each fibre away from the
branch curve and satisfies $f\circ\iota=f$. Since
$\OO_X(H)\simeq f^*\OO_{\mathbb P^2}(1)$, we have
\[
 \iota^*\OO_X(H)\simeq(f\circ\iota)^*\OO_{\mathbb P^2}(1)
 \simeq\OO_X(H).
\]
Thus $\iota^*$ fixes $\operatorname{NS}(X)=\mathbb ZH$ and acts trivially on
the algebraic Mukai lattice
$H^0(X,\mathbb Z)\oplus\operatorname{NS}(X)\oplus H^4(X,\mathbb Z)$.
Pullback along the covering involution $\iota$ preserves ranks and
$\iota^*H=H$, so it preserves $H$-slopes. Since
$(\iota^*)^2\simeq\mathrm{id}$, $\iota^*$ preserves $\mu_H$-stability.
For $d\ge2$, put $\iota=\id_X$. The group $\mathcal I$ is the kernel
of the full integral Mukai action. Now we can finish the proof of \cref{thm:picard-main}.

\begin{theorem}\label{cor:fan-lai-full}
Let $X$ have Picard rank one, let $S\in\Db(X)$ be spherical,
and let $\widetilde\Psi\in\widetilde{\mathcal I}(\Db(X))$.
If $\hcat(T_S\widetilde\Psi)=0$, then
$\hpol(T_S\widetilde\Psi)\ge1$.
\end{theorem}

\begin{proof}
Since $\iota^*$ preserves $\mu_H$-stability and Mukai vectors of
sheaves, uniqueness of the stable spherical bundle with a prescribed
positive root \cite[\S2, p.~10 of the arXiv version]{BayerBridgeland}
gives
$\iota^*(E_\rho)\simeq E_\rho$ for every $\rho$.
Thus
\[
 \iota^* T_{E_\rho} (\iota^*)^{-1}\simeq T_{\iota^*(E_\rho)}
 \simeq T_{E_\rho}.
\]
So $\iota^*$ centralizes $\mathcal I$ and $T_{E_\rho}$.
For any spherical object $S$, choose $l\in\{0,1\}$ such that
$v(S[-l])=\rho\in\Delta^+(X)$. By
\cite[Theorem~3.25]{NVdB}, there is a $g\in\mathcal I(\Db(X))$ with
$S[-l]\simeq g(E_\rho)$, so $S\simeq g(E_\rho)[l]$. Then
\[
 \iota^*(S)\simeq \iota^*g(E_\rho)[l]\simeq g\iota^*(E_\rho)[l]
       \simeq g(E_\rho)[l]\simeq S.
\]
Thus $\iota^*T_S(\iota^*)^{-1}\simeq T_S$.
Then we can write
$ \widetilde\Psi=\Psi_0 (\iota^*)^\epsilon[k],
 \Psi_0\in\mathcal I, k\in\mathbb Z,
 \epsilon\in\{0,1\}.$
 For $d\ge2$ the same expression is used with $\epsilon=0$. Put $G=T_S\Psi_0$ and $\widetilde G=T_S\widetilde\Psi$.
Choose a split generator $P_0\in D^b(X)$ and set $P=P_0\oplus \iota^*(P_0)$.
Since $(\iota^*)^2=\id$, we have $\iota^*(P)=P$.
Commutation of $G$ with $\iota^*$ now gives, for all $n\ge1$,
\[
 \widetilde G^{\,n}(P)\simeq G^n(\iota^*)^{\epsilon n}(P)[kn]
 \simeq G^n(P)[kn].
\]
Total Ext-dimension is unchanged by shifts, so
\[
 \eps_0(P,\widetilde G^{\,n}P)=\eps_0(P,G^nP).
\]
This implies
$\hcat(\widetilde G)=\hcat(G)$ and
$\hpol(\widetilde G)=\hpol(G)$.
So if $\hcat(T_S\widetilde\Psi)=0$, by \cref{thm:picard-body}
$\hpol(T_S\widetilde\Psi)\ge1$.
\end{proof}

\Cref{cor:fan-lai-full} answers Fan--Lai's Question~6.7. To pass from
spherical twists to all the $(-2)$-reducible cosets in \cref{p3:2.68}(2),
it remains to treat the exceptional case in degree six.

\begin{proposition}
\label{prop:degree-six-root-entropy}
Let $\operatorname{Pic}(X)=\mathbb ZH$ with $H^2=6$. Let $\delta$ be a
positive Mukai root such that $z_\delta$ has stabilizer of order six
in $\Gamma_0^+(3)$, and put $r=\operatorname{rk}E_\delta$.
Let $\mathcal C_\Phi=\Phi\widetilde{\mathcal I}(\Db(X))$ be a nontrivial
coset whose projective action fixes $z_\delta$.
For every $\Upsilon\in\mathcal C_\Phi$, write $\Upsilon^6\simeq[b]w$ with
$b\in\mathbb Z$ and $w\in\mathbb F_X$. Then $\nu_\delta(w)\ne0$ and,
for every closed point $x\in X$,
\begin{equation}\label{eq:degree-six-ext-bound}
 \iota(\OO_x,\Upsilon^{6n}\OO_x)\ \ge\ 2r^2|\nu_\delta(w)|n+2
 \qquad(n\ge1).
\end{equation}
In particular, every $\Upsilon\in\mathcal C_\Phi$ with $\hcat(\Upsilon)=0$ satisfies
$\hpol(\Upsilon)\ge1$. The coset contains a representative $\Upsilon_\ast$ with
$\hcat(\Upsilon_\ast)=0$ and $\hpol(\Upsilon_\ast)=1$.
\end{proposition}

\begin{proof}
Put $\mathbb H^\circ=\mathbb H\setminus\{z_\rho:\rho\in\Delta^+(X)\}$.
By \cite[Lemmas~4.4 and~4.5]{FanLai}, the quotient
$\Gamma_0^+(3)\backslash\mathbb H$ has exactly two elliptic points, of orders
$2$ and $6$, and both are $(-2)$-points. Every $z\in\mathbb H$ with nontrivial
stabilizer projects to one of these two points and hence equals $z_\rho$ for
some $\rho\in\Delta^+(X)$. Thus $\Gamma_0^+(3)$ acts freely on $\mathbb H^\circ$.
The regular covering
$p:\mathbb H^\circ\to\Gamma_0^+(3)\backslash\mathbb H^\circ$ gives the
exact sequence of fundamental groups
\[
 1\longrightarrow\pi_1(\mathbb H^\circ,z_*)
 \xrightarrow{p_*}\pi_1(\Gamma_0^+(3)\backslash\mathbb H^\circ,p(z_*))
 \longrightarrow\Gamma_0^+(3)\longrightarrow1 .
\]
The isomorphism following (4.8) and Lemma~4.10 of \cite{FanLai} give
\[
 \pi_1(\Gamma_0^+(3)\backslash\mathbb H^\circ,p(z_*))
 \simeq \Aut_s(\Db(X))/\langle[2]\rangle
 \simeq \Aut(\Db(X))/\langle[1]\rangle .
\]
Under this identification the map to $\Gamma_0^+(3)$ is the projective action.
A lift of $g\in\Gamma_0^+(3)$ is represented by
a path from the base point $z_*$ to $g z_*$ in $\mathbb H^\circ$.
The kernel is $\widetilde{\mathcal I}(\Db(X))/\langle[1]\rangle
\simeq\mathbb F_X$ by \eqref{eq:torelli-free-product}, since $H^2=6$.
Thus the sixth power of $\Upsilon$ has the form $[b]w$, where $b\in\mathbb Z$
and $w\in\mathbb F_X$.

Under this identification, the standard loop in $\mathbb H^\circ$ that starts at $z_*$,
circles only $z_\rho$ once counterclockwise, and returns to $z_*$
corresponds to $P_{E_\rho}=T_{E_\rho}^2$
\cite[Proposition~2.3 and Theorem~1.4]{BayerBridgeland}.
Conversely, let $w=P_{E_{\rho_1}}^{e_1}\cdots P_{E_{\rho_N}}^{e_N}$.
Starting at $z_*$, the loop representing $w$ follows the standard loops
around $z_{\rho_1},\ldots,z_{\rho_N}$ in that order.
It circles $z_{\rho_i}$ counterclockwise $e_i$ times
if $e_i>0$ and clockwise $|e_i|$ times if $e_i<0$.
The winding number of this loop around $z_\delta$ is:
\begin{equation}\label{eq:root-winding-exponent}
 \operatorname{wind}_{z_\delta}(w)
 =\sum_{\rho_i=\delta}e_i=\nu_\delta(w).
\end{equation}

Identify $\mathbb H$ biholomorphically with the unit disk, sending
$z_\delta$ to $0$. Choose the generator $g$ of its stabilizer acting
by $z\mapsto e^{2\pi i/6}z$. The image of $\Upsilon$ is $g^j$ for some
$1\le j\le5$.
Let $\alpha$ be a path representing $\Upsilon$ modulo shifts.
The change of argument along $\alpha$ is $2\pi(j/6+k)$ for some
$k\in\mathbb Z$, since its endpoints are $z_*$ and $g^jz_*$.
The loop representing $\Upsilon^6$ is the concatenation of the six paths
\[
 z_* \xrightarrow{\alpha} g^jz_*
 \xrightarrow{g^j\alpha} g^{2j}z_*
 \xrightarrow{g^{2j}\alpha} g^{3j}z_*
 \xrightarrow{g^{3j}\alpha} g^{4j}z_*
 \xrightarrow{g^{4j}\alpha} g^{5j}z_*
 \xrightarrow{g^{5j}\alpha} g^{6j}z_*=z_*.
\]
Each rotated path has the same change of argument. By
\eqref{eq:root-winding-exponent}, $\nu_\delta(w)=j+6k\ne0$.

Apply \cref{prop:twisted-family-for-spherical-bundle} to $E_\delta$
and put $A=\mathcal E_K$. Lift the word $[b]w$ by composing the
relative kernels for the $P_{E_{\rho_i}}^{e_i}$ and shifting by $b$.
On the generic fibre each $P_{E_\delta}$ becomes $T_A^2$ and each
$P_{E_\rho}$ with $\rho\ne\delta$ becomes the identity. The resulting
relative autoequivalence $\widehat{\Upsilon^6}$ therefore satisfies
\[
 \bigl(\widehat{\Upsilon^6}\bigr)_0\simeq\Phi_0 \Upsilon^6\Phi_0^{-1},
 \qquad
 \bigl(\widehat{\Upsilon^6}\bigr)_K\simeq T_A^{\,2\nu_\delta(w)}[b].
\]
For each closed $x$, \cref{prop:twisted-point-object} gives a relative
object $\mathcal B$ with $\mathcal B_0\simeq\Phi_0(\OO_x)$ for which
$(A,\mathcal B_K)$ satisfies \cref{lem:ext-growth} with $e=r$.
The Hom and convolution compatibilities are the same as in the proof
of \cref{thm:picard-body}. Hence \cref{prop:entropy-transfer}, applied
to $\Upsilon^6$ with $q=2\nu_\delta(w)\ne0$, gives
\eqref{eq:degree-six-ext-bound}. If $\hcat(\Upsilon)=0$, take a split generator
$G$ containing $\OO_x$ as a summand. Then we can get
\[
 \hpol(\Upsilon)\ge\limsup_{n\to\infty}
 \frac{\log\iota(\OO_x,\Upsilon^{6n}\OO_x)}{\log(6n)}\ge1.
\]

To get $\Upsilon_\ast$, choose a small circle about $0$ containing no other
root point. Join $z_*$ to a point $z$ of this circle by a path $\beta$,
and let $\sigma$ be the counterclockwise arc from $z$ to $g^jz$ of
angle $2\pi j/6$. The path $\beta*\sigma*(g^j\beta)^{-1}$ runs from
$z_*$ to $g^jz_*$. Its projection under $p$ is therefore a loop whose
class maps to $g^j$ in the covering exact sequence. Choose $\Upsilon_\ast$ to
represent this class modulo shifts. In the path representing $\Upsilon_\ast^6$,
the connecting paths cancel and the six arcs go $j$ times around the circle.
Thus $\Upsilon_\ast^6$ is conjugate, up to shift, to $T_{E_\delta}^{2j}=P_{E_\delta}^j$.

For the spherical bundle $E_\delta$, Fan proves
$\hcat(P_{E_\delta})=0$ and $\hpol(P_{E_\delta})=1$
\cite[Corollary~3.10 and Theorem~1.2(ii)]{FanPTwists}.
So $\hcat(\Upsilon_\ast)=0$. Since positive powers preserve
polynomial entropy at zero categorical entropy, we have
$\hpol(\Upsilon_\ast)=\hpol(\Upsilon_\ast^6)=\hpol(P_{E_\delta}^j)=1$.
\end{proof}

We can now finish the proof of the categorical Nielsen--Thurston classification
for K3 surfaces of Picard rank one.

\begin{corollary}\label{cor:geometric-entropy-classification}
Let $X$ be a smooth projective complex K3 surface of Picard rank one.
For any nontrivial coset $\mathcal C_\Phi=\Phi\widetilde{\mathcal I}(\Db(X))$, put
$\mathcal Z_\Phi=\{\Upsilon\in\mathcal C_\Phi:\hcat(\Upsilon)=0\}$.
The type of $\mathcal C_\Phi$ in \cref{p3:2.68} is determined as follows.
\begin{enumerate}[label=\textup{(\arabic*)}]
\item $\mathcal C_\Phi$ is of finite-order type if and only if some
$\Upsilon\in\mathcal Z_\Phi$ satisfies $\hpol(\Upsilon)=0$.
\item $\mathcal C_\Phi$ is $(-2)$-reducible if and only if every $\Upsilon\in\mathcal Z_\Phi$
satisfies $\hpol(\Upsilon)\ge1$, with equality for at least one $\Upsilon\in\mathcal Z_\Phi$.
\item $\mathcal C_\Phi$ is $0$-reducible if and only if $\mathcal Z_\Phi$ is
nonempty and every $\Upsilon\in\mathcal Z_\Phi$ satisfies $\hpol(\Upsilon)\ge2$.
\item $\mathcal C_\Phi$ is of pseudo-Anosov type if and only if
$\mathcal Z_\Phi=\varnothing$.
\end{enumerate}
\end{corollary}

\begin{proof}
\Cref{cor:fan-lai-full} answers \cref{p3:2.71} affirmatively, so
\cref{p3:2.72} gives the trichotomy. For a $(-2)$-reducible coset,
\cref{p3:2.72}(i) gives $\hpol(\Upsilon)\le1$ for some $\Upsilon\in\mathcal Z_\Phi$.
The bound $\hpol(\Upsilon)\ge1$ for every $\Upsilon\in\mathcal Z_\Phi$
follows from \cref{cor:fan-lai-full} if the coset contains a spherical twist
and from \cref{prop:degree-six-root-entropy} in the remaining degree-six cases.
\end{proof}

\end{document}